\documentclass[11pt,a4paper]{article}
\usepackage[T1]{fontenc}
\usepackage[utf8]{inputenc}
\usepackage{lmodern}
\usepackage{microtype}
\usepackage[margin=2.6cm]{geometry}
\usepackage{amsmath,amssymb,amsthm,mathtools}
\usepackage{enumitem}
\usepackage{tikz}
\usepackage[colorlinks=true,linkcolor=magenta,citecolor=cyan,urlcolor=magenta]{hyperref}
\hypersetup{pdftitle={Degree theory and its applications: zeros of continuous maps under a boundary sign condition},pdfauthor={Nguyen Nhat Huy, Doan Quang Tien}}

\numberwithin{equation}{section}
\newtheorem{theorem}{Theorem}[section]
\newtheorem{proposition}[theorem]{Proposition}
\newtheorem{lemma}[theorem]{Lemma}
\newtheorem{corollary}[theorem]{Corollary}
\newtheorem{mainthm}{Theorem}

\theoremstyle{definition}
\newtheorem{definition}[theorem]{Definition}
\newtheorem{example}[theorem]{Example}
\newtheorem{problem}{Problem}
\newtheorem*{question}{Question}
\newtheorem{resq}{Question}
\theoremstyle{remark}
\newtheorem{remark}[theorem]{Remark}

\newcommand{\R}{\mathbb{R}}
\newcommand{\Z}{\mathbb{Z}}
\newcommand{\ip}[2]{\langle #1,#2\rangle}
\newcommand{\abs}[1]{\lvert #1\rvert}
\newcommand{\Abs}[1]{\bigl\lvert #1\bigr\rvert}
\newcommand{\eps}{\varepsilon}
\newcommand{\cl}[1]{\overline{#1}}
\newcommand{\bd}{\partial}
\newcommand{\NC}{N_C}
\newcommand{\TC}{T_C}
\newcommand{\NN}{\widehat{N}}
\newcommand{\cA}{\mathcal{A}}
\DeclareMathOperator{\inte}{int}
\DeclareMathOperator{\dist}{dist}
\DeclareMathOperator{\supp}{supp}
\DeclareMathOperator{\sgn}{sgn}
\DeclareMathOperator{\cof}{cof}
\DeclareMathOperator{\dive}{div}
\DeclareMathOperator{\id}{id}
\DeclareMathOperator{\aff}{aff}
\renewcommand{\phi}{\varphi}

\title{\textsc{Degree theory and its applications:\\ zeros of continuous maps\\ under a boundary sign condition}}
\author{Nguyen Nhat Huy\thanks{Faculty of Mathematics and Computer Science, University of Science, Vietnam National University, Ho Chi Minh City, Vietnam. E-mail:
		\texttt{25C240117@student.hcmus.edu.vn}}
	\and Doan Quang Tien\thanks{Faculty of Mathematics, Mechanics and Informatics, University of
		Science, Vietnam National University, Hanoi, Vietnam. E-mail:
		\texttt{doanquangtien1416@gmail.com}}}
\date{December 25, 2026}

\begin{document}
	\maketitle
	
	\begin{abstract}
		We study the existence of zeros of a continuous map $f\colon C\to\R^n$ on a nonempty convex
		compact set $C\subset\R^n$ under the sign condition $\ip{x}{f(x)}\le 0$ for $x\in\bd C$. The
		case in which the origin is an interior point of $C$ is classical. We settle the case in which
		it lies on the boundary: if $f$ maps $C$ into itself, then $f$ has a zero. Three proofs are
		given, one by a variational inequality and two by degree theory. More generally, if $0\in C$
		and $f\colon C\to\R^n$ is any continuous map satisfying the sign condition, then $f$ has a
		zero or $f(0)$ is a nonzero outward normal to $C$ at the origin, and this alternative is
		sharp. We determine how the sign condition restricts the value $f(0)$, show that none of the
		hypotheses can be dropped, and extend the result to compact maps on closed bounded convex
		subsets of a Hilbert space. The main result is a short consequence of the Hartman--Stampacchia
		theorem, and its relation to the literature is discussed. For completeness, the Brouwer degree
		is constructed by the analytic method, with full proofs of its basic properties. Further
		results include an extension to non-convex compact sets, a formula for the degree, a theorem
		on the location of zeros, which makes the main result elementary when the origin is a boundary
		point, and a version for compact maps in arbitrary Banach spaces. We also formulate nine
		questions.
	\end{abstract}
	
	
	
	\tableofcontents
	
	\newpage
	\section{Introduction}\label{sec:intro}
	
	\subsection{The problem}
	
	Throughout, $\ip{\cdot}{\cdot}$ and $\abs{\cdot}$ denote the Euclidean inner product and norm
	of $\R^n$, $n\ge 1$. Let $C\subset\R^n$ be a nonempty convex, closed and bounded set, and let
	$f\colon C\to\R^n$ be continuous. We study the existence of solutions of the equation
	$f(x)=0$ in $C$ under the \emph{boundary sign condition}
	\begin{equation}\label{eq:S}\tag{S}
		\ip{x}{f(x)}\le 0\qquad\text{for every } x\in\bd C ,
	\end{equation}
	where $\bd C$ is the topological boundary of $C$ in $\R^n$. Geometrically, \eqref{eq:S}
	says that on the boundary the vector $f(x)$ never makes an acute angle with the position
	vector $x$.
	
	When the origin is an interior point of $C$, condition \eqref{eq:S} forces $f$ to vanish
	somewhere in $C$. For a ball this is the classical theorem of Poincar\'e--Bohl and Hadamard
	\cite{Boh04,Had10}; see the survey \cite{Maw20}. It is the finite-dimensional lemma
	behind the Galerkin method for nonlinear equations \cite[Chapitre~1]{Lio69},
	\cite[Section~9.1]{Eva10}. Once the Brouwer degree is available, the proof is short: the
	homotopy $H(t,x)=tf(x)-(1-t)x$ joins $f$ to $-\id$ and, by \eqref{eq:S}, has no zeros
	on $\bd C$ unless $f$ already has one there. The details are given in
	Section~\ref{sec:classical}; see Problems~\ref{prob:1} and~\ref{prob:2} and
	Theorem~\ref{thm:classical}.
	
	This paper grew out of the following question, which was suggested to the second author by
	Trinh Viet Duoc and concerns the borderline case in which the origin lies \emph{on the
	boundary} of $C$.
	
	\begin{question}
		Let $C\subset\R^n$ be a nonempty convex, closed and bounded set and let $f\colon C\to C$ be a
		continuous map. Suppose that $0\in\bd C$ and that $\ip{x}{f(x)}\le 0$ for all $x\in\bd C$.
		Does the equation $f(x)=0$ have a solution in $C$?
	\end{question}
	
	The homotopy argument breaks down here: at $t=0$ the homotopy has the zero $x=0$ on the
	boundary, so that homotopy invariance cannot be applied. Moreover, $C$ may have empty
	interior, in which case $\bd C=C$ and there is no open set on which to compute a degree. A
	natural remedy is to enlarge $C$ to the parallel body $C_\eps=C+\eps\cl{B}(0,1)$, which
	contains the origin in its interior, and to extend $f$ suitably. The most direct way of doing
	this, by means of a radial correction term, leads to two incompatible requirements, as we
	explain in Subsection~\ref{subsec:fails}; in Subsection~\ref{subsec:proof2} we show that the
	idea does work with a different correction term.
	
	\subsection{Main results}
	
	The answer to the Question is affirmative, and neither the position of the origin nor the
	interior of $C$ plays a role.
	
	\begin{mainthm}\label{thm:A}
		Let $C\subset\R^n$ be a nonempty convex, closed and bounded set and let $f\colon C\to C$ be
		continuous with $\ip{x}{f(x)}\le 0$ for all $x\in\bd C$. Then $f$ has a zero in $C$.
	\end{mainthm}
	
	In particular, $0\in C$ is a consequence of the hypotheses and need not be assumed. We give
	three proofs of Theorem~\ref{thm:A}: by a variational inequality
	(Subsection~\ref{subsec:proof1}), by the degree on a parallel body
	(Subsection~\ref{subsec:proof2}), and by a degree argument in which the base point of the
	homotopy is moved into the interior (Subsection~\ref{subsec:proof3}). A further argument,
	given in Subsection~\ref{subsec:location}, applies when $C$ has nonempty interior and the
	origin is a boundary point of $C$: it uses no fixed point theorem and no degree, and it
	exhibits explicit boundary points at which $f$ must vanish.
	
	The hypothesis $f(C)\subset C$ is not used in the classical case $0\in\inte C$, but it cannot
	be dropped when $0\in\bd C$: on $C=[0,1]\subset\R$ the constant map $f\equiv-1$ satisfies
	\eqref{eq:S} and has no zero. The next result shows exactly how much of that hypothesis is
	needed. For $x\in C$ let
	\[
	\NC(x)=\{v\in\R^n : \ip{v}{y-x}\le 0\ \text{for all } y\in C\}
	\]
	be the normal cone of $C$ at $x$; its nonzero elements are the outward normals to $C$ at $x$.
	
	\begin{mainthm}\label{thm:B}
		Let $C\subset\R^n$ be a convex compact set with $0\in C$, and let $f\colon C\to\R^n$ be
		continuous with $\ip{x}{f(x)}\le 0$ for all $x\in\bd C$. Then at least one of the following
		holds:
		\begin{enumerate}[label=\textup{(\alph*)}]
			\item $f$ has a zero in $C$;
			\item $f(0)$ is a nonzero outward normal to $C$ at the origin, that is,
			$f(0)\in\NC(0)\setminus\{0\}$.
		\end{enumerate}
		The alternative is sharp: for every $v\in\NC(0)\setminus\{0\}$ the constant map $f\equiv v$
		satisfies $\ip{x}{f(x)}\le 0$ on all of $C$ and has no zero.
	\end{mainthm}
	
	If $0\in\inte C$, then $\NC(0)=\{0\}$ and Theorem~\ref{thm:B} is the classical result. If
	$f(0)\in C$, in particular if $f(C)\subset C$, alternative (b) is impossible, and
	Theorem~\ref{thm:A} follows, because its hypotheses imply that $0\in C$
	(Remark~\ref{rem:answer}(1)). Thus the only role of the hypothesis $f(C)\subset C$ in the
	Question is to prevent $f(0)$ from being an outward normal at the origin.
	
	The sign condition also restricts the value $f(0)$ itself when $0\in\bd C$.
	
	\begin{mainthm}\label{thm:C}
		Let $C\subset\R^n$ be a convex compact set with $0\in\bd C$ and let $f\colon C\to\R^n$ be
		continuous with $\ip{x}{f(x)}\le 0$ for all $x\in\bd C$.
		\begin{enumerate}[label=\textup{(\roman*)}]
			\item If $C$ has empty interior, or if the origin is a singular boundary point of $C$
			\textup{(}that is, $\NC(0)$ contains two linearly independent vectors\textup{)}, then
			$f(0)\in\NC(0)$.
			\item If $C$ has nonempty interior and the origin is a smooth boundary point, with
			$\NC(0)=\{s\nu : s\ge 0\}$, then $f(0)=c\,\nu$ for some $c\in\R$, and $f$ has a zero in $C$
			whenever $c\le 0$.
		\end{enumerate}
		Consequently, under the hypotheses of Theorem~\ref{thm:A}, in case \textup{(i)} the origin
		itself is a zero of $f$, and in case \textup{(ii)} $f(0)$ is a nonnegative multiple of
		$-\nu$.
	\end{mainthm}
	
	In case (ii) the zero need not be the origin and may lie on $\bd C$
	(Example~\ref{ex:disc}).
	
	Finally, the variational argument extends to compact maps in infinite dimensions.
	
	\begin{mainthm}\label{thm:D}
		Let $H$ be a real Hilbert space, let $C\subset H$ be a closed bounded convex set with
		$0\in C$, and let $K\colon C\to H$ be a continuous map with relatively compact image such that
		$\ip{x}{K(x)}\le\abs{x}^2$ for all $x\in\bd C$. Then $K$ has a fixed point in $C$, or
		$K(0)\in\NC(0)\setminus\{0\}$.
	\end{mainthm}
	
	With $K=\id+f$ in $H=\R^n$ this is Theorem~\ref{thm:B}. When $0\in\inte C$ the second
	alternative disappears and Theorem~\ref{thm:D} becomes a fixed point theorem of the type of
	Krasnosel'ski\u{\i}, Altman and Shinbrot \cite{Kra64,Alt57,Shi64}.
	
	\subsection{Relation to the literature}
	
	The tools used in the proofs are classical. By the theorem of Hartman and Stampacchia
	\cite{HS66}, for every continuous map $f\colon C\to\R^n$ on a convex compact set $C$ there is
	a point $x^*\in C$ with $f(x^*)\in\NC(x^*)$; hence $f$ has a zero as soon as $f(x)$ is never a
	nonzero outward normal at a boundary point $x$. This ``avoiding normal cone'' criterion is
	stated explicitly in \cite[Theorem~3]{FG16} and \cite[Theorem~5.1]{CM23}, and the notion goes
	back to the work of Halpern and Bergman on inward and outward maps \cite{HB68}.
	Theorem~\ref{thm:A} is an immediate consequence, because under the hypotheses of the Question
	a nonzero value $f(x)$ at a boundary point is never an outward normal there. We have not found
	Theorems~\ref{thm:A}, \ref{thm:B} or~\ref{thm:C} in the literature in the present form, with
	the base point of the sign condition on the boundary of the convex set. Since they are short
	consequences of known results, however, we make no claim of priority. A detailed comparison
	with related results is given in Section~\ref{sec:literature}.
	
	\subsection{Organisation and notation}
	
	In Section~\ref{sec:degree} we construct the Brouwer degree and prove its basic properties.
	Section~\ref{sec:convex} collects the facts on convex sets that are used later, and
	Section~\ref{sec:classical} treats the classical case $0\in\inte C$. Section~\ref{sec:question}
	is the core of the paper: it contains the proofs of Theorems~\ref{thm:A}, \ref{thm:B}
	and~\ref{thm:C}, a discussion of the radial correction mentioned above, and examples which show
	that the hypotheses cannot be dropped. Section~\ref{sec:extensions} contains extensions,
	including the proof of Theorem~\ref{thm:D}, and in Section~\ref{sec:literature} we compare our
	results with the literature. Section~\ref{sec:open} is devoted to further directions: sets that
	are not convex, the location and number of zeros, other boundary conditions, set-valued maps,
	infinite-dimensional spaces, unbounded sets, and manifolds. For each of them we prove first
	results, and we formulate nine questions.
	
	We write $B(a,r)$ and $\cl{B}(a,r)$ for the open and closed Euclidean balls of centre $a$ and
	radius $r$, and $S^{n-1}=\bd B(0,1)$ for the unit sphere of $\R^n$. For a set $A\subset\R^n$,
	$\inte A$, $\cl{A}$ and $\bd A$ are its interior, closure and boundary, and
	$\dist(z,A)=\inf_{a\in A}\abs{z-a}$. For a differentiable map $\phi$ between open subsets of
	$\R^n$, $D\phi(x)$ is its Jacobian matrix, with entries $\partial_j\phi_i(x)$, and
	$J_\phi(x)=\det D\phi(x)$.
	\section{The Brouwer degree}\label{sec:degree}
	
	Many existence problems have the form $F(x)=0$ for a continuous map $F$. The Brouwer degree
	is an integer $\deg(\phi,\Omega,p)$ attached to a continuous map $\phi\colon\cl\Omega\to\R^n$
	on the closure of a bounded open set $\Omega\subset\R^n$ and to a point
	$p\notin\phi(\bd\Omega)$. It counts the solutions of $\phi(x)=p$ in $\Omega$ with signs, it is
	stable under deformations of $\phi$ that keep $p$ away from the image of the boundary, and it
	vanishes when there is no solution. We construct it by the analytic method of
	Heinz~\cite{Hei59}, in the form given by Nirenberg~\cite[Chapter~1]{Nir01}: the degree of a
	$C^1$ map is the integral of a pulled-back volume form. We give complete proofs; the tools are
	Fubini's theorem, the change of variables formula, the inverse function theorem, mollification
	and the Weierstrass approximation theorem. Other accounts of the theory can be found in
	\cite{Dei85,FG95,Llo78,OR09}.
	
	\subsection{Motivation: an extension problem}
	
	\begin{definition}[Homotopy]\label{def:homotopy}
		Let $X$ and $Y$ be topological spaces. Two continuous maps $g_0,g_1\colon X\to Y$ are
		\emph{homotopic} if there is a continuous map $H\colon[0,1]\times X\to Y$ with
		$H(0,x)=g_0(x)$ and $H(1,x)=g_1(x)$ for all $x\in X$. A continuous map is
		\emph{null-homotopic} (or homotopically trivial) if it is homotopic to a constant map.
	\end{definition}
	
	The following theorem shows how homotopy enters existence questions. Let $B=B(0,1)\subset\R^n$,
	so that $\bd B=S^{n-1}$.
	
	\begin{theorem}\label{thm:extension}
		Let $n,k\ge 1$, let $\phi\colon S^{n-1}\to\R^k\setminus\{0\}$ be continuous, and put
		\[
		\psi=\frac{\phi}{\abs{\phi}}\colon S^{n-1}\to S^{k-1}.
		\]
		The following statements are equivalent:
		\begin{enumerate}[label=\textup{(\roman*)}]
			\item Every continuous extension $F\colon\cl B\to\R^k$ of $\phi$ has a zero in $B$;
			\item $\psi$ is not null-homotopic as a map into $S^{k-1}$.
		\end{enumerate}
	\end{theorem}
	
	\begin{proof}
		We prove that $\phi$ has a continuous extension $F\colon\cl B\to\R^k\setminus\{0\}$ if and only
		if $\psi$ is null-homotopic. This is the assertion of the theorem: since $\phi$ does not vanish
		on $S^{n-1}$, an extension of $\phi$ has a zero in $\cl B$ if and only if it has one in $B$, so
		that (i) fails exactly when such an extension $F$ exists.
		
		Suppose $F$ is such an extension. Then $h(t,\xi)=F(t\xi)/\abs{F(t\xi)}$, for
		$(t,\xi)\in[0,1]\times S^{n-1}$, is continuous with values in $S^{k-1}$, $h(1,\cdot)=\psi$, and
		$h(0,\cdot)$ is the constant $F(0)/\abs{F(0)}$. Hence $\psi$ is null-homotopic.
		
		Conversely, let $h\colon[0,1]\times S^{n-1}\to S^{k-1}$ be continuous with $h(0,\cdot)\equiv e$
		constant and $h(1,\cdot)=\psi$. Define
		\[
		\Psi(x)=\begin{cases} h\bigl(\abs{x},x/\abs{x}\bigr), & x\in\cl B\setminus\{0\},\\ e, & x=0,\end{cases}
		\qquad
		m(x)=\begin{cases} \abs{x}\,\Abs{\phi(x/\abs{x})}+1-\abs{x}, & x\in\cl B\setminus\{0\},\\ 1, &
		x=0.\end{cases}
		\]
		Since $h$ is uniformly continuous on the compact set $[0,1]\times S^{n-1}$ and
		$h(0,\cdot)\equiv e$, we have $\sup_{\xi}\abs{h(s,\xi)-e}\to 0$ as $s\to 0$, so $\Psi$ is
		continuous at $0$, hence on $\cl B$. The function $m$ is continuous and positive on $\cl B$, and
		$m=\abs{\phi}$ on $S^{n-1}$. Therefore $F=m\Psi$ is continuous, has no zero, and
		$F=\abs{\phi}\psi=\phi$ on $S^{n-1}$.
	\end{proof}
	
	\begin{remark}\label{rem:hopf}
		Theorem~\ref{thm:extension} says that the homotopy class of $\psi$ decides whether every
		extension of $\phi$ has a zero. For $k=n$ the degree constructed below provides a computable
		invariant: $\deg(F,B,0)$ is the same for all continuous extensions $F$ of $\phi$
		(Theorem~\ref{thm:degcont}(v)), and if it is not zero then every extension has a zero
		(Theorem~\ref{thm:degcont}(ii)). The converse is also true but lies deeper; it will be used
		only in the proof of Proposition~\ref{prop:guiding-sharp}. For $n\ge 2$, by a theorem of Hopf,
		two continuous maps $S^{n-1}\to S^{n-1}$ are homotopic if and only if they have the same
		degree \cite[\S 7]{Mil65}, and the degree of $\psi$ as a map of spheres equals $\deg(F,B,0)$;
		see \cite[Chapter~1]{Nir01} and \cite{OR09}. Hence, for $k=n$, statement (i) holds if and only
		if $\deg(F,B,0)\neq 0$. (For $n=k=1$ this is the intermediate value theorem.)
	\end{remark}
	
	\subsection{Critical values and Sard's lemma}
	
	\begin{definition}\label{def:regular}
		Let $\Omega\subset\R^n$ be open and $\phi\in C^1(\Omega;\R^k)$.
		\begin{enumerate}[label=\textup{(\roman*)}]
			\item A point $x\in\Omega$ is a \emph{regular point} of $\phi$ if the linear map
			$D\phi(x)\colon\R^n\to\R^k$ is surjective, and a \emph{critical point} otherwise. For $k=n$,
			$x$ is critical if and only if $J_\phi(x)=0$.
			\item A point $p\in\R^k$ is a \emph{critical value} of $\phi$ if $\phi^{-1}(p)$ contains a
			critical point, and a \emph{regular value} otherwise. In particular every $p\notin\phi(\Omega)$
			is a regular value.
		\end{enumerate}
	\end{definition}
	
	\begin{theorem}[Sard~\cite{Sar42}]\label{thm:sard}
		Let $\Omega\subset\R^n$ be open and $\phi\in C^r(\Omega;\R^k)$ with $r\ge\max\{n-k+1,1\}$. Then
		the set of critical values of $\phi$ has Lebesgue measure zero in $\R^k$.
	\end{theorem}
	
	For smooth maps a proof is given in \cite[\S\S 2--3]{Mil65}. We only need the case $k=n$,
	$r=1$, which is elementary; see also \cite[Chapter~1]{FG95}.
	
	\begin{lemma}[Sard's lemma in equal dimensions]\label{lem:sard}
		Let $\Omega\subset\R^n$ be open and $\phi\in C^1(\Omega;\R^n)$. Then the set
		$\phi(\{x\in\Omega: J_\phi(x)=0\})$ of critical values has Lebesgue measure zero. In particular
		the regular values of $\phi$ are dense in $\R^n$.
	\end{lemma}
	
	\begin{proof}
		Since $\Omega$ is a countable union of closed cubes, it suffices to show that
		$\phi(Z\cap Q_0)$ has measure zero for every closed cube $Q_0\subset\Omega$ of side $L$, where
		$Z=\{J_\phi=0\}$. Let $\Lambda=\max_{Q_0}\lVert D\phi\rVert$ and let $\omega$ be the modulus of
		continuity of $D\phi$ on $Q_0$, so that $\omega(s)\to 0$ as $s\to 0$. Divide $Q_0$ into $N^n$
		closed cubes of side $L/N$ and diameter $d=\sqrt n\,L/N$. If $x,y$ lie in the same small cube
		$q$, then
		\[
		\phi(y)-\phi(x)-D\phi(x)(y-x)=\int_0^1\bigl[D\phi(x+s(y-x))-D\phi(x)\bigr](y-x)\,ds ,
		\]
		so that $\abs{\phi(y)-\phi(x)-D\phi(x)(y-x)}\le\omega(d)\,d$, and also
		$\abs{\phi(y)-\phi(x)}\le\Lambda d$. Suppose that $q$ contains a point $x\in Z$. Then the range
		of $D\phi(x)$ is contained in a hyperplane $\Pi$ through the origin, and the two estimates show
		that $\phi(q)$ lies in the set of points of the ball $\cl B(\phi(x),\Lambda d)$ whose distance
		to the affine hyperplane $\phi(x)+\Pi$ is at most $\omega(d)d$. This set is contained in a
		rectangular box with $n-1$ sides of length $2\Lambda d$ and one side of length $2\omega(d)d$,
		of volume $2^n\Lambda^{n-1}\omega(d)\,d^n$. As there are at most $N^n$ such cubes $q$, the
		set $\phi(Z\cap Q_0)$ is covered by boxes of total volume at most
		\[
		N^n\,2^n\Lambda^{n-1}\omega(d)\Bigl(\frac{\sqrt n\,L}{N}\Bigr)^{n} =(2\sqrt
		n\,L)^n\Lambda^{n-1}\,\omega\Bigl(\frac{\sqrt n\,L}{N}\Bigr)\longrightarrow 0
		\qquad(N\to\infty).
		\]
		Hence $\phi(Z\cap Q_0)$ has measure zero. A set of measure zero has empty interior, which gives
		the last assertion.
	\end{proof}
	
	\subsection{Two auxiliary lemmas}
	
	An \emph{open box} is a set $Q=\prod_{i=1}^n(a_i,b_i)$ with $a_i<b_i$. For an open set
	$U\subset\R^n$, $C^1_c(U)$ denotes the space of $C^1$ functions on $\R^n$ whose support is a
	compact subset of $U$, and similarly $C^1_c(U;\R^n)$ for vector fields. Recall that
	$\int_{\R^n}\dive w\,dx=0$ for every $w\in C^1_c(\R^n;\R^n)$, by Fubini's theorem and the
	fundamental theorem of calculus.
	
	\begin{lemma}[Poincar\'e lemma with compact supports]\label{lem:poincare}
		Let $Q\subset\R^n$ be an open box and let $g\in C^1_c(Q)$ with $\int_Q g\,dy=0$. Then there
		exists $v\in C^1_c(Q;\R^n)$ with $\dive v=g$.
	\end{lemma}
	
	\begin{proof}
		By induction on $n$. For $n=1$, $Q=(a,b)$, put $v(y)=\int_a^y g(s)\,ds$. Then $v'=g$, $v=0$ near
		$a$, and $v=\int_a^b g=0$ near $b$, so $v\in C^1_c(Q)$.
		
		Let $n\ge 2$ and assume the lemma in dimension $n-1$. Write $y=(y',y_n)$ and
		$Q=Q'\times(a_n,b_n)$. Choose a compact set $S'\subset Q'$ and a compact interval
		$I\subset(a_n,b_n)$ with $\supp g\subset S'\times I$, and a function
		$\tau\in C^1_c((a_n,b_n))$ with $\supp\tau\subset I$ and $\int\tau=1$ (enlarging $I$ if
		necessary). The function
		\[
		G(y')=\int_{a_n}^{b_n}g(y',s)\,ds
		\]
		belongs to $C^1_c(Q')$, with support in $S'$, and $\int_{Q'}G\,dy'=\int_Q g\,dy=0$. By the
		induction hypothesis there is $u\in C^1_c(Q';\R^{n-1})$ with $\dive'u=G$. Define
		\[
		v_i(y)=u_i(y')\,\tau(y_n)\quad(1\le i\le n-1),\qquad
		v_n(y)=\int_{a_n}^{y_n}\bigl[g(y',s)-G(y')\tau(s)\bigr]\,ds .
		\]
		All components are of class $C^1$. The component $v_n$ vanishes if $y'\notin S'$, if $y_n$ lies
		below $I$, and also if $y_n$ lies above $I$, because then the integral equals
		$G(y')-G(y')\int\tau=0$. Hence $v\in C^1_c(Q;\R^n)$, and
		\[
		\dive v=\tau\,\dive'u+g-G\tau=g .\qedhere
		\]
	\end{proof}
	
	For an $n\times n$ matrix $A$ let $\cof A$ be its cofactor matrix, so that
	$(\cof A)_{ij}=\partial\det A/\partial a_{ij}$ and
	\begin{equation}\label{eq:laplace}
		\sum_{j=1}^n a_{kj}(\cof A)_{ij}=\delta_{ik}\det A\qquad(1\le i,k\le n).
	\end{equation}
	
	\begin{lemma}[Divergence identity]\label{lem:div}
		Let $\Omega\subset\R^n$ be a bounded open set, let $\phi\in C(\cl\Omega;\R^n)\cap
		C^1(\Omega;\R^n)$, and let $v\in C^1_c(\R^n;\R^n)$ with $\supp
		v\cap\phi(\bd\Omega)=\varnothing$. Then
		\[
		\int_\Omega(\dive v)(\phi(x))\,J_\phi(x)\,dx=0 .
		\]
	\end{lemma}
	
	\begin{proof}
		The set $K=\{x\in\cl\Omega:\phi(x)\in\supp v\}$ is compact and does not meet $\bd\Omega$, so it
		is a compact subset of $\Omega$, and the integrand vanishes outside $K$. If $K=\varnothing$ there
		is nothing to prove.
		
		\emph{Step 1: the Piola identity.} Let $\phi\in C^2(\Omega;\R^n)$. We claim that
		\begin{equation}\label{eq:piola}
			\sum_{j=1}^n\partial_j\bigl[(\cof D\phi)_{ij}\bigr]=0\qquad(1\le i\le n).
		\end{equation}
		Indeed, by the chain rule the left-hand side equals
		$\sum_{j,k,l}D_{ij,kl}(D\phi)\,\partial_j\partial_l\phi_k$, where
		$D_{ij,kl}(A)=\partial^2\det A/\partial a_{ij}\partial a_{kl}$. Since the determinant is a
		multilinear alternating function of the columns of $A$, $D_{ij,kl}(A)$ is, for $j\ne l$, the
		determinant of the matrix obtained from $A$ by replacing column $j$ by the $i$-th unit vector
		and column $l$ by the $k$-th unit vector, and it is zero for $j=l$. Exchanging the two columns
		shows that $D_{ij,kl}=-D_{il,kj}$. As $\partial_j\partial_l\phi_k$ is symmetric in $(j,l)$, the
		sum vanishes.
		
		\emph{Step 2: the case $\phi\in C^2(\Omega;\R^n)$.} Put $w_j(x)=\sum_i(\cof
		D\phi(x))_{ij}\,v_i(\phi(x))$. Then $w\in C^1(\Omega;\R^n)$ vanishes outside $K$, and by
		\eqref{eq:piola} and \eqref{eq:laplace},
		\[
		\dive w=\sum_{i,j,k}(\cof D\phi)_{ij}\,\partial_j\phi_k\,(\partial_kv_i)(\phi)
		=\sum_{i,k}\delta_{ik}\,J_\phi\,(\partial_kv_i)(\phi)=(\dive v)(\phi)\,J_\phi .
		\]
		Extending $w$ by zero we get $\int_\Omega(\dive v)(\phi)J_\phi\,dx=\int_{\R^n}\dive w\,dx=0$.
		
		\emph{Step 3: the general case.} Let $4\rho=\dist(K,\R^n\setminus\Omega)>0$ and put
		$U=\{x:\dist(x,K)<\rho\}$, $\Omega'=\{x:\dist(x,K)<2\rho\}$, so that
		$K\subset U\subset\cl U\subset\Omega'$ and $\cl{\Omega'}\subset\Omega$. For $0<\delta<\rho$ let
		$\phi_\delta=\eta_\delta*\phi$ be a standard mollification of $\phi$; it is smooth in a
		neighbourhood of $\cl{\Omega'}$, and $\phi_\delta\to\phi$, $D\phi_\delta\to D\phi$ uniformly on
		$\cl{\Omega'}$ as $\delta\to 0$. The compact set $\phi(\cl{\Omega'}\setminus U)$ is disjoint from
		$\supp v$; let $2\sigma>0$ be the distance between them. For $\delta$ so small that
		$\abs{\phi_\delta-\phi}<\sigma$ on $\cl{\Omega'}$ we have $v\circ\phi_\delta=0$ on
		$\cl{\Omega'}\setminus U$, in particular $\supp v\cap\phi_\delta(\bd\Omega')=\varnothing$. By
		Step 2 applied to $\phi_\delta$ on $\Omega'$,
		\[
		\int_{\Omega'}(\dive v)(\phi_\delta(x))\,J_{\phi_\delta}(x)\,dx=0 .
		\]
		Letting $\delta\to 0$, the integrand converges uniformly on $\cl{\Omega'}$ to
		$(\dive v)(\phi)J_\phi$, which vanishes outside $K\subset\Omega'$. This proves the lemma.
	\end{proof}
	
	\subsection{The degree of a \texorpdfstring{$C^1$}{C1} map}
	
	Throughout the rest of this section, $\Omega\subset\R^n$ is a nonempty bounded open set and
	\[
	\cA(\Omega)=C(\cl\Omega;\R^n)\cap C^1(\Omega;\R^n).
	\]
	
	\begin{definition}[Admissible pairs]\label{def:admissible}
		Let $\phi\in\cA(\Omega)$ and $p\in\R^n\setminus\phi(\bd\Omega)$. A pair $(Q,f)$ is
		\emph{admissible for $\phi$ and $p$} if $Q$ is an open box with $p\in Q$ and
		$Q\cap\phi(\bd\Omega)=\varnothing$, and $f\in C^1_c(Q)$ satisfies $\int_{\R^n}f(y)\,dy=1$.
	\end{definition}
	
	Since $\phi(\bd\Omega)$ is compact and does not contain $p$, admissible pairs exist: every
	sufficiently small open cube centred at $p$ can serve as $Q$. In this section the letter $f$
	always denotes such a function and not the map of the Introduction. In the language of
	differential forms, $\mu=f(y)\,dy_1\wedge\dots\wedge dy_n$ is an $n$-form of total mass one
	supported near $p$ and away from $\phi(\bd\Omega)$, and $f(\phi(x))J_\phi(x)\,dx$ is its
	pull-back $\phi^*\mu$. If $(Q,f)$ is admissible, the function $x\mapsto f(\phi(x))J_\phi(x)$
	is continuous on $\Omega$ and vanishes outside a compact subset of $\Omega$.
	
	\begin{proposition}\label{prop:welldef}
		Let $\phi\in\cA(\Omega)$ and $p\notin\phi(\bd\Omega)$. The number
		\[
		\int_\Omega f(\phi(x))\,J_\phi(x)\,dx
		\]
		is the same for all pairs $(Q,f)$ admissible for $\phi$ and $p$.
	\end{proposition}
	
	\begin{proof}
		Let $(Q,f_1)$ and $(Q,f_2)$ be admissible with the same box. Then $g=f_1-f_2\in C^1_c(Q)$ has
		integral zero, so by Lemma~\ref{lem:poincare} there is $v\in C^1_c(Q;\R^n)$ with $\dive v=g$.
		As $\supp v\subset Q$ does not meet $\phi(\bd\Omega)$, Lemma~\ref{lem:div} gives
		$\int_\Omega(f_1-f_2)(\phi)J_\phi\,dx=0$. If $(Q_1,f_1)$ and $(Q_2,f_2)$ are admissible with
		different boxes, then $Q_1\cap Q_2$ is an open box containing $p$; choose $f_3\in C^1_c(Q_1\cap
		Q_2)$ with integral one. The pair $(Q_i,f_3)$ is admissible for $i=1,2$, and the first case
		gives $\int f_1(\phi)J_\phi=\int f_3(\phi)J_\phi=\int f_2(\phi)J_\phi$.
	\end{proof}
	
	\begin{definition}[Degree of a $C^1$ map]\label{def:degC1}
		Let $\phi\in\cA(\Omega)$ and $p\in\R^n\setminus\phi(\bd\Omega)$. The \emph{degree of $\phi$ on
			$\Omega$ with respect to $p$} is
		\[
		\deg(\phi,\Omega,p)=\int_\Omega f(\phi(x))\,J_\phi(x)\,dx ,
		\]
		where $(Q,f)$ is any pair admissible for $\phi$ and $p$.
	\end{definition}
	
	\subsection{Properties of the degree of a \texorpdfstring{$C^1$}{C1} map}
	
	\begin{theorem}[Normalisation]\label{thm:norm}
		For the identity map,
		\[
		\deg(\id,\Omega,p)=\begin{cases}1,& p\in\Omega,\\ 0,& p\in\R^n\setminus\cl\Omega .\end{cases}
		\]
	\end{theorem}
	
	\begin{proof}
		Here $\id(\bd\Omega)=\bd\Omega$. If $p\in\Omega$, choose an open box $Q$ with $p\in
		Q\subset\Omega$ and $f\in C^1_c(Q)$ with integral one; then
		$\deg(\id,\Omega,p)=\int_\Omega f\,dx=1$. If $p\notin\cl\Omega$, choose $Q\ni p$ disjoint from
		$\cl\Omega$; then $\int_\Omega f\,dx=0$.
	\end{proof}
	
	\begin{theorem}[Solution property]\label{thm:solC1}
		Let $\phi\in\cA(\Omega)$ and $p\notin\phi(\bd\Omega)$. If $\deg(\phi,\Omega,p)\ne 0$, then the
		equation $\phi(x)=p$ has a solution in $\Omega$.
	\end{theorem}
	
	\begin{proof}
		We prove the contrapositive. If $p\notin\phi(\Omega)$, then $p\notin\phi(\cl\Omega)$, and since
		$\phi(\cl\Omega)$ is compact there is an open box $Q\ni p$ with $Q\cap\phi(\cl\Omega)=\varnothing$.
		For $f\in C^1_c(Q)$ with integral one, the pair $(Q,f)$ is admissible and $f\circ\phi\equiv 0$
		on $\Omega$, so $\deg(\phi,\Omega,p)=0$.
	\end{proof}
	
	\begin{theorem}[Local constancy in $p$]\label{thm:localC1}
		Let $(Q,f)$ be admissible for $\phi\in\cA(\Omega)$ and $p$. Then
		$\deg(\phi,\Omega,p')=\deg(\phi,\Omega,p)$ for every $p'\in Q$.
	\end{theorem}
	
	\begin{proof}
		If $p'\in Q$, then $(Q,f)$ is also admissible for $\phi$ and $p'$.
	\end{proof}
	
	\begin{lemma}\label{lem:finite}
		Let $\phi\in\cA(\Omega)$ and let $p\notin\phi(\bd\Omega)$ be a regular value of $\phi|_\Omega$.
		Then $\phi^{-1}(p)$ is a finite subset of $\Omega$.
	\end{lemma}
	
	\begin{proof}
		The set $\phi^{-1}(p)=\{x\in\cl\Omega:\phi(x)=p\}$ is compact and contained in $\Omega$. If
		$x\in\phi^{-1}(p)$, then $J_\phi(x)\neq 0$, and by the inverse function theorem $\phi$ is
		injective in a neighbourhood of $x$; hence $x$ is an isolated point of $\phi^{-1}(p)$. A compact
		set all of whose points are isolated is finite.
	\end{proof}
	
	\begin{theorem}[Regular value formula]\label{thm:regular}
		Let $\phi\in\cA(\Omega)$ and let $p\notin\phi(\bd\Omega)$ be a regular value of $\phi|_\Omega$,
		with $\phi^{-1}(p)=\{x_1,\dots,x_m\}$, $m\ge 0$. Then
		\[
		\deg(\phi,\Omega,p)=\sum_{j=1}^m\sgn J_\phi(x_j).
		\]
	\end{theorem}
	
	\begin{proof}
		If $m=0$ the degree is zero by Theorem~\ref{thm:solC1}. Let $m\ge1$. By the inverse function
		theorem there are pairwise disjoint open neighbourhoods $N_j\subset\Omega$ of the points $x_j$
		such that $\phi|_{N_j}$ is a $C^1$ diffeomorphism onto the open set $\phi(N_j)$ and $J_\phi$ has
		constant sign on $N_j$. The set $A=\cl\Omega\setminus\bigcup_jN_j$ is compact and
		$p\notin\phi(A)$. Hence
		\[
		W=\bigcap_{j=1}^m\phi(N_j)\setminus\phi(A)
		\]
		is an open neighbourhood of $p$. Choose an open box $Q$ with $p\in Q\subset W$ and $f\in
		C^1_c(Q)$ with integral one. As $\bd\Omega\subset A$, the pair $(Q,f)$ is admissible, and
		$f\circ\phi$ vanishes on $A$. By the change of variables $y=\phi(x)$ on each $N_j$,
		\[
		\deg(\phi,\Omega,p)=\sum_{j=1}^m\int_{N_j}f(\phi(x))J_\phi(x)\,dx
		=\sum_{j=1}^m\sgn J_\phi(x_j)\int_{\phi(N_j)}f(y)\,dy=\sum_{j=1}^m\sgn J_\phi(x_j),
		\]
		because $\supp f\subset Q\subset\phi(N_j)$ for every $j$.
	\end{proof}
	
	\begin{corollary}[Integrality]\label{cor:integer}
		For $\phi\in\cA(\Omega)$ and $p\notin\phi(\bd\Omega)$, $\deg(\phi,\Omega,p)$ is an integer.
	\end{corollary}
	
	\begin{proof}
		Let $(Q,f)$ be admissible. By Lemma~\ref{lem:sard}, $Q$ contains a regular value $p'$ of
		$\phi|_\Omega$. By Theorems~\ref{thm:localC1} and~\ref{thm:regular},
		$\deg(\phi,\Omega,p)=\deg(\phi,\Omega,p')\in\Z$.
	\end{proof}
	
	\begin{theorem}[Invariance under linear homotopies]\label{thm:linhom}
		Let $\phi_0,\phi_1\in\cA(\Omega)$, $p\in\R^n$, and $\phi_t=(1-t)\phi_0+t\phi_1$. If
		$p\notin\phi_t(\bd\Omega)$ for all $t\in[0,1]$, then
		$\deg(\phi_0,\Omega,p)=\deg(\phi_1,\Omega,p)$.
	\end{theorem}
	
	\begin{proof}
		Put $d(t)=\deg(\phi_t,\Omega,p)$. By Corollary~\ref{cor:integer}, $d$ is integer-valued, so it
		suffices to show that $d$ is continuous on $[0,1]$. Let $L=\max_{\cl\Omega}\abs{\phi_1-\phi_0}$;
		we may assume $L>0$. Fix $t_0\in[0,1]$. Choose an open box $Q\ni p$ with
		$\cl Q\cap\phi_{t_0}(\bd\Omega)=\varnothing$, a function $f\in C^1_c(Q)$ with integral one, and
		let $2\eta=\dist(\cl Q,\phi_{t_0}(\bd\Omega))>0$ and $S=\supp f$. For
		$\abs{t-t_0}<\eta/L$ we have $\abs{\phi_t-\phi_{t_0}}<\eta$ on $\cl\Omega$. Hence
		$Q\cap\phi_t(\bd\Omega)=\varnothing$, the pair $(Q,f)$ is admissible for $\phi_t$ and $p$, and
		$f(\phi_t(x))=0$ unless $x$ belongs to the set
		\[
		K=\{x\in\cl\Omega:\dist(\phi_{t_0}(x),S)\le\eta\},
		\]
		which is compact and contained in $\Omega$. Therefore
		\[
		d(t)=\int_K f(\phi_t(x))\,\det\bigl((1-t)D\phi_0(x)+tD\phi_1(x)\bigr)\,dx
		\qquad\text{for } \abs{t-t_0}<\eta/L .
		\]
		The integrand is continuous in $(t,x)\in[0,1]\times K$, hence $d$ is continuous at $t_0$.
	\end{proof}
	
	\subsection{The degree of a continuous map}
	
	\begin{definition}[Brouwer degree]\label{def:degcont}
		Let $\phi\in C(\cl\Omega;\R^n)$, $p\in\R^n\setminus\phi(\bd\Omega)$ and
		$r=\dist(p,\phi(\bd\Omega))>0$. We define
		\[
		\deg(\phi,\Omega,p)=\deg(\psi,\Omega,p),
		\]
		where $\psi\in\cA(\Omega)$ is any map with $\max_{\cl\Omega}\abs{\psi-\phi}<r$.
	\end{definition}
	
	Such maps exist by the Weierstrass approximation theorem (one may take $\psi$ polynomial), and
	$p\notin\psi(\bd\Omega)$. If $\psi_0,\psi_1$ are two such maps, then
	$\abs{(1-t)\psi_0+t\psi_1-\phi}<r$ on $\bd\Omega$, so $p\notin((1-t)\psi_0+t\psi_1)(\bd\Omega)$
	for all $t$ and $\deg(\psi_0,\Omega,p)=\deg(\psi_1,\Omega,p)$ by Theorem~\ref{thm:linhom}. Thus
	the definition is consistent, and for $\phi\in\cA(\Omega)$ it agrees with
	Definition~\ref{def:degC1} (take $\psi=\phi$).
	
	\begin{theorem}[Properties of the Brouwer degree]\label{thm:degcont}
		Let $\Omega\subset\R^n$ be a nonempty bounded open set, $\phi\in C(\cl\Omega;\R^n)$ and
		$p\in\R^n\setminus\phi(\bd\Omega)$.
		\begin{enumerate}[label=\textup{(\roman*)}]
			\item \textup{(Integrality and normalisation.)} $\deg(\phi,\Omega,p)\in\Z$;
			$\deg(\id,\Omega,p)=1$ if $p\in\Omega$ and $\deg(\id,\Omega,p)=0$ if $p\notin\cl\Omega$.
			\item \textup{(Solution property.)} If $\deg(\phi,\Omega,p)\neq 0$, then $\phi(x)=p$ has a
			solution in $\Omega$.
			\item \textup{(Homotopy invariance.)} If $H\colon[0,1]\times\cl\Omega\to\R^n$ is continuous
			and $p\notin H(t,\bd\Omega)$ for all $t\in[0,1]$, then $\deg(H(t,\cdot),\Omega,p)$ is
			independent of $t$.
			\item \textup{(Local constancy.)} $\deg(\phi,\Omega,p)=\deg(\phi-p,\Omega,0)$, and
			$\deg(\phi,\Omega,\cdot)$ is constant on each connected component of
			$\R^n\setminus\phi(\bd\Omega)$.
			\item \textup{(Dependence on boundary values.)} If $\tilde\phi\in C(\cl\Omega;\R^n)$ and
			$\tilde\phi=\phi$ on $\bd\Omega$, then $\deg(\tilde\phi,\Omega,p)=\deg(\phi,\Omega,p)$.
			\item \textup{(Regular value formula.)} If $\phi\in\cA(\Omega)$ and $p$ is a regular value of
			$\phi|_\Omega$, then $\deg(\phi,\Omega,p)=\sum_{x\in\phi^{-1}(p)}\sgn J_\phi(x)$.
		\end{enumerate}
	\end{theorem}
	
	\begin{proof}
		(i) and (vi) follow from Corollary~\ref{cor:integer} and Theorems~\ref{thm:norm}
		and~\ref{thm:regular}, since the degree of $\phi$ is the degree of some $\psi\in\cA(\Omega)$,
		and $\psi=\phi$ is allowed when $\phi\in\cA(\Omega)$.
		
		(ii) Suppose $p\notin\phi(\Omega)$. Then $\rho=\dist(p,\phi(\cl\Omega))>0$ and
		$\rho\le r=\dist(p,\phi(\bd\Omega))$. Choose $\psi\in\cA(\Omega)$ with
		$\max_{\cl\Omega}\abs{\psi-\phi}<\rho$. Then $p\notin\psi(\cl\Omega)$, so
		$\deg(\phi,\Omega,p)=\deg(\psi,\Omega,p)=0$ by Theorem~\ref{thm:solC1}.
		
		(iii) The set $H([0,1]\times\bd\Omega)$ is compact and does not contain $p$; let $r>0$ be its
		distance to $p$. By uniform continuity there is $\delta>0$ such that
		$\abs{H(s,x)-H(t,x)}<r/3$ for all $x\in\cl\Omega$ whenever $\abs{s-t}\le\delta$. Fix
		$t_0\in[0,1]$ and choose $\psi\in\cA(\Omega)$ with
		$\max_{\cl\Omega}\abs{\psi-H(t_0,\cdot)}<r/3$. For $\abs{t-t_0}\le\delta$ we have
		$\max_{\cl\Omega}\abs{\psi-H(t,\cdot)}<2r/3<\dist(p,H(t,\bd\Omega))$, so by
		Definition~\ref{def:degcont} $\deg(H(t,\cdot),\Omega,p)=\deg(\psi,\Omega,p)$. Thus
		$t\mapsto\deg(H(t,\cdot),\Omega,p)$ is locally constant on $[0,1]$, hence constant.
		
		(iv) If $(Q,f)$ is admissible for $\psi\in\cA(\Omega)$ and $p$, then $(Q-p,f(\cdot+p))$ is
		admissible for $\psi-p$ and $0$ and gives the same integral; this proves the first assertion
		for $\psi$, and then for $\phi$ by approximation. Next let
		$\abs{p'-p}<r=\dist(p,\phi(\bd\Omega))$. The homotopy $H(t,x)=\phi(x)-p-t(p'-p)$ does not
		vanish on $\bd\Omega$, so by (iii) $\deg(\phi-p,\Omega,0)=\deg(\phi-p',\Omega,0)$, that is,
		$\deg(\phi,\Omega,p)=\deg(\phi,\Omega,p')$. Hence $\deg(\phi,\Omega,\cdot)$ is locally
		constant on the open set $\R^n\setminus\phi(\bd\Omega)$, and therefore constant on its
		components.
		
		(v) Apply (iii) to $H(t,x)=(1-t)\phi(x)+t\tilde\phi(x)$, which equals $\phi$ on $\bd\Omega$.
	\end{proof}
	
	\subsection{Brouwer's fixed point theorem}
	
	\begin{theorem}[Brouwer~\cite{Bro12}]\label{thm:brouwer}
		Let $C\subset\R^n$ be a nonempty convex compact set. Every continuous map $T\colon C\to C$ has a
		fixed point.
	\end{theorem}
	
	\begin{proof}
		\emph{The case $C=\cl B(0,R)$, $R>0$.} If $T$ has a fixed point on $\bd B(0,R)$ we are done.
		Otherwise consider $H(t,x)=x-tT(x)$ on $[0,1]\times\cl B(0,R)$. If $H(t,x)=0$ with
		$\abs{x}=R$, then $R=t\abs{T(x)}\le tR$, so $t=1$ and $T(x)=x$, which was excluded. By
		Theorem~\ref{thm:degcont}(iii) and (i), $\deg(\id-T,B(0,R),0)=\deg(\id,B(0,R),0)=1$, and by
		(ii) there is $x$ with $x=T(x)$.
		
		\emph{The general case.} Choose $R>0$ with $C\subset\cl B(0,R)$ and let $P\colon\R^n\to C$ be the
		metric projection onto $C$ (Lemma~\ref{lem:proj} below, whose proof is independent of this
		section). Then $T\circ P$ maps $\cl B(0,R)$ continuously into $C\subset\cl B(0,R)$, so it has
		a fixed point $x=T(P(x))\in C$. Then $P(x)=x$ and $T(x)=x$.
	\end{proof}
	
	\subsection{Remarks on manifolds}\label{subsec:manifolds}
	
	The degree can be defined in the same way for maps between manifolds, and this is the setting
	of \cite[Chapter~1]{Nir01}. Let $M$ and $N$ be oriented smooth manifolds of dimension $n$,
	assumed Hausdorff and second countable, let $X\subset M$ be an open set with compact closure,
	let $\phi\colon\cl X\to N$ be continuous and of class $C^1$ on $X$, and let
	$p\in N\setminus\phi(\bd X)$. A smooth $n$-form $\mu$ on $N$ is admissible for $\phi$ and $p$ if
	its support is a compact subset of a coordinate box around $p$ (an open set that a positively
	oriented chart maps onto an open box of $\R^n$) which does not meet $\phi(\bd X)$, and if
	$\int_N\mu=1$. One then sets
	\[
	\deg(\phi,X,p)=\int_X\phi^*\mu .
	\]
	In local coordinates $\mu=f(y)\,dy_1\wedge\dots\wedge dy_n$ and
	$\phi^*\mu=f(\phi(x))J_\phi(x)\,dx_1\wedge\dots\wedge dx_n$, which is
	Definition~\ref{def:degC1}. The independence of $\mu$ rests on the same two facts: the
	Poincar\'e lemma in a box (Lemma~\ref{lem:poincare}, which gives $\mu_1-\mu_2=d\omega$ with
	$\omega$ compactly supported in the box) and, for $\phi$ of class $C^2$, the identity
	$\phi^*(d\omega)=d(\phi^*\omega)$ together with Stokes' theorem; the $C^1$ case follows by
	approximation (Lemma~\ref{lem:div}). Two coordinate boxes around $p$ are compared through a
	third one contained in their intersection, as in the proof of Proposition~\ref{prop:welldef}.
	We refer to \cite[Chapter~1]{Nir01} and \cite{OR09} for this generality, which is not needed
	for the applications below.
	
	We add two comments on the hypotheses in this setting. First, the orientations are essential:
	they are needed to integrate $n$-forms and to give a sign to $J_\phi$. Second, the integration
	of forms on a manifold requires partitions of unity. These exist on every paracompact Hausdorff
	space, that is, on every Hausdorff space in which each open cover has a locally finite open
	refinement. All metrizable spaces are paracompact \cite[Theorem~41.4]{Mun14}, in particular all
	second countable manifolds.
	\section{Preliminaries on convex sets}\label{sec:convex}
	
	We collect the elementary facts on convex sets that are used below; general references are
	\cite{Roc70,Sch14}. The short proofs are included to keep the paper self-contained.
	
	\begin{lemma}[Metric projection]\label{lem:proj}
		Let $C\subset\R^n$ be a nonempty closed convex set. For every $z\in\R^n$ there is a unique point
		$P(z)\in C$ with $\abs{z-P(z)}=\dist(z,C)$. It is characterised by
		\begin{equation}\label{eq:proj}
			P(z)\in C\qquad\text{and}\qquad\ip{z-P(z)}{y-P(z)}\le 0\quad\text{for all } y\in C ,
		\end{equation}
		and the map $P\colon\R^n\to C$ satisfies $\abs{P(z)-P(z')}\le\abs{z-z'}$ for all $z,z'$.
	\end{lemma}
	
	\begin{proof}
		A nearest point exists because $y\mapsto\abs{z-y}$ attains its minimum on the compact set
		$C\cap\cl B(z,R)$ for $R$ large. Let $x\in C$ be a nearest point and $y\in C$. For $t\in(0,1]$
		the point $x+t(y-x)$ belongs to $C$, so
		$\abs{z-x}^2\le\abs{z-x-t(y-x)}^2=\abs{z-x}^2-2t\ip{z-x}{y-x}+t^2\abs{y-x}^2$; dividing by $t$
		and letting $t\to 0$ gives $\ip{z-x}{y-x}\le 0$. Conversely, if $x\in C$ satisfies
		$\ip{z-x}{y-x}\le 0$ for all $y\in C$, then
		$\abs{z-y}^2=\abs{z-x}^2-2\ip{z-x}{y-x}+\abs{y-x}^2\ge\abs{z-x}^2+\abs{y-x}^2$, so $x$ is the
		unique nearest point. Finally, adding the inequalities $\ip{z-P(z)}{P(z')-P(z)}\le 0$ and
		$\ip{z'-P(z')}{P(z)-P(z')}\le 0$ gives
		$\abs{P(z)-P(z')}^2\le\ip{z-z'}{P(z)-P(z')}\le\abs{z-z'}\,\abs{P(z)-P(z')}$.
	\end{proof}
	
	In the sequel $P=P_C$ always denotes the metric projection onto the convex set under
	consideration.
	
	\begin{definition}[Normal and tangent cones]\label{def:cones}
		Let $C\subset\R^n$ be a nonempty closed convex set and $x\in C$. The \emph{normal cone} and the
		\emph{tangent cone} of $C$ at $x$ are
		\[
		\NC(x)=\{v\in\R^n:\ip{v}{y-x}\le 0\ \text{for all } y\in C\},\qquad
		\TC(x)=\cl{\{t(y-x): y\in C,\ t\ge 0\}} .
		\]
		For a set $K\subset\R^n$, $K^\circ=\{v:\ip{v}{w}\le 0\ \text{for all } w\in K\}$ is its polar
		cone.
	\end{definition}
	
	Both $\NC(x)$ and $\TC(x)$ are closed convex cones, and $C\subset x+\TC(x)$.
	
	\begin{lemma}\label{lem:cones}
		Let $C\subset\R^n$ be a nonempty closed convex set and $x\in C$.
		\begin{enumerate}[label=\textup{(\alph*)}]
			\item For $z\in\R^n$: $P(z)=x$ if and only if $z-x\in\NC(x)$.
			\item $\NC(x)=\TC(x)^\circ$ and $\TC(x)=\NC(x)^\circ$. In particular $\ip{v}{w}\le 0$ for
			$v\in\NC(x)$, $w\in\TC(x)$, and $\NC(x)\cap\TC(x)=\{0\}$.
			\item $\NC(x)=\{0\}$ if and only if $x\in\inte C$.
			\item If $z\notin C$, then $P(z)\in\bd C$.
			\item If $0\in C$ and $v\in\NC(x)$, then $\ip{v}{x}\ge 0$. If moreover $\ip{v}{x}=0$, then
			$v\in\NC(0)$.
		\end{enumerate}
	\end{lemma}
	
	\begin{proof}
		(a) is a restatement of \eqref{eq:proj}.
		
		(b) The first equality is immediate from the definitions. For the second we show that
		$K^{\circ\circ}=K$ for every closed convex cone $K$. Clearly $K\subset K^{\circ\circ}$. Let
		$w\notin K$, $k=P_K(w)$ and $\nu=w-k\neq 0$. By \eqref{eq:proj}, $\ip{\nu}{y-k}\le 0$ for all
		$y\in K$; taking $y=0$ and $y=2k$ gives $\ip{\nu}{k}=0$, hence $\ip{\nu}{y}\le 0$ for all
		$y\in K$, that is, $\nu\in K^\circ$. But $\ip{\nu}{w}=\abs{\nu}^2>0$, so $w\notin
		K^{\circ\circ}$. Finally, if $v\in\NC(x)\cap\TC(x)$ then $\abs{v}^2\le 0$.
		
		(c) If $\cl B(x,\delta)\subset C$ and $v\in\NC(x)$, $v\ne 0$, then $y=x+\delta v/\abs{v}\in C$
		gives $\delta\abs{v}\le 0$, a contradiction. If $x\in\bd C$, choose $z_k\notin C$ with $z_k\to
		x$ and put $x_k=P(z_k)$, $v_k=(z_k-x_k)/\abs{z_k-x_k}$. Then $v_k\in\NC(x_k)$ by (a),
		$\abs{x_k-x}\le\abs{z_k-x}\to 0$, and a subsequence of $(v_k)$ converges to a unit vector $v$.
		Passing to the limit in $\ip{v_k}{y-x_k}\le 0$ gives $v\in\NC(x)$.
		
		(d) If $z\notin C$, then $z-P(z)$ is a nonzero element of $\NC(P(z))$ by (a), so
		$P(z)\notin\inte C$ by (c).
		
		(e) Taking $y=0$ in the definition of $\NC(x)$ gives $\ip{v}{x}\ge 0$. If $\ip{v}{x}=0$, then
		$\ip{v}{y}=\ip{v}{y-x}\le 0$ for all $y\in C$.
	\end{proof}
	
	\begin{lemma}[Parallel bodies]\label{lem:parallel}
		Let $C\subset\R^n$ be a nonempty convex compact set, $d_C(z)=\dist(z,C)$, and $\eps>0$. The set
		\[
		C_\eps=C+\eps\cl B(0,1)=\{z\in\R^n: d_C(z)\le\eps\}
		\]
		is convex and compact, $\inte C_\eps=\{d_C<\eps\}\supset C$ and $\bd C_\eps=\{d_C=\eps\}$. If
		$z\in\bd C_\eps$, then $P(z)\in\bd C$ and $\abs{z-P(z)}=\eps$.
	\end{lemma}
	
	\begin{proof}
		If $d_C(z)\le\eps$ then $z=P(z)+(z-P(z))\in C+\eps\cl B(0,1)$, and conversely every point
		$x+\eps u$ with $x\in C$, $\abs{u}\le 1$ has distance at most $\eps$ from $C$. A Minkowski sum
		of convex compact sets is convex and compact. The function $d_C$ is continuous (indeed
		$1$-Lipschitz), so $\{d_C<\eps\}$ is an open subset of $C_\eps$. If $d_C(z)=\eps$, let
		$z_t=z+t(z-P(z))$ for $t>0$. Then $z_t-P(z)=(1+t)(z-P(z))\in\NC(P(z))$, so $P(z_t)=P(z)$ by
		Lemma~\ref{lem:cones}(a) and $d_C(z_t)=(1+t)\eps>\eps$. Thus $z$ is a limit of points outside
		$C_\eps$, that is, $z\in\bd C_\eps$. This proves the description of the interior and of the
		boundary, and the last assertion follows from Lemma~\ref{lem:cones}(d).
	\end{proof}
	
	A \emph{convex body} is a convex compact set with nonempty interior.
	
	\begin{lemma}\label{lem:body}
		Let $C\subset\R^n$ be a convex body with $0\in C$.
		\begin{enumerate}[label=\textup{(\alph*)}]
			\item If $q\in\inte C$ and $x\in C$, then $(1-t)x+tq\in\inte C$ for all $t\in(0,1]$. Consequently
			$\cl{\inte C}=C$ and $\bd(\inte C)=\bd C$.
			\item $\inte\TC(0)=\{t q: t>0,\ q\in\inte C\}$.
			\item If $\nu\in\NC(0)\setminus\{0\}$ and $w\in\inte\TC(0)$, then $\ip{\nu}{w}<0$.
		\end{enumerate}
	\end{lemma}
	
	\begin{proof}
		(a) If $B(q,r)\subset C$, then $B((1-t)x+tq,tr)=(1-t)x+tB(q,r)\subset C$ by convexity. Letting
		$t\to 0$ shows $x\in\cl{\inte C}$, and then $\bd(\inte C)=\cl{\inte C}\setminus\inte
		C=C\setminus\inte C=\bd C$.
		
		(b) The set on the right is open and contained in $\TC(0)$. Conversely let $w\in\inte\TC(0)$,
		and fix $q\in\inte C$ and $r>0$ with $B(q,r)\subset C$. For $\delta>0$ small, $w-\delta q$
		belongs to $\TC(0)$, so there are $t\ge 0$ and $c\in C$ with $\abs{w-\delta q-tc}<\delta r$.
		By convexity
		\[
		B(tc+\delta q,\delta r)=tc+\delta B(q,r)\subset tC+\delta C=(t+\delta)C ,
		\]
		and $w$ belongs to the open ball on the left. Hence $w/(t+\delta)\in\inte C$.
		
		(c) We have $\ip{\nu}{w}\le 0$ by Lemma~\ref{lem:cones}(b). If $\ip{\nu}{w}=0$, then
		$w+\delta\nu\in\TC(0)$ for small $\delta>0$ would give
		$\ip{\nu}{w+\delta\nu}=\delta\abs{\nu}^2>0$, a contradiction.
	\end{proof}
	
	\section{The classical case: the origin in the interior}\label{sec:classical}
	
	We begin with the following two statements. The Question of the Introduction is the analogue of
	the second one in which the origin lies on the boundary of $C$ and not in its interior.
	
	\begin{problem}\label{prob:1}
		Let $f\colon\cl B(0,1)\to\cl B(0,1)\subset\R^n$ be a continuous map satisfying
		$\ip{x}{f(x)}\le 0$ for all $x\in\bd B(0,1)$. Then the equation $f(x)=0$ has a solution in
		$\cl B(0,1)$.
	\end{problem}
	
	\begin{problem}\label{prob:2}
		Let $C\subset\R^n$ be a nonempty convex, closed and bounded set with $0\in\inte C$, and let
		$f\colon C\to C$ be a continuous map satisfying $\ip{x}{f(x)}\le 0$ for all $x\in\bd C$. Then the
		equation $f(x)=0$ has a solution in $C$.
	\end{problem}
	
	Both are special cases of the next theorem, in which the map is not required to send the set
	into itself.
	
	\begin{theorem}[Poincar\'e--Bohl, Hadamard]\label{thm:classical}
		Let $K\subset\R^n$ be a convex compact set with $0\in\inte K$, and let $g\colon K\to\R^n$ be
		continuous with $\ip{x}{g(x)}\le 0$ for all $x\in\bd K$. Then $g$ has a zero in $K$. Moreover, if
		$g$ has no zero on $\bd K$, then $\deg(g,\inte K,0)=(-1)^n$.
	\end{theorem}
	
	\begin{proof}
		Let $\Omega=\inte K$; then $\cl\Omega=K$ and $\bd\Omega=\bd K$ by Lemma~\ref{lem:body}(a). If
		$g$ has a zero on $\bd K$ there is nothing to prove, so assume it has none. Consider the
		homotopy
		\[
		H\colon[0,1]\times K\to\R^n,\qquad H(t,x)=t\,g(x)-(1-t)\,x .
		\]
		We claim that $H(t,x)\neq 0$ for all $(t,x)\in[0,1]\times\bd K$. Suppose $H(t,x)=0$ with
		$x\in\bd K$.
		\begin{itemize}
			\item If $t=0$, then $x=0$, which is impossible because $0\in\inte K$.
			\item If $t=1$, then $g(x)=0$, contrary to the assumption.
			\item If $t\in(0,1)$, then $g(x)=\frac{1-t}{t}\,x$ and
			$\ip{x}{g(x)}=\frac{1-t}{t}\abs{x}^2>0$, since $x\neq 0$; this contradicts the sign condition.
		\end{itemize}
		By homotopy invariance (Theorem~\ref{thm:degcont}(iii)),
		$\deg(g,\Omega,0)=\deg(-\id,\Omega,0)$. The map $-\id$ is of class $C^1$, the point $0$ is a
		regular value, its only preimage is $0\in\Omega$, and $J_{-\id}=(-1)^n$. By the regular value
		formula (Theorem~\ref{thm:degcont}(vi)), $\deg(-\id,\Omega,0)=(-1)^n\neq 0$. By the solution
		property (Theorem~\ref{thm:degcont}(ii)), $g$ has a zero in $\Omega$.
	\end{proof}
	
	\begin{remark}\label{rem:classical}
		(1) The proof never uses a hypothesis of the form $g(K)\subset K$. In
		Problems~\ref{prob:1} and~\ref{prob:2} the assumption that $f$ maps the set into itself is
		therefore superfluous. We shall see that it becomes essential when $0\in\bd C$.
		
		(2) The proof only uses that $g(x)\neq\lambda x$ for all $x\in\bd K$ and $\lambda>0$. This is
		the finite-dimensional form of the Leray--Schauder boundary condition \cite{LS34}; see
		\cite{GD03} for the corresponding fixed point principles.
		
		(3) If instead $\ip{x}{g(x)}\ge 0$ on $\bd K$, apply the theorem to $-g$. More generally, the
		origin may be replaced by any point $p\in\inte K$ and the condition by $\ip{x-p}{g(x)}\le 0$ on
		$\bd K$.
		
		(4) For a ball, Theorem~\ref{thm:classical} is the theorem of Poincar\'e--Bohl and Hadamard;
		see \cite[Theorem~6 and Corollary~5]{Maw20} and, for proofs based only on Brouwer's fixed
		point theorem, \cite{Maw19}. Another proof of the existence assertion using only Brouwer's
		theorem is given in Remark~\ref{rem:classical-vi} below.
	\end{remark}
	\section{The origin on the boundary}\label{sec:question}
	
	We now turn to the Question of the Introduction. Throughout this section $C\subset\R^n$ is a
	nonempty convex compact set, $P=P_C$ is the metric projection onto $C$, and \eqref{eq:S} is the
	sign condition $\ip{x}{f(x)}\le 0$ for all $x\in\bd C$.
	
	\subsection{A variational inequality}\label{subsec:vi}
	
	\begin{theorem}[Hartman--Stampacchia]\label{thm:HS}
		Let $C\subset\R^n$ be a nonempty convex compact set and let $f\colon C\to\R^n$ be continuous.
		Then there exists $x^*\in C$ such that
		\begin{equation}\label{eq:VI}
			\ip{f(x^*)}{y-x^*}\le 0\qquad\text{for all } y\in C ,
		\end{equation}
		that is, $f(x^*)\in\NC(x^*)$.
	\end{theorem}
	
	\begin{proof}
		The map $T(x)=P(x+f(x))$ is continuous from $C$ into $C$. By Brouwer's theorem
		(Theorem~\ref{thm:brouwer}) it has a fixed point $x^*=P(x^*+f(x^*))$, and by
		Lemma~\ref{lem:cones}(a) this means $f(x^*)\in\NC(x^*)$.
	\end{proof}
	
	This is \cite[Lemma~3.1]{HS66}; see also \cite[Chapter~I, Theorem~3.1]{KS80},
	\cite[Corollary~2.2.5]{FP03} and \cite[Theorem~8]{Maw20}. It is usually stated for $F=-f$, with
	the inequality reversed. A point $x^*$ satisfying \eqref{eq:VI} is either an interior zero of
	$f$, or a boundary point at which $f(x^*)$ is an outward normal or zero. This gives the
	following criterion.
	
	\begin{corollary}[Avoiding the normal cone]\label{cor:avoid}
		Let $C\subset\R^n$ be a nonempty convex compact set and let $f\colon C\to\R^n$ be continuous. If
		\[
		f(x)\notin\NC(x)\setminus\{0\}\qquad\text{for every } x\in\bd C ,
		\]
		then $f$ has a zero in $C$.
	\end{corollary}
	
	\begin{proof}
		Let $x^*$ be as in Theorem~\ref{thm:HS}. If $x^*\in\inte C$, then $\NC(x^*)=\{0\}$ by
		Lemma~\ref{lem:cones}(c) and $f(x^*)=0$. If $x^*\in\bd C$, then $f(x^*)\in\NC(x^*)$ and the
		hypothesis force $f(x^*)=0$.
	\end{proof}
	
	Corollary~\ref{cor:avoid} is stated in \cite[Theorem~3]{FG16} for convex bodies and in
	\cite[Theorem~5.1]{CM23} in the present generality.
	
	\begin{remark}[The classical case by Brouwer's theorem alone]\label{rem:classical-vi}
		The existence assertion of Theorem~\ref{thm:classical} follows from Corollary~\ref{cor:avoid},
		hence from Brouwer's theorem alone. Indeed, let $0\in\inte K$, let $g$ satisfy
		$\ip{x}{g(x)}\le 0$ on $\bd K$, and suppose $g(x)\in N_K(x)\setminus\{0\}$ for some $x\in\bd
		K$. Choose $\delta>0$ with $\cl B(0,\delta)\subset K$ and take $y=\delta g(x)/\abs{g(x)}$ in
		the definition of $N_K(x)$: then $\delta\abs{g(x)}\le\ip{g(x)}{x}\le 0$, a contradiction.
	\end{remark}
	
	\subsection{The answer to the Question: first proof}\label{subsec:proof1}
	
	\begin{theorem}\label{thm:answer}
		Let $C\subset\R^n$ be a nonempty convex compact set and let $f\colon C\to\R^n$ be a continuous
		map satisfying \eqref{eq:S}. Assume that
		\begin{equation}\label{eq:inwardmap}
			f(x)-x\in\TC(x)\qquad\text{for every } x\in\bd C ,
		\end{equation}
		which holds in particular if $f(\bd C)\subset C$. Then $f$ has a zero in $C$. In particular
		Theorem~\ref{thm:A} holds, and the answer to the Question is affirmative.
	\end{theorem}
	
	\begin{proof}
		We verify the hypothesis of Corollary~\ref{cor:avoid}. Let $x\in\bd C$ with $f(x)\in\NC(x)$.
		By \eqref{eq:inwardmap} and Lemma~\ref{lem:cones}(b), $\ip{f(x)}{f(x)-x}\le 0$, and therefore,
		by \eqref{eq:S},
		\[
		\abs{f(x)}^2\le\ip{f(x)}{x}\le 0 .
		\]
		Thus $f(x)=0$, and so $f(x)\notin\NC(x)\setminus\{0\}$ for every $x\in\bd C$. If $f(x)\in C$,
		then $f(x)-x\in\TC(x)$ by the definition of the tangent cone, so \eqref{eq:inwardmap} holds
		when $f(\bd C)\subset C$.
	\end{proof}
	
	\begin{remark}\label{rem:answer}
		(1) No assumption is made on the position of the origin. Under the hypotheses of
		Theorem~\ref{thm:A} we have $0\in C$, because $0=f(\bar x)\in f(C)\subset C$ for a zero $\bar x$.
		This can also be seen directly: if $0\notin C$, put $x_0=P(0)\in\bd C$; then $-x_0\in\NC(x_0)$
		and $f(x_0)\in C$ give $\ip{-x_0}{f(x_0)-x_0}\le 0$, that is,
		$\ip{x_0}{f(x_0)}\ge\abs{x_0}^2>0$, contradicting \eqref{eq:S}.
		
		(2) The set $C$ may have empty interior. Then $\bd C=C$, and \eqref{eq:S} is required on all of
		$C$.
		
		(3) Condition \eqref{eq:inwardmap} says that the map $f$ is weakly inward on $C$. Such a map
		always has a fixed point (see Section~\ref{sec:literature}); the theorem says that, under
		\eqref{eq:S}, it also has a zero.
	\end{remark}
	
	\subsection{The sharp alternative}\label{subsec:alternative}
	
	\begin{proof}[Proof of Theorem~\ref{thm:B}]
		For $\eps>0$ put $g_\eps(x)=f(x)-\eps x$. By Theorem~\ref{thm:HS} there is $x_\eps\in C$ with
		$g_\eps(x_\eps)\in\NC(x_\eps)$. We claim that
		\begin{equation}\label{eq:twocases}
			\text{either}\quad x_\eps\in\inte C\ \text{ and }\ f(x_\eps)=\eps x_\eps ,
			\qquad\text{or}\quad x_\eps=0\ \text{ and }\ f(0)\in\NC(0).
		\end{equation}
		If $x_\eps\in\inte C$, then $\NC(x_\eps)=\{0\}$ and $f(x_\eps)=\eps x_\eps$. If $x_\eps\in\bd C$,
		then $\ip{g_\eps(x_\eps)}{x_\eps}\ge 0$ by Lemma~\ref{lem:cones}(e), while \eqref{eq:S} gives
		\[
		\ip{g_\eps(x_\eps)}{x_\eps}=\ip{f(x_\eps)}{x_\eps}-\eps\abs{x_\eps}^2\le-\eps\abs{x_\eps}^2 .
		\]
		Hence $x_\eps=0$ and $f(0)=g_\eps(0)\in\NC(0)$. This proves \eqref{eq:twocases}.
		
		Suppose now that (b) fails. If $f(0)=0$, then (a) holds. Otherwise $f(0)\notin\NC(0)$, so the
		first case of \eqref{eq:twocases} occurs for every $\eps>0$. Take $\eps_k\to 0$; by compactness
		a subsequence of $(x_{\eps_k})$ converges to some $\bar x\in C$, and
		$f(\bar x)=\lim\eps_kx_{\eps_k}=0$. Thus (a) holds.
		
		For the sharpness, let $v\in\NC(0)\setminus\{0\}$. Then $\ip{x}{v}\le 0$ for all $x\in C$ by the
		definition of $\NC(0)$, and the constant map $f\equiv v$ has no zero.
	\end{proof}
	
	\begin{corollary}\label{cor:B}
		Let $C\subset\R^n$ be a convex compact set with $0\in C$ and let $f\colon C\to\R^n$ be continuous
		and satisfy \eqref{eq:S}. Then $f$ has a zero in $C$ in each of the following cases:
		\begin{enumerate}[label=\textup{(\arabic*)}]
			\item $0\in\inte C$;
			\item $f(0)\in\TC(0)$; in particular, $f(0)\in C$.
		\end{enumerate}
	\end{corollary}
	
	\begin{proof}
		In case (1), $\NC(0)=\{0\}$ by Lemma~\ref{lem:cones}(c). In case (2), if $f(0)\in\NC(0)$,
		then $f(0)\in\NC(0)\cap\TC(0)=\{0\}$ by Lemma~\ref{lem:cones}(b); recall that $C\subset\TC(0)$
		because $0\in C$. In both cases alternative (b) of Theorem~\ref{thm:B} is impossible.
	\end{proof}
	
	Case (1) recovers the existence assertion of Theorem~\ref{thm:classical}, and case (2),
	together with the direct argument of Remark~\ref{rem:answer}(1) for $0\in C$, gives
	Theorem~\ref{thm:A} again. Thus the hypothesis $f(C)\subset C$ of the Question enters only
	through the condition that $f(0)$ is not a nonzero outward normal at the origin.
	
	\subsection{Second proof: the parallel body}\label{subsec:proof2}
	
	The second proof of Theorem~\ref{thm:A} realises the idea of enlarging $C$ so that the origin
	becomes an interior point, and reduces the Question to the classical
	Theorem~\ref{thm:classical}, that is, to degree theory.
	
	\begin{proof}[Second proof of Theorem~\ref{thm:A}]
		We have $0\in C$ by the direct argument in Remark~\ref{rem:answer}(1), which uses only
		Lemma~\ref{lem:cones}. Fix any $\eps>0$ and consider the parallel body
		$C_\eps=C+\eps\cl B(0,1)$. By Lemma~\ref{lem:parallel}, $C_\eps$ is convex and compact and
		$0\in C\subset\inte C_\eps$. Define
		\begin{equation}\label{eq:normalmap}
			g\colon C_\eps\to\R^n,\qquad g(z)=f(P(z))-\bigl(z-P(z)\bigr).
		\end{equation}
		Then $g$ is continuous, and $g=f$ on $C$.
		
		\emph{Boundary condition.} Let $z\in\bd C_\eps$ and $x=P(z)$. By Lemma~\ref{lem:parallel},
		$x\in\bd C$ and $\abs{z-x}=\eps$, and $z-x\in\NC(x)$ by Lemma~\ref{lem:cones}(a). Writing
		$z=x+(z-x)$ we get
		\[
		\ip{z}{g(z)}=\ip{x}{f(x)}+\ip{z-x}{f(x)-x}-\abs{z-x}^2 .
		\]
		The first term is $\le 0$ by \eqref{eq:S}. The second is $\le 0$ because $z-x\in\NC(x)$ and
		$f(x)\in C$. Hence
		\[
		\ip{z}{g(z)}\le-\eps^2<0\qquad\text{for all } z\in\bd C_\eps .
		\]
		
		\emph{Conclusion.} By Theorem~\ref{thm:classical} applied to $K=C_\eps$, there is $z\in C_\eps$
		with $g(z)=0$, that is, with $x=P(z)$ and $w=z-x$,
		\[
		f(x)=w\in\NC(x).
		\]
		Suppose $z\notin C$. Then $w\neq 0$ and $x\in\bd C$. Since $w=f(x)\in C$, the definition of
		$\NC(x)$ with $y=w$ gives $\ip{w}{w-x}\le 0$, so
		$\abs{w}^2\le\ip{w}{x}=\ip{f(x)}{x}\le 0$ by \eqref{eq:S}, a contradiction. Hence $z\in C$,
		$P(z)=z$, and $f(z)=g(z)=0$.
	\end{proof}
	
	\begin{remark}
		(1) The proof works for each fixed $\eps>0$; no passage to the limit $\eps\to 0$ is needed.
		
		(2) The map $z\mapsto F(P(z))+z-P(z)$ is the \emph{normal map} of Robinson~\cite{Rob92}
		associated with $F$ and $C$; its zeros correspond to the solutions of the variational
		inequality for $F$ on $C$ \cite[Proposition~1.5.9]{FP03}. The map $g$ in \eqref{eq:normalmap} is
		minus the normal map of $F=-f$, and the map $x\mapsto x-P(x+f(x))$ used in the proof of
		Theorem~\ref{thm:HS} is the corresponding \emph{natural map} \cite[Proposition~1.5.8]{FP03}.
	\end{remark}
	
	\subsection{Why the radial correction fails}\label{subsec:fails}
	
	The most direct version of the enlargement idea does not work, and it is instructive to see
	why. One sets, on $C_\eps$,
	\[
	f_\eps(z)=f(P(z))-\delta_\eps z ,
	\]
	with a number $\delta_\eps>0$ to be chosen so that (i) $f_\eps(C_\eps)\subset C_\eps$ and
	(ii) $\ip{z}{f_\eps(z)}\le 0$ on $\bd C_\eps$; then Problem~\ref{prob:2} gives a zero $z_\eps$
	of $f_\eps$, and one lets $\eps\to 0$. Let $M=\max_C\abs{f}$. Since $f(P(z))\in C$, condition (i)
	holds if $\abs{\delta_\eps z}\le\eps$. Writing $x=P(z)$ and estimating
	$\ip{z}{f(x)}=\ip{x}{f(x)}+\ip{z-x}{f(x)}\le\eps M$ on $\bd C_\eps$ by \eqref{eq:S} and the
	Cauchy--Schwarz inequality, condition (ii) holds if $\delta_\eps\abs{z}^2\ge\eps M$. One is thus
	led to the requirements
	\begin{align}
		\delta_\eps\abs{z}&\le\eps &&\text{for all } z\in C_\eps, \label{eq:req1}\\
		\delta_\eps\abs{z}^2&\ge\eps M &&\text{for all } z\in\bd C_\eps, \label{eq:req2}
	\end{align}
	the first for (i) and the second for (ii). The following observations show why this approach
	fails.
	
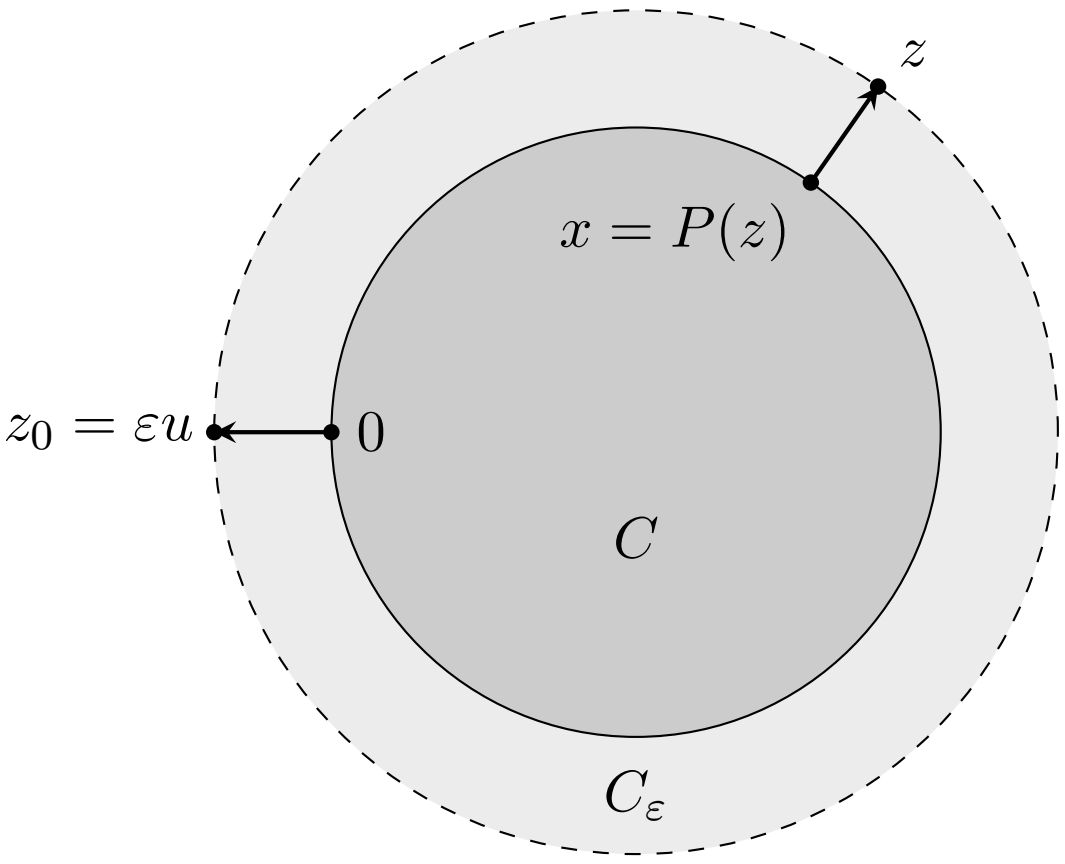
\begin{figure}[ht]
		\centering
		\begin{tikzpicture}[scale=1.55,>=stealth]
			\fill[gray!15] (1.3,0) circle (1.8);
			\fill[gray!40] (1.3,0) circle (1.3);
			\draw (1.3,0) circle (1.3);
			\draw[dashed] (1.3,0) circle (1.8);
			\draw[->,thick] (0,0) -- (-0.5,0);
			\fill (0,0) circle (0.035);
			\node[right] at (0.02,0) {$0$};
			\fill (-0.5,0) circle (0.035);
			\node[left] at (-0.5,0) {$z_0=\eps u$};
			\coordinate (x) at ({1.3+1.3*cos(55)},{1.3*sin(55)}); \coordinate (z) at
			({1.3+1.8*cos(55)},{1.8*sin(55)});
			\draw[->,thick] (x) -- (z);
			\fill (x) circle (0.035);
			\fill (z) circle (0.035);
			\node[below left] at (x) {$x=P(z)$};
			\node[above right] at (z) {$z$};
			\node at (1.3,-0.45) {$C$};
			\node at (1.3,-1.55) {$C_\eps$};
		\end{tikzpicture}
		\caption{The parallel body $C_\eps$ of a set $C$ with $0\in\bd C$. Every boundary point $z$ of
			$C_\eps$ has the form $x+\eps u$ with $x=P(z)\in\bd C$ and $u$ a unit normal at $x$; the point
			$z_0=\eps u$ with $u\in\NC(0)$ lies at distance exactly $\eps$ from the origin.}
		\label{fig:parallel}
	\end{figure}

	\begin{enumerate}[label=\textup{(\arabic*)}]
		\item Requirement (i) is not needed at all: Theorem~\ref{thm:classical} does not require the map
		to send the set into itself (Remark~\ref{rem:classical}(1)).
		\item For $z\in\bd C_\eps$ the point $P(z)$ always lies on $\bd C$
		(Lemma~\ref{lem:parallel}). A separate case ``$P(z)\in\inte C$'', in which the sign of
		$\ip{x}{f(x)}$ is unknown, does not occur.
		\item Since $0\in\bd C$, there is a unit vector $u\in\NC(0)$ (Lemma~\ref{lem:cones}(c)). The
		point $z_0=\eps u$ satisfies $P(z_0)=0$, so $z_0\in\bd C_\eps$ and $\abs{z_0}=\eps$; see
		Figure~\ref{fig:parallel}. At $z_0$, \eqref{eq:req2} reads $\delta_\eps\ge M/\eps$, while
		\eqref{eq:req1} at a point of $C$ of maximal norm $D=\max_C\abs{x}$ reads
		$\delta_\eps\le\eps/D$. Both can hold only if $MD\le\eps^2$. Thus, unless $f\equiv 0$ or
		$C=\{0\}$, the two requirements are incompatible for small $\eps$.
		\item Even without \eqref{eq:req1}, \eqref{eq:req2} forces $\delta_\eps\ge M/\eps\to\infty$,
		whereas a zero $z_\eps$ of $f_\eps$ satisfies $f(P(z_\eps))=\delta_\eps z_\eps$, which yields a
		zero of $f$ in the limit only if $\delta_\eps z_\eps\to 0$.
		\item The Cauchy--Schwarz estimate discards the decisive information. Since $z-x\in\NC(x)$ and
		$f(x)\in C$, one has $\ip{z-x}{f(x)}\le\ip{z-x}{x}$, and with this sharper bound a short
		computation shows that (ii) holds for every $\eps>0$ with the fixed value $\delta_\eps=\frac12$:
		indeed, for $z=x+\eps u\in\bd C_\eps$,
		\[
		\ip{z}{f(x)-\tfrac12z}\le\eps\ip{u}{x}-\tfrac12\abs{x+\eps u}^2=-\tfrac12\bigl(\abs{x}^2+\eps^2\bigr)<0 .
		\]
		But then the zeros of $f_\eps$ solve $f(P(z))=\frac12z$, an eigenvalue equation and not the
		equation $f=0$.
	\end{enumerate}
	
	The radial term $-\delta_\eps z$ penalises the distance of $z$ from the origin, and it does not
	vanish on $C$. What has to be penalised is the distance of $z$ from $C$: the normal term
	$-(z-P(z))$ in \eqref{eq:normalmap} vanishes on $C$, so that $g$ extends $f$, and it is exactly
	strong enough on $\bd C_\eps$.
	
	\subsection{Third proof: moving the base point}\label{subsec:proof3}
	
	The third proof stays inside $C$ and repairs the homotopy of Section~\ref{sec:classical} by
	moving its base point from the origin to a nearby interior point. It gives the value of the
	degree and a second proof of Theorem~\ref{thm:B}.
	
	\begin{proposition}\label{prop:degree}
		Let $C\subset\R^n$ be a convex body with $0\in C$, and let $f\colon C\to\R^n$ be continuous and
		satisfy \eqref{eq:S}. Assume that $f$ has no zero on $\bd C$ and that
		$f(0)\notin\NC(0)\setminus\{0\}$. Then
		\[
		\deg(f,\inte C,0)=(-1)^n ,
		\]
		and in particular $f$ has a zero in $\inte C$.
	\end{proposition}
	
	\begin{proof}
		If $0\in\inte C$ this is Theorem~\ref{thm:classical}. Let $0\in\bd C$. Then $f(0)\neq 0$, hence
		$f(0)\notin\NC(0)$, and there is $y\in C$ with $\ip{f(0)}{y}>0$. Since $\inte C$ is dense in $C$
		(Lemma~\ref{lem:body}(a)), there is $q\in\inte C$ with
		\begin{equation}\label{eq:q}
			\ip{f(0)}{q}>0 .
		\end{equation}
		For $\eps\in(0,1]$ put $p_\eps=\eps q$; then $p_\eps\in\inte C$ by Lemma~\ref{lem:body}(a).
		Consider the homotopies
		\[
		H_\eps(t,x)=t\,f(x)-(1-t)(x-p_\eps),\qquad(t,x)\in[0,1]\times C .
		\]
		We claim that for all sufficiently small $\eps$, $H_\eps$ has no zero on $[0,1]\times\bd C$.
		Suppose not. Then there are $\eps_k\to 0$, $t_k\in[0,1]$ and $x_k\in\bd C$ with
		$H_{\eps_k}(t_k,x_k)=0$. Here $t_k\neq 0$, because $p_{\eps_k}\notin\bd C$, and $t_k\neq 1$,
		because $f$ has no zero on $\bd C$. Hence, writing $p_k=p_{\eps_k}$,
		\[
		f(x_k)=\lambda_k(x_k-p_k)\qquad\text{with }\lambda_k=\frac{1-t_k}{t_k}>0 .
		\]
		By \eqref{eq:S}, $0\ge\ip{x_k}{f(x_k)}=\lambda_k\bigl(\abs{x_k}^2-\ip{x_k}{p_k}\bigr)$, so
		$\abs{x_k}^2\le\ip{x_k}{p_k}\le\abs{x_k}\abs{p_k}$ and therefore
		\[
		\abs{x_k}\le\abs{p_k}=\eps_k\abs{q}\longrightarrow 0 .
		\]
		Moreover
		$\ip{f(x_k)}{p_k}=\lambda_k\bigl(\ip{x_k}{p_k}-\abs{p_k}^2\bigr)\le\lambda_k\abs{p_k}\bigl(\abs{x_k}-\abs{p_k}\bigr)\le
		0$, that is, $\ip{f(x_k)}{q}\le 0$. Letting $k\to\infty$ and using the continuity of $f$ at
		the origin we obtain $\ip{f(0)}{q}\le 0$, which contradicts \eqref{eq:q}.
		
		Fix such a small $\eps$ and let $\Omega=\inte C$, so that $\bd\Omega=\bd C$. By homotopy
		invariance, $\deg(f,\Omega,0)=\deg(-(\id-p_\eps),\Omega,0)$. The affine map
		$x\mapsto-(x-p_\eps)$ has the single zero $p_\eps\in\Omega$ and Jacobian determinant $(-1)^n$,
		so its degree is $(-1)^n$ by the regular value formula.
	\end{proof}
	
	\begin{proof}[Second proof of Theorem~\ref{thm:B} and third proof of Theorem~\ref{thm:A}]
		Let $C$, $f$ be as in Theorem~\ref{thm:B} and suppose that (b) fails.
		
		If $C$ has nonempty interior, then either $f$ has a zero on $\bd C$, or
		Proposition~\ref{prop:degree} applies and $f$ has a zero in $\inte C$.
		
		If $C$ has empty interior, then $\bd C=C$. For $y\in C$ and $s\in(0,1]$ we have $sy\in C$, and
		\eqref{eq:S} at the point $sy$ gives $\ip{y}{f(sy)}\le 0$. Letting $s\to 0$ we get
		$\ip{y}{f(0)}\le 0$ for all $y\in C$, that is, $f(0)\in\NC(0)$. Since (b) fails, $f(0)=0$.
		
		In both cases (a) holds, which proves Theorem~\ref{thm:B}. Theorem~\ref{thm:A} follows as in
		Corollary~\ref{cor:B}, with the direct argument of Remark~\ref{rem:answer}(1) for $0\in C$.
	\end{proof}
	
	\begin{remark}
		When $f(0)$ is a nonzero outward normal at the origin, the conclusion of
		Proposition~\ref{prop:degree} can fail: if $C$ is a convex body with $0\in\bd C$ and
		$v\in\NC(0)\setminus\{0\}$, the constant map $f\equiv v$ satisfies \eqref{eq:S}, has no zero,
		and $\deg(f,\inte C,0)=0$.
	\end{remark}
	
	\subsection{The value of \texorpdfstring{$f$}{f} at the origin}\label{subsec:origin}
	
	We prove Theorem~\ref{thm:C}. The point is that \eqref{eq:S}, applied at boundary points
	approaching the origin, restricts $f(0)$.
	
	\begin{lemma}\label{lem:directions}
		Let $C\subset\R^n$ be a convex body with $0\in\bd C$ and let $u\in\bd\TC(0)$ with $\abs{u}=1$.
		Then there is a sequence $(x_k)$ in $\bd C\setminus\{0\}$ with $x_k\to 0$ and
		$x_k/\abs{x_k}\to u$.
	\end{lemma}
	
	\begin{proof}
		Write $T=\TC(0)$. By Lemma~\ref{lem:body}(b), $su\notin\inte C$ for every $s>0$, because
		$u\notin\inte T$.
		
		\emph{Case 1: $su\in C$ for some $s>0$.} Then $s'u\in C$ for $0<s'\le s$ by convexity, and
		$s'u\notin\inte C$, so $s'u\in\bd C$. Take $x_k=(s/k)u$.
		
		\emph{Case 2: $su\notin C$ for all $s>0$.} Fix $q\in\inte C$. Since $T$ is a convex cone and
		$q/k\in\inte T$, the vectors $u+q/k$ belong to $\inte T$. They are nonzero, because
		$0\notin\inte T$ (otherwise $T=\R^n$ and $\bd T=\varnothing$). Let $u_k=(u+q/k)/\abs{u+q/k}$, so
		that $u_k\in\inte T$, $\abs{u_k}=1$ and $u_k\to u$. Let $\rho_k=\max\{s\ge 0: su_k\in C\}$. By
		Lemma~\ref{lem:body}(b) some positive multiple of $u_k$ lies in $\inte C$, so $\rho_k>0$, and
		$x_k=\rho_ku_k$ belongs to $\bd C\setminus\{0\}$. If $\rho_k\ge s_0>0$ along a subsequence,
		then $s_0u_k\in C$ by convexity, and in the limit $s_0u\in C$, which is excluded. Hence
		$\abs{x_k}=\rho_k\to 0$, and $x_k/\abs{x_k}=u_k\to u$.
	\end{proof}
	
	\begin{lemma}\label{lem:segments}
		Let $K\subset\R^n$ be a closed convex cone with nonempty interior, and suppose that $K^\circ$
		contains two linearly independent vectors $\nu_1,\nu_2$. Then every point of $\inte K$ is a
		convex combination of two points of $\bd K$.
	\end{lemma}
	
	\begin{proof}
		Let $w\in\inte K$. Choose $d\in\R^n$ with $\ip{\nu_1}{d}=1$ and $\ip{\nu_2}{d}=-1$. For
		$s>-\ip{\nu_1}{w}$ we have $\ip{\nu_1}{w+sd}>0$, and for $s<\ip{\nu_2}{w}$ we have
		$\ip{\nu_2}{w+sd}>0$; in both cases $w+sd\notin K$. Hence $\{s\in\R: w+sd\in K\}$ is a compact
		interval $[s_-,s_+]$, and $s_-<0<s_+$ because $w\in\inte K$. The points $w+s_\pm d$ belong to
		$\bd K$, and $w$ lies on the segment joining them.
	\end{proof}
	
	\begin{proof}[Proof of Theorem~\ref{thm:C}]
		Write $T=\TC(0)$ and $N=\NC(0)=T^\circ$.
		
		\emph{The case $\inte C=\varnothing$.} It was shown in the proof of Theorem~\ref{thm:B} in
		Subsection~\ref{subsec:proof3} that $f(0)\in N$; that part of the argument uses only
		\eqref{eq:S} and $\bd C=C$.
		
		\emph{The case $\inte C\neq\varnothing$.} We first show that
		\begin{equation}\label{eq:bdT}
			\ip{u}{f(0)}\le 0\qquad\text{for all } u\in\bd T .
		\end{equation}
		It suffices to consider $\abs{u}=1$. Let $(x_k)$ be as in Lemma~\ref{lem:directions}. By
		\eqref{eq:S}, $\ip{x_k/\abs{x_k}}{f(x_k)}\le 0$, and letting $k\to\infty$ gives \eqref{eq:bdT}.
		
		(i) Suppose $N$ contains two linearly independent vectors. By Lemma~\ref{lem:segments} applied
		to $K=T$, whose interior contains $\inte C\neq\varnothing$, every $w\in\inte T$ is a convex
		combination of two points of $\bd T$, so $\ip{w}{f(0)}\le 0$ by \eqref{eq:bdT}. Hence
		$\ip{w}{f(0)}\le 0$ for all $w\in T$, that is, $f(0)\in T^\circ=N$.
		
		(ii) Suppose $N=\{s\nu:s\ge 0\}$ with $\nu\neq 0$. By Lemma~\ref{lem:cones}(b),
		$T=N^\circ=\{w:\ip{\nu}{w}\le 0\}$ is a half-space and $\bd T$ is the hyperplane $\nu^\perp$.
		Applying \eqref{eq:bdT} to $u$ and $-u$ we get $\ip{u}{f(0)}=0$ for all $u\perp\nu$, so
		$f(0)=c\,\nu$ for some $c\in\R$. If $c\le 0$, then $f(0)\notin N\setminus\{0\}$ and $f$ has a
		zero by Theorem~\ref{thm:B}.
		
		\emph{The last assertion.} Under the hypotheses of Theorem~\ref{thm:A}, $f(0)\in C\subset T$. In
		case (i), $f(0)\in N\cap T=\{0\}$. In case (ii), $f(0)=c\,\nu\in T$ means $c\abs{\nu}^2\le 0$,
		so $c\le 0$; that is, $f(0)$ is a nonnegative multiple of $-\nu$.
	\end{proof}
	
	Since $0\in\bd C$ implies $N\neq\{0\}$, and since for a convex body $N$ contains no line, the
	two cases of Theorem~\ref{thm:C} for $\inte C\ne\varnothing$ are exhaustive.
	
	\subsection{Examples}\label{subsec:examples}
	
	\begin{example}[Dimension one]\label{ex:dim1}
		Let $C=[0,b]$ with $b>0$. Then $\bd C=\{0,b\}$ and \eqref{eq:S} reduces to $f(b)\le 0$. If
		$f(C)\subset C$, then $f\ge 0$, so $f(b)=0$: the zero given by Theorem~\ref{thm:A} is the
		endpoint $b$, and $f(0)\in[0,b]$ is arbitrary. The constant map $f\equiv-1$ satisfies
		\eqref{eq:S} and has no zero; here $-1$ is the outward normal of $C$ at $0$, in accordance with
		Theorem~\ref{thm:B}.
	\end{example}
	
	\begin{example}[The zero need not be the origin]\label{ex:disc}
		Let $n=2$, $a=(1,0)$, $C=\cl B(a,1)$, so that $0\in\bd C$ is a smooth boundary point with outward
		normal $\nu=-a$, and let
		\[
		f(x)=a-\tfrac12x .
		\]
		For $x\in C$ we have $\abs{f(x)-a}=\frac12\abs{x}\le 1$, so $f(C)\subset C$. For $x\in\bd C$,
		$\abs{x-a}=1$ gives $\abs{x}^2=2\ip{x}{a}$, hence $\ip{x}{f(x)}=\ip{x}{a}-\frac12\abs{x}^2=0$.
		Thus all hypotheses of Theorem~\ref{thm:A} hold, with equality in \eqref{eq:S} on the whole
		boundary. The only zero of $f$ is $x=2a=(2,0)$, the boundary point opposite to the origin, and
		$f(0)=a=-\nu\neq 0$ is a positive multiple of $-\nu$, in accordance with
		Theorem~\ref{thm:C}(ii).
	\end{example}
	
	\begin{example}[A corner at the origin]\label{ex:square}
		Let $C=[0,1]^2$. The origin is a singular boundary point, with $\NC(0)=\{v:v_1\le 0,\ v_2\le
		0\}$, so by Theorem~\ref{thm:C} every continuous $f\colon C\to C$ satisfying \eqref{eq:S}
		vanishes at the origin. Here \eqref{eq:S} is very restrictive: since $\ip{x}{y}\ge 0$ for all
		$x,y\in C$, it forces $\ip{x}{f(x)}=0$ on $\bd C$, and then, by continuity at the corners,
		$f=0$ on the two sides $\{x_1=1\}$ and $\{x_2=1\}$. An example is
		$f(x)=(1-x_1)(1-x_2)\,(x_2,x_1)$.
	\end{example}
	
	\begin{example}[The hypothesis $f(C)\subset C$]\label{ex:outward}
		Let $C$ be any convex compact set with $0\in\bd C$ and let $v$ be a nonzero element of $\NC(0)$,
		which exists by Lemma~\ref{lem:cones}(c). The constant map $f\equiv v$ satisfies
		$\ip{x}{f(x)}\le 0$ on $C$ and has no zero. Hence in Theorem~\ref{thm:A} the hypothesis
		$f(C)\subset C$ cannot be dropped for any convex compact set $C$ with $0\in\bd C$, in contrast
		with the case $0\in\inte C$.
	\end{example}
	
	\begin{example}[Theorem~\ref{thm:A} is not a result on inward fields]\label{ex:triangle}
		Let $C\subset\R^2$ be the triangle with vertices $(0,0)$, $(1,2)$, $(1,-2)$, that is,
		$C=\{x:\abs{x_2}\le 2x_1\le 2\}$. Let $x_0=(1,2)$, $v=(\frac12,-1)$,
		$\theta(x)=\max\{0,1-\abs{x-x_0}\}$ and
		\[
		f(x)=\theta(x)\,v .
		\]
		Since $v\in C$, $0\in C$ and $0\le\theta\le 1$, we have $f(C)\subset C$. If $\theta(x)>0$ and
		$x\in C$, then $x_2>1$ and $x_1\le 1$, so $\ip{x}{v}=\frac12x_1-x_2<0$; hence $\ip{x}{f(x)}\le
		0$ on all of $C$. Thus $f$ satisfies the hypotheses of Theorem~\ref{thm:A}. However,
		$\TC(x_0)=\{w:w_1\le 0,\ w_2\le 2w_1\}$ does not contain $f(x_0)=v$: the field $f$ is not
		weakly inward at $x_0$. Neither is $-f$, since $-v\notin\TC(x_0)$. More is true. At the points
		$x\neq x_0$ of the edge $\{x_1=1\}$ with $\abs{x-x_0}<1$ the outward normals are the positive
		multiples of $\nu=(1,0)$, and $\ip{\nu}{f(x)}=\frac12\theta(x)>0$; at the points $x\neq x_0$
		of the edge $\{x_2=2x_1\}$ with $\abs{x-x_0}<1$ they are the positive multiples of
		$\nu=(-2,1)$, and $\ip{\nu}{f(x)}=-2\theta(x)<0$. Thus $f$ points strictly outward along one
		edge and strictly inward along the other, and neither $f$ nor $-f$ satisfies a condition of
		the form $\ip{\nu(x)}{f(x)}\le 0$ on $\bd C$, even for a single outward normal $\nu(x)$ at
		each boundary point. Consequently, Theorem~\ref{thm:A} is not a special case of the theorems
		on inward or outward fields discussed in Section~\ref{sec:literature}.
	\end{example}
	
	\begin{example}[Boundedness, convexity, closedness, continuity]\label{ex:hyp}
		(1) Let $C=[0,\infty)\subset\R$ and $f(x)=1/(1+x)$. Then $C$ is closed and convex,
		$f(C)\subset C$, $\bd C=\{0\}$ and \eqref{eq:S} holds trivially, but $f$ has no zero. Hence
		boundedness cannot be dropped.
		
		(2) Let $C=S^1\cup\{(t,0):0\le t\le 1\}\subset\R^2$, a compact connected set with $0\in C=\bd
		C$ which is not convex. Define $f(x)=(-x_2,x_1)$ for $x\in S^1$ and $f(t,0)=(0,1)$ for
		$0\le t\le 1$. Then $f$ is continuous, $f(C)\subset S^1\subset C$, and $\ip{x}{f(x)}=0$ for all
		$x\in C$, but $f$ has no zero. Hence convexity cannot be dropped.
		
		(3) Let $C=[0,1)\subset\R$ and $f(x)=\frac12(1+x)$. Then $C$ is convex and bounded,
		$f(C)\subset C$, and the sign condition holds at $x=0$, the only boundary point which belongs to
		$C$; but $f$ has no zero. Hence closedness cannot be dropped.
		
		(4) Let $C=[-1,1]\subset\R$, $f(x)=\frac12$ for $x\le 0$ and $f(x)=-\frac12$ for $x>0$. Then
		$f(C)\subset C$ and $xf(x)\le 0$ for $x=\pm1$, but $f$ has no zero. Hence continuity cannot be
		dropped, even when the origin is an interior point.
	\end{example}
	\section{Extensions and variants}\label{sec:extensions}
	
	In this section we discuss variants of Theorems~\ref{thm:A} and~\ref{thm:B}. We replace the
	origin by other base points, weaken the sign condition, consider the relative boundary of sets
	with empty interior, and prove Theorem~\ref{thm:D} on compact maps in Hilbert spaces.
	
	\subsection{Other base points and the role of the sign}
	
	The origin plays no special role: it can be replaced by any point of $C$.
	
	\begin{corollary}\label{cor:basepoint}
		Let $C\subset\R^n$ be a nonempty convex compact set, let $p\in C$, and let $f\colon C\to\R^n$ be
		continuous with
		\[
		\ip{x-p}{f(x)}\le 0\qquad\text{for all } x\in\bd C .
		\]
		Then $f$ has a zero in $C$, or $f(p)\in\NC(p)\setminus\{0\}$. In particular, $f$ has a zero if
		$p\in\inte C$, or if $f(p)\in\TC(p)$, for instance if $p+f(p)\in C$.
	\end{corollary}
	
	\begin{proof}
		Apply Theorem~\ref{thm:B} and Corollary~\ref{cor:B} to the set $C-p$ and the map
		$y\mapsto f(y+p)$, noting that $\bd(C-p)=\bd C-p$, $N_{C-p}(0)=\NC(p)$ and
		$T_{C-p}(0)=\TC(p)$.
	\end{proof}
	
	\begin{remark}[The sign matters]\label{rem:sign}
		When $0\in\inte C$, the condition $\ip{x}{f(x)}\ge 0$ on $\bd C$ may be used in place of
		\eqref{eq:S}: it suffices to apply Theorem~\ref{thm:classical} to $-f$. When $0\in\bd C$ this
		symmetry is lost. On $C=[0,1]$ the constant map $f\equiv 1$ maps $C$ into $C$ and satisfies
		$\ip{x}{f(x)}\ge 0$ on $\bd C$, but has no zero. Applying Theorem~\ref{thm:B} to $-f$ shows
		what is true: if $0\in C$ and $\ip{x}{f(x)}\ge 0$ on $\bd C$, then $f$ has a zero or
		$-f(0)\in\NC(0)\setminus\{0\}$, and the second alternative is not excluded by $f(C)\subset C$.
	\end{remark}
	
	\subsection{The sign condition on the radial part of the boundary}
	
	For a convex compact set $C$ with $0\in C$ let
	\[
	\bd^+C=\{x\in C: sx\notin C\ \text{for all } s>1\}
	\]
	be the set of points of $C$ which are the last points of $C$ on their ray from the origin.
	Then $\bd^+C\subset\bd C$, since for $x\in\inte C$ we have $sx\in C$ for $s$ close to $1$;
	moreover $0\notin\bd^+C$. If $0\in\inte C$, then $\bd^+C=\bd C$ by Lemma~\ref{lem:body}(a). If
	$0\in\bd C$, then $\bd^+C$ is a proper subset of $\bd C$, since $0\notin\bd^+C$; for
	$C=[0,1]^2$ it consists of the two sides not containing the origin.
	
	\begin{proposition}\label{prop:radial}
		Let $C\subset\R^n$ be a convex compact set with $0\in C$, and let $f\colon C\to\R^n$ be a
		continuous map such that
		\[
		\ip{x}{f(x)}\le 0\qquad\text{for all } x\in\bd^+C .
		\]
		Then there exists $\bar x\in C$ with
		\[
		f(\bar x)\in\NC(\bar x)\cap\NC(0)\qquad\text{and}\qquad\ip{\bar x}{f(\bar x)}=0 .
		\]
		In particular $f$ has a zero in $C$ if $f(C)\cap\NC(0)\subset\{0\}$; this is the case if
		$f(C)\subset\TC(0)$, and a fortiori if $f(C)\subset C$.
	\end{proposition}
	
	\begin{proof}
		By Theorem~\ref{thm:HS} there is $\bar x\in C$ with $v=f(\bar x)\in\NC(\bar x)$. By
		Lemma~\ref{lem:cones}(e), $\ip{v}{\bar x}\ge 0$. If $\bar x\in\bd^+C$, the hypothesis gives
		$\ip{v}{\bar x}\le 0$. If $\bar x\notin\bd^+C$, there is $s>1$ with $s\bar x\in C$, and the
		definition of $\NC(\bar x)$ with $y=s\bar x$ gives $(s-1)\ip{v}{\bar x}\le 0$. In both cases
		$\ip{v}{\bar x}=0$, and then $v\in\NC(0)$ by Lemma~\ref{lem:cones}(e). The last assertion
		follows from $\NC(0)\cap\TC(0)=\{0\}$ and $C\subset\TC(0)$.
	\end{proof}
	
	Consequently Theorem~\ref{thm:A}, for a set $C$ containing the origin, remains true if the sign
	condition is required only on $\bd^+C$. This gives a fourth, very short proof that the answer
	to the Question is affirmative.
	
	\begin{example}\label{ex:radial}
		The alternative of Theorem~\ref{thm:B} does require \eqref{eq:S} on all of $\bd C$. Let
		$C=[0,1]^2$ and $f(x)=(1-x_1,-1)$. Then $f$ has no zero. On the side $\{x_1=1\}$ we have
		$\ip{x}{f(x)}=-x_2\le 0$, and on the side $\{x_2=1\}$ we have
		$\ip{x}{f(x)}=x_1(1-x_1)-1<0$; thus the sign condition holds on $\bd^+C$. But
		$f(0)=(1,-1)$ is not an outward normal at the origin. In accordance with
		Proposition~\ref{prop:radial}, at $\bar x=(1,0)$ the value $f(\bar x)=(0,-1)$ belongs to
		$\NC(\bar x)\cap\NC(0)$.
	\end{example}
	
	\begin{remark}[The Gale--Nikaido--Debreu lemma]\label{rem:GND}
		Let $\Gamma\subset\R^n$ be a closed convex cone, $\Gamma\neq\{0\}$, and
		$C=\cl B(0,1)\cap\Gamma$. Then $\bd^+C=S^{n-1}\cap\Gamma$ and $\TC(0)=\Gamma$, so
		$\NC(0)=\Gamma^\circ$. Proposition~\ref{prop:radial} therefore says: \emph{if
			$\zeta\colon\cl B(0,1)\cap\Gamma\to\R^n$ is continuous and $\ip{q}{\zeta(q)}\le 0$ for all
			$q\in S^{n-1}\cap\Gamma$, then there is $\bar q\in\cl B(0,1)\cap\Gamma$ with
			$\zeta(\bar q)\in\Gamma^\circ$.} This is the single-valued form of
		the Gale--Nikaido--Debreu lemma for cones, a basic tool of general equilibrium theory, due in
		this generality to Florenzano~\cite{Flo82}; see \cite[Theorems~3.2 and~3.2$'$]{GLPT26}, where it
		is also deduced from the theorem of Hartman and Stampacchia. For $\Gamma=[0,\infty)^n$ it yields a
		price vector $\bar q\ge 0$ at which all components of the excess demand $\zeta(\bar q)$ are
		nonpositive. Thus Proposition~\ref{prop:radial} interpolates between the Question and the
		Gale--Nikaido--Debreu lemma: in both, the sign condition is a form of Walras' law, and the
		conclusion $f(\bar x)\in\NC(0)$ becomes $f(\bar x)=0$ as soon as the values of $f$ cannot be
		nonzero outward normals at the origin.
	\end{remark}
	
	\subsection{The relative boundary}
	
	If $C$ has empty interior, condition \eqref{eq:S} is imposed on all of $C$. It is natural to ask
	whether it suffices to impose it on the relative boundary $\operatorname{rbd}C$, that is, the
	boundary of $C$ as a subset of its affine hull $\aff C$.
	
	\begin{proposition}\label{prop:relative}
		Let $C\subset\R^n$ be a nonempty convex compact set and let $f\colon C\to C$ be continuous with
		$\ip{x}{f(x)}\le 0$ for all $x\in\operatorname{rbd}C$. If $0\in\aff C$, then $f$ has a zero in
		$C$. If $0\notin\aff C$, then $0\notin C$ and no map $f\colon C\to C$ has a zero, although the
		hypotheses can be satisfied.
	\end{proposition}
	
	\begin{proof}
		If $0\in\aff C$, then $L=\aff C$ is a linear subspace of $\R^n$, of dimension $m$ say. If $m=0$,
		then $C=\{0\}$ and $f(0)=0$. Otherwise let $J\colon\R^m\to L$ be a linear isometry, and put
		$C'=J^{-1}(C)$ and $f'=J^{-1}\circ f\circ J\colon C'\to C'$. Then $C'$ is convex and compact,
		$\bd C'=J^{-1}(\operatorname{rbd}C)$, and $\ip{y}{f'(y)}=\ip{Jy}{f(Jy)}\le 0$ for $y\in\bd C'$.
		By Theorem~\ref{thm:A}, $f'$ has a zero $y$, and $f(Jy)=0$.
		
		For the second statement let $C=\{(1,s):\abs{s}\le 1\}\subset\R^2$ and $f(1,s)=(1,-s)$. Then
		$f(C)=C$, $\operatorname{rbd}C=\{(1,1),(1,-1)\}$, and $\ip{x}{f(x)}=1-s^2=0$ at these two
		points. Hence the sign condition on the relative boundary alone does not replace \eqref{eq:S}.
	\end{proof}
	
	\subsection{Compact maps in Hilbert spaces}
	
	Let $H$ be a real Hilbert space with inner product $\ip{\cdot}{\cdot}$ and norm
	$\abs{\cdot}$. For a nonempty closed convex set $C\subset H$ and $x\in C$, the cones $\NC(x)$ and
	$\TC(x)$ are defined as in Definition~\ref{def:cones}.
	
	\begin{lemma}\label{lem:hilbert}
		Let $C$ be a nonempty closed convex subset of a real Hilbert space $H$.
		\begin{enumerate}[label=\textup{(\alph*)}]
			\item For every $z\in H$ there is a unique $P(z)\in C$ with $\abs{z-P(z)}=\dist(z,C)$; it is
			characterised by \eqref{eq:proj}, and $P$ is nonexpansive.
			\item $P(z)=x$ if and only if $z-x\in\NC(x)$. Moreover $\NC(x)\cap\TC(x)=\{0\}$,
			$\NC(x)=\{0\}$ for $x\in\inte C$, and if $0\in C$ and $v\in\NC(x)$, then $\ip{v}{x}\ge 0$.
		\end{enumerate}
	\end{lemma}
	
	\begin{proof}
		(a) Let $d=\dist(z,C)$ and let $(y_k)$ be a sequence in $C$ with $\abs{z-y_k}\to d$. Since
		$\frac12(y_k+y_m)\in C$, the parallelogram identity gives
		\[
		\abs{y_k-y_m}^2=2\abs{y_k-z}^2+2\abs{y_m-z}^2-4\Abs{\tfrac12(y_k+y_m)-z}^2
		\le 2\abs{y_k-z}^2+2\abs{y_m-z}^2-4d^2\longrightarrow 0 .
		\]
		Hence $(y_k)$ is a Cauchy sequence, and its limit $x\in C$ satisfies $\abs{z-x}=d$. The rest
		of the proof of Lemma~\ref{lem:proj} applies verbatim.
		
		(b) The proofs of the corresponding statements of Lemma~\ref{lem:cones} do not use the dimension.
	\end{proof}
	
	We also need Schauder's fixed point theorem \cite{Sch30} in the following form
	\cite[Corollary~11.2]{GT01}: \emph{if $C$ is a nonempty closed convex subset of a Banach space
		and $T\colon C\to C$ is a continuous map with relatively compact image, then $T$ has a fixed
		point.}
	
	\begin{proof}[Proof of Theorem~\ref{thm:D}]
		For $\eps\in(0,1)$ let $T_\eps(x)=P\bigl((1-\eps)K(x)\bigr)$. This is a continuous map of $C$
		into itself, and its image is contained in the compact set
		$P\bigl((1-\eps)\cl{K(C)}\bigr)$. By Schauder's theorem there is $x_\eps\in C$ with
		$x_\eps=P((1-\eps)K(x_\eps))$, that is,
		\[
		w_\eps:=(1-\eps)K(x_\eps)-x_\eps\in\NC(x_\eps) .
		\]
		If $x_\eps\in\inte C$, then $w_\eps=0$. If $x_\eps\in\bd C$, then $\ip{w_\eps}{x_\eps}\ge 0$ by
		Lemma~\ref{lem:hilbert}(b), so that, by the hypothesis on $K$,
		\[
		\abs{x_\eps}^2\le(1-\eps)\ip{K(x_\eps)}{x_\eps}\le(1-\eps)\abs{x_\eps}^2 ;
		\]
		hence $x_\eps=0$ and $(1-\eps)K(0)=w_\eps\in\NC(0)$. Thus, for every $\eps\in(0,1)$,
		\[
		\text{either}\quad x_\eps=(1-\eps)K(x_\eps),\qquad\text{or}\quad x_\eps=0\ \text{ and }\
		K(0)\in\NC(0).
		\]
		Suppose that $K(0)\notin\NC(0)\setminus\{0\}$. If $K(0)=0$, the origin is a fixed point.
		Otherwise $K(0)\notin\NC(0)$ and $x_\eps=(1-\eps)K(x_\eps)$ for every $\eps$. Let $\eps_k\to 0$.
		Since $K(C)$ is relatively compact, a subsequence of $(K(x_{\eps_k}))$ converges to some
		$y\in H$; along it $x_{\eps_k}=(1-\eps_k)K(x_{\eps_k})\to y$, so $y\in C$ and, by continuity,
		$K(y)=y$.
	\end{proof}
	
	\begin{corollary}\label{cor:hilbert}
		Under the hypotheses of Theorem~\ref{thm:D}, $K$ has a fixed point in each of the following
		cases: $0\in\inte C$; $K(0)\in\TC(0)$; $K(0)\in C$.
	\end{corollary}
	
	\begin{proof}
		In the first case $\NC(0)=\{0\}$; in the other two, $K(0)\in\TC(0)$ and
		$\NC(0)\cap\TC(0)=\{0\}$.
	\end{proof}
	
	\begin{remark}
		(1) For $H=\R^n$ and $K=\id+f$ we have $\ip{x}{K(x)}=\abs{x}^2+\ip{x}{f(x)}$, fixed points of
		$K$ are zeros of $f$, and $K(0)=f(0)$. Thus Theorem~\ref{thm:D} contains Theorem~\ref{thm:B}, and
		the proof above is the proof of Subsection~\ref{subsec:alternative} with the perturbation
		$f-\eps x$ replaced by $(1-\eps)K-\id$.
		
		(2) If $C$ has empty interior, then $\bd C=C$ and Theorem~\ref{thm:D} is elementary: for
		$y\in C$ and $s\in(0,1]$ the hypothesis at the point $sy$ gives
		$\ip{y}{K(sy)}\le s\abs{y}^2$, and letting $s\to 0$ we get $\ip{y}{K(0)}\le 0$, that is,
		$K(0)\in\NC(0)$. Hence either the origin is a fixed point or the second alternative holds; this is
		the analogue of Theorem~\ref{thm:C}(i), and it uses neither compactness nor a fixed point
		theorem. The content of Theorem~\ref{thm:D} therefore lies in the case where $C$ has nonempty
		interior and $0\in\bd C$, for instance a closed ball with the origin on its boundary.
		
		(3) The boundedness of $C$ is not used in the proof: what matters is that $K(C)$ is relatively
		compact.
	\end{remark}
	
	\section{Relation to the literature}\label{sec:literature}
	
	We describe the known results closest to those of Sections~\ref{sec:question}
	and~\ref{sec:extensions}, and state as precisely as we can what is classical.
	
	\subsection{The origin in the interior}
	
	For a ball, Theorem~\ref{thm:classical} goes back to Bohl~\cite{Boh04} and
	Hadamard~\cite{Had10}. In the survey \cite{Maw20} the statement with the condition
	$f(x)\neq\mu x$ for $x\in\bd B(0,R)$, $\mu<0$, is called the Poincar\'e--Bohl theorem
	\cite[Theorem~6]{Maw20}, and the statement with the condition $\ip{x}{f(x)}\ge 0$ on $\bd
	B(0,R)$ the Hadamard theorem \cite[Corollary~5]{Maw20}; our sign convention is the opposite
	one. For an arbitrary bounded open neighbourhood $\Omega$ of the origin, the Poincar\'e--Bohl
	theorem says that a continuous $f\colon\cl\Omega\to\R^n$ such that $f(x)$ is never a positive
	multiple of $x$ for $x\in\bd\Omega$ has a zero \cite[Theorem~2]{FG16}. In infinite dimensions
	the corresponding condition is the Leray--Schauder boundary condition \cite{LS34}, and the
	corresponding fixed point theorems under conditions of the form $\ip{x}{K(x)}\le\abs{x}^2$ on
	a sphere are due to Krasnosel'ski\u{\i}, Altman and Shinbrot \cite{Kra64,Alt57,Shi64}; see
	\cite{GD03} for the general theory. In all these results the base point is an interior point
	of the domain; in the nonlinear alternative of \cite{GD03} it is a point of a relatively open
	subset $U$ of a convex set $C$, and the map is required to send $\cl U$ into $C$. These
	results contain Problems~\ref{prob:1} and~\ref{prob:2}, but not the case $0\in\bd C$.
	
	\subsection{Variational inequalities}
	
	Theorem~\ref{thm:HS} is Lemma~3.1 of Hartman and Stampacchia~\cite{HS66}; it is equivalent to
	Brouwer's fixed point theorem and is the starting point of the theory of finite-dimensional
	variational inequalities \cite{KS80,FP03}. In that theory, existence of solutions on unbounded
	sets is derived from coercivity conditions formulated with respect to a reference point of the
	set, which may lie on its boundary; condition \eqref{eq:S} is of this kind, with reference point
	$0$ and $F=-f$. What seems to be less commonly stated is the converse use made here: on a
	\emph{bounded} set, where a solution $x^*$ of the variational inequality always exists, the
	sign condition at the reference point together with $f(C)\subset C$ forces $f(x^*)=0$.
	
	\subsection{Inward and outward maps and fields}
	
	A continuous map $T\colon C\to\R^n$ on a convex compact set is called weakly inward if
	$T(x)-x\in\TC(x)$ for all $x\in\bd C$. Such a map has a fixed point: this is the theorem of
	Halpern and Bergman~\cite{HB68}, extended by Browder~\cite{Bro68} and Fan~\cite{Fan69} to
	multivalued maps and to locally convex spaces. In $\R^n$ it follows at once from
	Corollary~\ref{cor:avoid} applied to $g=T-\id$, since $g(x)\in\NC(x)\cap\TC(x)$ implies
	$g(x)=0$. In terms of vector fields: a continuous $f\colon C\to\R^n$ with $f(x)\in\TC(x)$ for
	all $x\in\bd C$, or with $-f(x)\in\TC(x)$ for all $x\in\bd C$, has a zero. In the second form,
	$\ip{\nu}{f(x)}\ge 0$ for all $x\in\bd C$ and all $\nu\in\NC(x)$, this is the Hadamard theorem
	on a compact convex set \cite[Theorem~7]{Maw20}; for a cube it is the Poincar\'e--Miranda
	theorem \cite{Poi83,Maw19}. When $C$ has nonempty interior, it suffices that for each
	$x\in\bd C$ the inequality holds for \emph{one} nonzero outward normal $\nu$ at $x$
	\cite[Remark~8]{Maw20}, \cite[Corollary~5.2]{CM23}; this is proved by degree theory, and
	non-convex domains are treated in \cite{FZ22}.
	
	The hypotheses of the Question are of a different nature. They combine an inwardness condition
	on the \emph{map} $f$, namely $f(C)\subset C$, with a sign condition on the \emph{field} $f$
	relative to a base point. Example~\ref{ex:triangle} shows that they do not imply any of the
	field conditions above, even in the weak form with one outward normal: there, $f$ points strictly
	outward along one edge and strictly inward along another.
	
	\subsection{Avoiding the normal cone}
	
	Corollary~\ref{cor:avoid} unifies the results of the previous subsection: a continuous field
	which is never a nonzero outward normal on the boundary has a zero. For convex bodies it is
	Theorem~3 of Fonda and Gidoni~\cite{FG16}, who also show that the degree of $f$ on the
	interior is then $(-1)^n$ if $f$ has no zero on the boundary; their paper is devoted to
	generalisations of this ``avoiding cones condition''. For arbitrary nonempty closed bounded
	convex sets it is Theorem~5.1 of Cid and Mawhin~\cite{CM23}, proved there by Brouwer's
	theorem; according to \cite[Remark~5.1]{CM23} it is a special case of a more general theorem
	in a survey of W.~Kryszewski cited there.
	
	Theorem~\ref{thm:A} is a corollary of this criterion: by the short argument in the proof of
	Theorem~\ref{thm:answer}, under the hypotheses of the Question the field $f$ avoids the normal
	cone at every boundary point. Theorem~\ref{thm:B} is not obtained by applying the criterion to
	$f$ itself. Under its hypotheses $f$ may well be a nonzero outward normal at boundary points
	$x\neq 0$ with $\ip{x}{f(x)}=0$; for instance, on $C=[0,1]\times[-1,1]$ a field satisfying
	\eqref{eq:S} can take the value $(-1,0)$ at the boundary point $(0,\frac12)$. What the proof
	shows is that the perturbed field $f-\eps x$ avoids the normal cone at every boundary point
	other than the origin. The same remark applies to Proposition~\ref{prop:degree}, which is
	therefore not contained in the degree formula of \cite{FG16}.
	
	\subsection{Equilibrium theory}
	
	As explained in Remark~\ref{rem:GND}, Proposition~\ref{prop:radial} contains the single-valued
	Gale--Nikaido--Debreu lemma for cones \cite{Flo82}, \cite{GLPT26}. In that lemma the set is the
	intersection of a ball with a cone, the base point is the vertex of the cone, which is a
	boundary point, and the conclusion is $f(\bar x)\in\NC(0)$. This is the closest relative of
	Theorems~\ref{thm:A} and~\ref{thm:B} that we know of in which the base point of the sign
	condition lies on the boundary.
	
	\subsection{Summary}
	
	The following is, to the best of our knowledge, the status of the results of this paper.
	\begin{itemize}
		\item Section~\ref{sec:degree} is expository. The construction of the degree follows the
		analytic method of Heinz~\cite{Hei59} and Nirenberg~\cite{Nir01}; see also
		\cite{Dei85,FG95,Llo78,OR09}.
		\item Theorem~\ref{thm:classical}, Theorem~\ref{thm:HS} and Corollary~\ref{cor:avoid} are
		classical.
		\item Theorem~\ref{thm:A}, which answers the Question, is a short consequence of
		Theorem~\ref{thm:HS}, equivalently of Corollary~\ref{cor:avoid}.
		\item For the results of Section~\ref{sec:open}, the closest related work known to us is
		indicated in the text. Several of them are short consequences of classical theorems, and we
		make no claim of priority for them either.
	\end{itemize}
	
	\section{Further results and questions}\label{sec:open}
	
	The results of Sections~\ref{sec:question} and~\ref{sec:extensions} suggest questions in
	several directions: other sets, other boundary conditions, other classes of maps, and other
	spaces in which a statement of the type of Theorem~\ref{thm:B} makes sense. In this section we
	prove first results in these directions and formulate the questions to which they lead.
	Several of the results complement the earlier sections: Theorem~\ref{thm:nonconvex} removes
	the convexity of the set, Proposition~\ref{prop:degree-general} gives the value of the degree
	in all cases, Theorem~\ref{thm:location} locates zeros of the maps in Theorem~\ref{thm:A} and
	shows that, when the origin is a boundary point of a convex body, that theorem can be proved
	without any fixed point theorem, and Theorem~\ref{thm:banach} extends Theorem~\ref{thm:D} to
	closed convex sets in arbitrary Banach spaces.
	
	The questions are numbered from 1 to 9. They arose from the present work, and we do not claim
	that they are open problems in the literature; where known theories are likely to provide an
	answer, we say so.
	
	Throughout, \eqref{eq:S} is the sign condition $\ip{x}{f(x)}\le 0$ on the boundary of the set
	under consideration, and the notation of Sections~\ref{sec:convex}--\ref{sec:extensions} is in
	force.
	
	\subsection{Sets that are not convex}\label{subsec:nonconvex}
	
	In Section~\ref{sec:question} convexity entered through the metric projection and the cones
	$\NC$ and $\TC$. The third proof (Subsection~\ref{subsec:proof3}), however, uses only the degree,
	and it extends to arbitrary compact sets once the cones are replaced by their non-convex
	counterparts.
	
	\begin{definition}\label{def:contingent}
		Let $A\subset\R^n$ be a closed set with $0\in A$. A unit vector $u$ is a \emph{limiting
			direction} of $A$ at the origin if there are points $x_k\in A\setminus\{0\}$ with $x_k\to 0$ and
		$x_k/\abs{x_k}\to u$. The \emph{contingent cone} $T_A(0)$ consists of the origin and of all
		vectors $su$ with $s>0$ and $u$ a limiting direction of $A$ at the origin, and the \emph{regular
			normal cone} of $A$ at the origin is its polar,
		\[
		\NN_A(0)=T_A(0)^\circ=\{v\in\R^n:\ip{v}{u}\le 0\ \text{for every limiting direction } u\} .
		\]
	\end{definition}
	
	These are the cones of Bouligand and of regular (or Fr\'echet) normals of variational analysis
	\cite[Chapter~6]{RW98}. A limit of limiting directions is a limiting direction, by a diagonal
	argument, so $T_A(0)$ is a closed cone; it is in general not convex. The cone $\NN_A(0)$ is
	closed and convex, and $T_A(0)\cap\NN_A(0)=\{0\}$. If the origin is an isolated point of $A$,
	then $T_A(0)=\{0\}$ and $\NN_A(0)=\R^n$. If $A$ is convex, then $T_A(0)$ is the tangent cone of
	Definition~\ref{def:cones} and $\NN_A(0)=N_A(0)$: every limiting direction belongs to the closed
	cone $\cl{\{ty:t\ge 0,\ y\in A\}}$; conversely, for $y\in A\setminus\{0\}$ the points $y/k$ belong
	to $A$ and have the direction $y/\abs{y}$, so that $ty\in T_A(0)$ for all $t\ge 0$; and the
	normal cones agree by Lemma~\ref{lem:cones}(b). There is therefore no conflict of notation.
	
	The following lemma isolates the degree argument of Proposition~\ref{prop:degree}.
	
	\begin{lemma}\label{lem:Hp}
		Let $\Omega\subset\R^n$ be a nonempty bounded open set, $f\in C(\cl\Omega;\R^n)$ and
		$p\in\Omega$, and let
		\[
		H_p(t,x)=t\,f(x)-(1-t)(x-p),\qquad(t,x)\in[0,1]\times\cl\Omega .
		\]
		\begin{enumerate}[label=\textup{(\alph*)}]
			\item If $H_p$ has no zero on $[0,1]\times\bd\Omega$, then $\deg(f,\Omega,0)=(-1)^n$, and $f$ has
			a zero in $\Omega$.
			\item Suppose that $f$ has no zero on $\bd\Omega$ and that $\ip{x}{f(x)}\le 0$ for all
			$x\in\bd\Omega$. If $H_p(t,y)=0$ for some $t\in[0,1]$ and $y\in\bd\Omega$, then $0<t<1$,
			$\abs{y}\le\abs{p}$ and $\ip{f(y)}{p}\le 0$.
		\end{enumerate}
	\end{lemma}
	
	\begin{proof}
		(a) By homotopy invariance, $\deg(f,\Omega,0)=\deg(-(\id-p),\Omega,0)$. The affine map
		$x\mapsto-(x-p)$ has the single zero $p\in\Omega$ and Jacobian determinant $(-1)^n$, so its
		degree is $(-1)^n$ by the regular value formula. The last assertion is the solution property.
		
		(b) We have $t\neq 0$ because $p\notin\bd\Omega$, and $t\neq 1$ because $f$ has no zero on
		$\bd\Omega$. Hence $f(y)=\lambda(y-p)$ with $\lambda=(1-t)/t>0$. The sign condition gives
		$0\ge\ip{y}{f(y)}=\lambda\bigl(\abs{y}^2-\ip{y}{p}\bigr)$, so
		$\abs{y}^2\le\ip{y}{p}\le\abs{y}\abs{p}$ and $\abs{y}\le\abs{p}$. Then
		$\ip{f(y)}{p}=\lambda\bigl(\ip{y}{p}-\abs{p}^2\bigr)\le\lambda\abs{p}\bigl(\abs{y}-\abs{p}\bigr)\le
		0$.
	\end{proof}
	
	\begin{theorem}[Compact sets]\label{thm:nonconvex}
		Let $C\subset\R^n$ be a compact set with $0\in C$, and let $f\colon C\to\R^n$ be continuous with
		$\ip{x}{f(x)}\le 0$ for all $x\in\bd C$. Then $f$ has a zero in $C$, or
		\[
		f(0)\in\NN_C(0)\setminus\{0\},
		\]
		that is, $f(0)\neq 0$ and $\ip{f(0)}{u}\le 0$ for every limiting direction $u$ of $C$ at the
		origin.
	\end{theorem}
	
	\begin{proof}
		Suppose that $f$ has no zero in $C$; then $f(0)\neq 0$. Let $u$ be a limiting direction of $C$
		at the origin and let $x_k\in C\setminus\{0\}$ with $x_k\to 0$ and $x_k/\abs{x_k}\to u$.
		Passing to a subsequence, we may assume that either all $x_k$ belong to $\bd C$, or all $x_k$
		belong to $\inte C$.
		
		In the first case \eqref{eq:S} gives $\ip{x_k/\abs{x_k}}{f(x_k)}\le 0$, and letting
		$k\to\infty$ we obtain $\ip{u}{f(0)}\le 0$.
		
		In the second case let $\Omega=\inte C$. This is a nonempty bounded open set with
		$\cl\Omega\subset C$, and $\bd\Omega\subset\bd C$, because a point of
		$\cl\Omega\setminus\Omega$ belongs to $C$ but not to $\inte C$. Thus $f$ has no zero on
		$\bd\Omega$ and satisfies the sign condition there. Fix $k$ and put $p_k=x_k\in\Omega$. If
		$H_{p_k}$ had no zero on $[0,1]\times\bd\Omega$, then $f$ would have a zero in $\Omega$ by
		Lemma~\ref{lem:Hp}(a), which is excluded. Hence there are $t_k\in[0,1]$ and $y_k\in\bd\Omega$
		with $H_{p_k}(t_k,y_k)=0$, and Lemma~\ref{lem:Hp}(b) gives
		\[
		\abs{y_k}\le\abs{p_k}\qquad\text{and}\qquad\Bigl\langle f(y_k),\frac{p_k}{\abs{p_k}}\Bigr\rangle\le 0 .
		\]
		Since $p_k\to 0$, also $y_k\to 0$, and letting $k\to\infty$ we obtain again
		$\ip{f(0)}{u}\le 0$.
		
		Thus $\ip{f(0)}{u}\le 0$ for every limiting direction $u$, that is, $f(0)\in\NN_C(0)$.
	\end{proof}
	
	For a convex set $C$ this is Theorem~\ref{thm:B}, with a proof in which neither the metric
	projection nor a variational inequality appears. If $0\in\inte C$, every unit vector is a
	limiting direction, $\NN_C(0)=\{0\}$, and the theorem says that $f$ has a zero: this is the
	classical result for an arbitrary compact set containing the origin in its interior. The
	alternative of Theorem~\ref{thm:nonconvex} is sharp for every compact set, even with strict
	inequality in the sign condition away from the origin.
	
	\begin{proposition}[Sharpness]\label{prop:sharp-nonconvex}
		Let $C\subset\R^n$ be a compact set with $0\in C$ and let $v\in\NN_C(0)\setminus\{0\}$. Then
		there is a continuous map $f\colon\R^n\to\R^n$ with $f(0)=v$, without zeros in $C$, such that
		$\ip{x}{f(x)}<0$ for all $x\in C\setminus\{0\}$.
	\end{proposition}
	
	\begin{proof}
		Let $e=v/\abs{v}$ and, for $r>0$,
		\[
		\omega(r)=\sup\Bigl\{\frac{\max\{0,\ip{x}{e}\}}{\abs{x}}: x\in C,\ 0<\abs{x}\le r\Bigr\},
		\]
		with $\omega(r)=0$ if there is no such $x$. Then $0\le\omega\le 1$, $\omega$ is nondecreasing,
		and $\omega(r)\to 0$ as $r\to 0$: otherwise there would be $\delta>0$ and points
		$x_k\in C\setminus\{0\}$ with $x_k\to 0$ and $\ip{x_k}{e}\ge\delta\abs{x_k}$, and a limit point
		$u$ of the sequence $(x_k/\abs{x_k})$ would be a limiting direction with $\ip{u}{v}>0$,
		contradicting $v\in\NN_C(0)$. Put
		\[
		\rho(r)=r+\frac1r\int_r^{2r}\omega(s)\,ds\qquad(r>0).
		\]
		The function $\rho$ is continuous, and $r+\omega(r)\le\rho(r)\le r+\omega(2r)$ because $\omega$
		is nondecreasing; in particular $\rho(r)\to 0$ as $r\to 0$. Define
		\[
		f(x)=v-\abs{v}\,\rho(\abs{x})\,\frac{x}{\abs{x}}\quad(x\neq 0),\qquad f(0)=v .
		\]
		Then $f$ is continuous on $\R^n$. For $x\in C\setminus\{0\}$ we have
		$\ip{x}{e}\le\omega(\abs{x})\abs{x}$ by the definition of $\omega$, hence
		\[
		\ip{x}{f(x)}=\abs{v}\bigl(\ip{x}{e}-\rho(\abs{x})\abs{x}\bigr)
		\le\abs{v}\abs{x}\bigl(\omega(\abs{x})-\rho(\abs{x})\bigr)\le-\abs{v}\abs{x}^2<0 .
		\]
		In particular $f(x)\neq 0$ for $x\in C\setminus\{0\}$, and $f(0)=v\neq 0$.
	\end{proof}
	
	\begin{corollary}[Star-shaped sets]\label{cor:starshaped}
		Let $C\subset\R^n$ be a compact set with $0\in C$ and let $f\colon C\to\R^n$ be continuous and
		satisfy \eqref{eq:S}. If $f(0)\in T_C(0)$, then $f$ has a zero in $C$. In particular this is so
		if $C$ is star-shaped with respect to the origin \textup{(}that is, $sx\in C$ for all $x\in C$
		and $s\in[0,1]$\textup{)} and $f(0)\in C$. Consequently Theorem~\ref{thm:A} holds for compact
		sets which are star-shaped with respect to the origin.
	\end{corollary}
	
	\begin{proof}
		If $f(0)\in T_C(0)\cap\NN_C(0)$, then $\abs{f(0)}^2\le 0$. Hence the second alternative of
		Theorem~\ref{thm:nonconvex} is impossible when $f(0)\in T_C(0)$. If $C$ is star-shaped with
		respect to the origin and $y\in C\setminus\{0\}$, then the points $y/k$ belong to $C$, so
		$y/\abs{y}$ is a limiting direction and $y\in T_C(0)$; hence $C\subset T_C(0)$.
	\end{proof}
	
	\begin{example}\label{ex:nonconvex}
		(1) \emph{Smooth boundary points.} Suppose that near the origin $C=\{x:g(x)\le 0\}$, where $g$
		is of class $C^1$, $g(0)=0$ and $\nabla g(0)\neq 0$. The first order expansion of $g$ shows that
		$T_C(0)=\{u:\ip{\nabla g(0)}{u}\le 0\}$, so $\NN_C(0)=\{s\nabla g(0):s\ge 0\}$. As for convex
		bodies, the only exceptional values of $f(0)$ are the positive multiples of the outward normal;
		no convexity is needed.
		
		(2) \emph{A re-entrant corner.} Let $C=\{x\in\R^2:\abs{x}\le 1\}\setminus\{x: x_1>0,\
		\abs{x_2}<x_1\}$, the closed unit disc with an open quarter removed. Then
		$T_C(0)=\{u:\abs{u_2}\ge u_1\}$ contains the vectors $(-1,0)$, $(0,1)$, $(0,-1)$ and $(1,1)$,
		so $\NN_C(0)=\{0\}$. Although the origin is a boundary point, every continuous
		$f\colon C\to\R^2$ satisfying \eqref{eq:S} has a zero in $C$, whatever the value $f(0)$ is.
		
		(3) \emph{An annulus.} Let $a=(1,0)$ and $C=\{x\in\R^2:1\le\abs{x-a}\le 3\}$, so that the
		origin lies on the inner boundary circle, and let $f(x)=a-x$. On the inner circle
		$\abs{x}^2=2\ip{x}{a}$, hence $\ip{x}{f(x)}=-\ip{x}{a}=-\frac12\abs{x}^2\le 0$; on the outer
		circle $\abs{x}^2=8+2\ip{x}{a}$ and $\ip{x}{a}\ge-2$, hence $\ip{x}{f(x)}=-8-\ip{x}{a}<0$.
		Thus \eqref{eq:S} holds, and $f$ has no zero in $C$ because $a\notin C$. Here
		$T_C(0)=\{u:u_1\le 0\}$ and $f(0)=a$ spans $\NN_C(0)$, in accordance with
		Theorem~\ref{thm:nonconvex}.
		
		(4) In Example~\ref{ex:hyp}(2) the only limiting direction at the origin is $(1,0)$, so
		$\NN_C(0)=\{v:v_1\le 0\}$, and $f(0)=(0,1)$ belongs to this half-plane. That example therefore
		does not contradict Corollary~\ref{cor:starshaped}: the set is not star-shaped with respect to
		the origin and $f(0)\notin T_C(0)$.
	\end{example}
	
	The degree can be computed in all cases. This completes Proposition~\ref{prop:degree} and the
	remark following its proof, which treated only constant maps in the exceptional case.
	
	\begin{proposition}[The value of the degree]\label{prop:degree-general}
		Let $\Omega\subset\R^n$ be a bounded open set with $0\in\bd\Omega$, and let
		$f\in C(\cl\Omega;\R^n)$ have no zero on $\bd\Omega$ and satisfy $\ip{x}{f(x)}\le 0$ for all
		$x\in\bd\Omega$. Write $T=T_{\cl\Omega}(0)$.
		\begin{enumerate}[label=\textup{(\alph*)}]
			\item If $f(0)\notin T^\circ$, then $\deg(f,\Omega,0)=(-1)^n$.
			\item If $f(0)\notin T$, then $\deg(f,\Omega,0)=0$.
		\end{enumerate}
		Consequently $f(0)\in T\cup T^\circ$, and
		\[
		\deg(f,\Omega,0)=\begin{cases}(-1)^n&\text{if } f(0)\in T,\\[2pt] 0&\text{if } f(0)\in T^\circ
		.\end{cases}
		\]
	\end{proposition}
	
	\begin{proof}
		Let $v=f(0)$; then $v\neq 0$, because $0\in\bd\Omega$.
		
		(a) There is a limiting direction $u$ of $\cl\Omega$ at the origin with $\ip{v}{u}>0$. Let
		$x_k\in\cl\Omega\setminus\{0\}$ with $x_k\to 0$ and $x_k/\abs{x_k}\to u$, and choose
		$p_k\in\Omega$ with $\abs{p_k-x_k}\le\abs{x_k}/k$. Then $p_k\neq 0$ for $k\ge 2$, $p_k\to 0$ and
		$p_k/\abs{p_k}\to u$. We claim that $H_{p_k}$ has no zero on $[0,1]\times\bd\Omega$ when $k$ is
		large; by Lemma~\ref{lem:Hp}(a) this proves (a). If the claim fails, then along a subsequence
		there are $t_k$ and $y_k\in\bd\Omega$ with $H_{p_k}(t_k,y_k)=0$, and Lemma~\ref{lem:Hp}(b) gives
		$\abs{y_k}\le\abs{p_k}\to 0$ and $\ip{f(y_k)}{p_k/\abs{p_k}}\le 0$. In the limit,
		$\ip{v}{u}\le 0$, a contradiction.
		
		(b) Let $e=v/\abs{v}$. Since $e$ is not a limiting direction of $\cl\Omega$ at the origin and $f$
		is continuous, there are $\delta\in(0,1)$ and $r_0>0$ such that
		\begin{equation}\label{eq:away}
			\Bigl\lvert\frac{x}{\abs{x}}-e\Bigr\rvert\ge\delta\quad\text{and}\quad
			\abs{f(x)-v}\le\frac{\delta}{4}\abs{v}\qquad\text{for all } x\in\cl\Omega \text{ with }
			0<\abs{x}\le r_0 .
		\end{equation}
		Let $\phi(s)=\max\{0,1-s/r_0\}$ and
		\[
		g(x)=\phi(\abs{x})\,v-x,\qquad G(t,x)=t\,f(x)+(1-t)\,g(x),\qquad(t,x)\in[0,1]\times\cl\Omega .
		\]
		The map $g$ has no zero in $\cl\Omega$: $g(0)=v\neq 0$, and if $g(x)=0$ with $x\neq 0$, then
		$x=\phi(\abs{x})v$ with $\phi(\abs{x})>0$, so $0<\abs{x}<r_0$ and $x/\abs{x}=e$, which
		contradicts \eqref{eq:away}. We show that $G$ has no zero on $[0,1]\times\bd\Omega$. Let
		$G(t,x)=0$ with $x\in\bd\Omega$.
		\begin{itemize}
			\item If $x=0$, then $G(t,0)=tv+(1-t)v=v\neq 0$.
			\item If $\abs{x}\ge r_0$, then $\phi(\abs{x})=0$ and $t\,f(x)=(1-t)\,x$. This is impossible for
			$t=0$, since $x\neq 0$; for $t=1$, since $f$ has no zero on $\bd\Omega$; and for $0<t<1$, since
			then $\ip{x}{f(x)}>0$.
			\item If $0<\abs{x}<r_0$, put $\alpha=t+(1-t)\phi(\abs{x})$; then $\alpha>0$ and $\alpha\ge t$.
			The equation $G(t,x)=0$ reads $(1-t)x=z$ with
			\[
			z=\alpha v+t\bigl(f(x)-v\bigr),\qquad\abs{z-\alpha v}\le
			t\,\frac{\delta}{4}\abs{v}\le\frac{\delta}{4}\abs{\alpha v}
			\]
			by \eqref{eq:away}. In particular $z\neq 0$, so $t<1$ and $x/\abs{x}=z/\abs{z}$. For two
			nonzero vectors $z$, $b$ one has $\bigl\lvert z/\abs{z}-b/\abs{b}\bigr\rvert\le
			2\abs{z-b}/\abs{b}$; with $b=\alpha v$ this gives $\bigl\lvert
			x/\abs{x}-e\bigr\rvert\le\delta/2$, which contradicts \eqref{eq:away}.
		\end{itemize}
		By homotopy invariance, $\deg(f,\Omega,0)=\deg(g,\Omega,0)$, and $\deg(g,\Omega,0)=0$ by the
		solution property, since $g$ has no zero in $\Omega$.
		
		Finally, (a) and (b) cannot both apply, so $f(0)\in T\cup T^\circ$. If $f(0)\in T$, then
		$f(0)\notin T^\circ$ because $T\cap T^\circ=\{0\}$, and (a) applies; if $f(0)\in T^\circ$, then
		$f(0)\notin T$ and (b) applies.
	\end{proof}
	
	The elementary inequality used in (b) follows from
	$z/\abs{z}-b/\abs{b}=(z-b)/\abs{b}+z\,(\abs{b}-\abs{z})/(\abs{z}\abs{b})$.
	
	\begin{corollary}[Convex bodies]\label{cor:degree-convex}
		Let $C\subset\R^n$ be a convex body with $0\in\bd C$, and let $f\colon C\to\R^n$ be continuous,
		satisfy \eqref{eq:S} and have no zero on $\bd C$. Then $f(0)\in\TC(0)\cup\NC(0)$ and
		\[
		\deg(f,\inte C,0)=\begin{cases}(-1)^n&\text{if } f(0)\notin\NC(0),\\[2pt] 0&\text{if }
		f(0)\in\NC(0) .\end{cases}
		\]
	\end{corollary}
	
	\begin{proof}
		Apply Proposition~\ref{prop:degree-general} to $\Omega=\inte C$, for which $\cl\Omega=C$ and
		$\bd\Omega=\bd C$ by Lemma~\ref{lem:body}(a), $T=\TC(0)$ and $T^\circ=\NC(0)$.
	\end{proof}
	
	Thus, for a map without zeros on the boundary, the alternative of Theorem~\ref{thm:B} is a
	statement about the degree: it equals $(-1)^n$ when $f(0)$ is not an outward normal at the
	origin, and $0$ when it is, even if $f$ has zeros in the latter case. The inclusion
	$f(0)\in T\cup T^\circ$ of Proposition~\ref{prop:degree-general} is a weak form of
	Theorem~\ref{thm:C}, valid for arbitrary bounded open sets. It does not require the absence
	of zeros on the boundary: if $f\in C(\cl\Omega;\R^n)$ satisfies the sign condition on
	$\bd\Omega$ and $f(0)\neq 0$, then for every $\eps>0$ the map $f_\eps(x)=f(x)-\eps x$
	satisfies $\ip{x}{f_\eps(x)}\le-\eps\abs{x}^2<0$ on $\bd\Omega\setminus\{0\}$ and
	$f_\eps(0)=f(0)$, so it has no zero on $\bd\Omega$, and the proposition, applied to $f_\eps$,
	gives $f(0)\in T\cup T^\circ$. The same device will be used in Remark~\ref{rem:bindex}.
	
	\begin{remark}[Related work]
		Zeros and fixed points on non-convex sets are usually studied under tangency conditions imposed
		at every boundary point, formulated with the contingent cone or with Clarke's tangent cone; the
		Euler characteristic of the set then enters. See \cite{CLS95}, \cite{BK97}, \cite{CC01} and
		\cite{FZ22}. For planar maps, Fonda and Klun \cite{FK19} compute the degree under an avoiding
		cones condition at all boundary points. Theorem~\ref{thm:nonconvex} is of a different kind: the
		boundary condition refers to a single base point, no regularity of the set is assumed, and the
		topology of the set plays no role; the price is the exceptional alternative. For star-shaped
		sets with a quantitative star-shapedness assumption, a recent preprint of Cheng, Liu and Zhang
		\cite{CLZ26} obtains an alternative of a different form for self-maps (the centre is a fixed
		point or there are many eigenvectors).
	\end{remark}
	
	\begin{resq}\label{q:selfmaps}
		Characterise the compact sets $C\subset\R^n$ with $0\in C$ which have the property of
		Theorem~\ref{thm:A}: every continuous $f\colon C\to C$ satisfying \eqref{eq:S} has a zero.
	\end{resq}
	
	By Theorem~\ref{thm:nonconvex} it suffices that $C\cap\NN_C(0)=\{0\}$; this covers the sets
	which are star-shaped with respect to the origin, since for these $C\subset T_C(0)$. The
	condition is not necessary: for the two-point set $C=\{0,v\}$, $v\neq 0$, we have
	$\NN_C(0)=\R^n$, but \eqref{eq:S} forces $f(v)=0$ for every self-map. On the other hand, the
	set of Example~\ref{ex:hyp}(2) does not have the property. Note that the maps constructed in
	Proposition~\ref{prop:sharp-nonconvex} are in general not self-maps. We do not know a condition
	which is both necessary and sufficient.
	
	\subsection{Location and number of zeros}\label{subsec:location}
	
	Theorems~\ref{thm:A} and~\ref{thm:B} assert the existence of a zero. When the origin is a
	boundary point and the values of $f$ on the boundary are tangent directions at the origin,
	for instance for self-maps, much more is true: some zeros can be located in advance, and the
	proof uses only the continuity of $f$.
	
	\begin{theorem}[Location of zeros]\label{thm:location}
		Let $C\subset\R^n$ be a convex body with $0\in\bd C$, and let $f\colon C\to\R^n$ be continuous
		with
		\[
		\ip{x}{f(x)}\le 0\quad\text{and}\quad f(x)\in\TC(0)\qquad\text{for all } x\in\bd C .
		\]
		\textup{(}The second condition holds if $f(\bd C)\subset C$, in particular under the hypotheses of
		Theorem~\ref{thm:A}.\textup{)} Let
		\[
		Z_C=\bd C\cap\inte\TC(0)\cap\bigl(-\NC(0)\bigr).
		\]
		\begin{enumerate}[label=\textup{(\alph*)}]
			\item The set $Z_C$ is nonempty, and $f(x)=0$ for every $x\in Z_C$.
			\item $f(x)=0$ for every $x\in\bd C$ such that $\ip{x}{y}>0$ for all $y\in\TC(0)\setminus\{0\}$.
		\end{enumerate}
	\end{theorem}
	
	The set $Z_C$ consists of the points at which the rays from the origin in the directions of
	$\inte\TC(0)\cap(-\NC(0))$ leave $C$; it depends only on $C$. The points in (b) are those of
	$\bd C\cap(-\inte\NC(0))$, because the interior of the polar of a closed cone $K$ is
	$\{v:\ip{v}{y}<0 \text{ for all } y\in K\setminus\{0\}\}$. In particular there are no such
	points when $\NC(0)$ has empty interior, for instance at a smooth boundary point when
	$n\ge 2$.
	
	\begin{proof}
		Write $T=\TC(0)$ and $N=\NC(0)$; recall that $N=T^\circ$ and $T=N^\circ$
		(Lemma~\ref{lem:cones}(b)).
		
		(b) Since $f(x)\in T$, the assumption $f(x)\neq 0$ would give $\ip{x}{f(x)}>0$, which
		contradicts the sign condition.
		
		(a) \emph{Step 1: every point of $Z_C$ is a zero.} Let $x^*\in Z_C$. By
		Lemma~\ref{lem:body}(b), $x^*=tq$ with $q\in\inte C$ and $t>0$; moreover $t>1$, since otherwise
		$x^*=(1-t)\,0+tq\in\inte C$ by Lemma~\ref{lem:body}(a). Fix $\rho>0$ with $B(q,\rho)\subset C$.
		
		First, $sx^*\notin C$ for every $s>1$: otherwise $x^*$ would be a point of the segment from
		$sx^*\in C$ to $q$ different from $sx^*$, hence an interior point of $C$ by
		Lemma~\ref{lem:body}(a).
		
		Let $w\in\R^n$ with $\ip{w}{x^*}=0$ and $\abs{w}<\rho$. The set $\{s\ge 0:sx^*+w\in C\}$ is
		compact, and it contains $1/t$ because $q+w\in C$. Let $\sigma(w)$ be its largest element and
		\[
		x_w=\sigma(w)\,x^*+w .
		\]
		Then $\sigma(w)>0$, $x_w\in C$, and $x_w\in\bd C$, since otherwise $(\sigma(w)+\eta)x^*+w\in C$
		for small $\eta>0$. By the previous paragraph $\sigma(0)=1$ and $x_0=x^*$.
		
		We claim that $\sigma(w)\to 1$ as $w\to 0$. Let $w_k\to 0$ and let $\bar s$ be a limit point of
		the bounded sequence $(\sigma(w_k))$. Then $\bar sx^*\in C$ because $C$ is closed, so
		$\bar s\le 1$. On the other hand, let $\theta\in(0,1)$ and $\abs{w}<(1-\theta)\rho$. The point
		\[
		\theta x^*+(1-\theta)\Bigl(q+\frac{w}{1-\theta}\Bigr)=\Bigl(\theta+\frac{1-\theta}{t}\Bigr)x^*+w
		\]
		is a convex combination of two points of $C$, so $\sigma(w)\ge\theta+(1-\theta)/t$. Hence
		$\bar s\ge\theta+(1-\theta)/t$ for every $\theta\in(0,1)$, and $\bar s\ge 1$. This proves the
		claim, and $x_w\to x^*$ as $w\to 0$.
		
		Now we use the hypotheses at the boundary point $x_w$. Since $f(x_w)\in T$ and $-x^*\in N$, we
		have $\ip{x^*}{f(x_w)}\ge 0$. The sign condition reads
		$\sigma(w)\ip{x^*}{f(x_w)}+\ip{w}{f(x_w)}\le 0$, and therefore
		\[
		\ip{w}{f(x_w)}\le 0\qquad\text{for all } w\perp x^* \text{ with } \abs{w}<\rho .
		\]
		Let $u$ be a unit vector orthogonal to $x^*$. Taking $w=\eps u$, dividing by $\eps$ and letting
		$\eps\to 0$ we obtain $\ip{u}{f(x^*)}\le 0$, by the continuity of $f$ at $x^*$. The same holds
		for $-u$, so $f(x^*)$ is orthogonal to every vector orthogonal to $x^*$: $f(x^*)=c\,x^*$ for
		some $c\in\R$. Finally, for $w=0$ the two inequalities $\ip{x^*}{f(x^*)}\ge 0$ and
		$\ip{x^*}{f(x^*)}\le 0$ give $c\abs{x^*}^2=0$. Hence $f(x^*)=0$.
		
		\emph{Step 2: $Z_C$ is nonempty.} Since $0\in\bd C$, the set $S=\{\nu\in N:\abs{\nu}=1\}$ is
		nonempty (Lemma~\ref{lem:cones}(c)) and compact. Fix $q\in\inte C$ and $\rho>0$ with
		$\cl B(q,\rho)\subset C$. For $\nu\in S$ we have $\ip{\nu}{q+\rho\nu}\le 0$, that is,
		$\ip{\nu}{-q}\ge\rho$. Hence $\ip{y}{-q}\ge\rho$ for all $y$ in the convex hull $K$ of $S$,
		which is a compact convex subset of $N$ not containing the origin. Let $m$ be the point of $K$
		nearest to the origin. Then $m\in N\setminus\{0\}$, and \eqref{eq:proj} with $z=0$ gives
		$\ip{m}{y}\ge\abs{m}^2$ for all $y\in K$, in particular for all $y\in S$. If
		$\abs{z+m}\le\abs{m}^2$ and $\nu\in S$, then
		$\ip{z}{\nu}=-\ip{m}{\nu}+\ip{z+m}{\nu}\le-\abs{m}^2+\abs{m}^2=0$; thus the closed ball with
		centre $-m$ and radius $\abs{m}^2$ is contained in $N^\circ=T$, and
		\[
		-m\in\inte T\cap(-N) .
		\]
		By Lemma~\ref{lem:body}(b), $-sm\in\inte C$ for some $s>0$. Let $\bar s$ be the largest number
		with $-\bar sm\in C$; then $\bar s>0$ and $x^*=-\bar sm\in\bd C$. Since $\inte T$ and $-N$ are
		invariant under multiplication by positive numbers, $x^*\in Z_C$.
	\end{proof}
	
	\begin{corollary}[Theorem~\ref{thm:A} when $0\in\bd C$]\label{cor:elementary}
		Let $C\subset\R^n$ be a convex compact set with $0\in\bd C$, and let $f\colon C\to C$ be
		continuous and satisfy \eqref{eq:S}. If $C$ has empty interior, then $f(0)=0$. If $C$ has
		nonempty interior, then $f$ vanishes on the nonempty set $Z_C\subset\bd C$.
	\end{corollary}
	
	\begin{proof}
		If $C$ has empty interior, then $\bd C=C$. For $y\in C$ and $s\in(0,1]$ the sign condition at
		the point $sy$ gives $\ip{y}{f(sy)}\le 0$, and letting $s\to 0$ we get $\ip{y}{f(0)}\le 0$;
		hence $f(0)\in\NC(0)$. Since $f(0)\in C\subset\TC(0)$ and $\NC(0)\cap\TC(0)=\{0\}$, we conclude
		that $f(0)=0$. If $C$ has nonempty interior, apply Theorem~\ref{thm:location}(a).
	\end{proof}
	
	\begin{remark}[The topological content of Theorems~\ref{thm:A}
	and~\ref{thm:B}]\label{rem:topology}
		(1) Corollary~\ref{cor:elementary} gives a fifth proof of Theorem~\ref{thm:A} in the case
		$0\in\bd C$, which is the case considered in the Question; the first four are the three proofs
		of Section~\ref{sec:question} and the one which follows Proposition~\ref{prop:radial}. In
		contrast to these, it uses neither the degree nor a fixed point theorem. It shows that the
		topological content of Theorem~\ref{thm:A} lies entirely in the classical case $0\in\inte C$,
		which contains Brouwer's fixed point theorem: if $h$ is a continuous map of $\cl B(0,1)$ into
		itself, then $g=\frac12(h-\id)$ maps the ball into itself and satisfies
		$2\ip{x}{g(x)}\le\abs{x}\abs{h(x)}-\abs{x}^2\le 0$ for $\abs{x}=1$, and the zeros of $g$ are
		the fixed points of $h$. It also shows that, under the hypotheses of Theorem~\ref{thm:A} with
		$0\in\bd C$ and $\inte C\neq\varnothing$, the map $f$ always has a zero on $\bd C$, so that the
		degree $\deg(f,\inte C,0)$ is never defined for such maps; in Proposition~\ref{prop:degree}
		and Corollary~\ref{cor:degree-convex} the hypothesis that $f$ has no zero on $\bd C$ can only
		be satisfied by maps for which some value $f(x)$, $x\in\bd C$, lies outside $\TC(0)$.
		
		(2) In contrast, Theorem~\ref{thm:B} with $0\in\bd C$ is not elementary: it implies Brouwer's
		theorem, already for a ball. Indeed, let $g\colon\cl B(0,1)\to\R^n$ be continuous with
		$g(y)=-y$ for $\abs{y}=1$. Fix a unit vector $a$, let $C=\cl B(a,1)$ and $f(x)=g(x-a)$. For
		$x\in\bd C$ we have $\abs{x}^2=2\ip{x}{a}$ and $f(x)=a-x$, so
		$\ip{x}{f(x)}=-\frac12\abs{x}^2\le 0$. Moreover $f(0)=g(-a)=a$, and $\NC(0)=\{-sa:s\ge 0\}$ does
		not contain $a$. By Theorem~\ref{thm:B}, $f$ has a zero, hence $g$ has a zero. Consequently
		there is no continuous retraction $r$ of the closed unit ball onto its boundary (apply the
		above to $g=-r$), and Brouwer's fixed point theorem follows by the classical argument: if a
		continuous map $h$ of the ball into itself had no fixed point, the point $r(x)$ at which the ray
		from $h(x)$ through $x$ meets the sphere would define such a retraction. Therefore the degree,
		or an equivalent tool, cannot be avoided in the proof of Theorem~\ref{thm:B}.
	\end{remark}
	
	\begin{example}\label{ex:location}
		(1) \emph{Smooth points.} If $\NC(0)=\{s\nu:s\ge 0\}$ with $\abs{\nu}=1$, then
		$\inte\TC(0)\cap(-\NC(0))=\{-s\nu:s>0\}$, and $Z_C$ consists of one point: the point at which
		the inner normal ray $\{-s\nu:s\ge 0\}$ leaves $C$. For $C=[0,b]\subset\R$ this is the point
		$b$ (Example~\ref{ex:dim1}); for the disc $C=\cl B(a,1)$ of Example~\ref{ex:disc} it is the
		point $2a$, which is the only zero of the map considered there. Hence
		Theorem~\ref{thm:location}(a) cannot be improved for the disc.
		
		(2) \emph{The square.} For $C=[0,1]^2$ we have $\inte\TC(0)\cap(-\NC(0))=\{x:x_1>0,\ x_2>0\}$,
		and $Z_C$ is the union of the two sides $\{x_1=1\}$ and $\{x_2=1\}$ without the points $(1,0)$
		and $(0,1)$. This is the observation made in Example~\ref{ex:square}. The map of that example
		does not vanish at the points $(s,0)$, $0<s<1$, although they belong to
		$\bd C\cap(-\NC(0))$; so in the definition of $Z_C$ the interior of $\TC(0)$ cannot be replaced
		by $\TC(0)\setminus\{0\}$.
		
		(3) \emph{The triangle of Example~\ref{ex:triangle}.} Here $\TC(0)=\{u:\abs{u_2}\le 2u_1\}$,
		$-\NC(0)=\{x:x_1\ge 2\abs{x_2}\}$, and $Z_C=\{(1,x_2):\abs{x_2}\le\frac12\}$. The map of
		Example~\ref{ex:triangle} vanishes at the points $(1,x_2)$ with $x_2\le 1$, in accordance with
		the theorem.
		
		(4) \emph{Acute corners.} Let $0<\eps<1$ and let $C\subset\R^2$ be the triangle with vertices
		$(0,0)$, $(1,\eps)$, $(1,-\eps)$. Then $\TC(0)=\{u:\abs{u_2}\le\eps u_1\}$, and
		$\ip{x}{y}=x_1y_1+x_2y_2\ge(1-\eps^2)x_1y_1>0$ for all nonzero $x,y\in\TC(0)$. By
		Theorem~\ref{thm:location}(b) and continuity, every continuous $f\colon C\to\R^2$ with
		\eqref{eq:S} and $f(\bd C)\subset\TC(0)$ vanishes identically on $\bd C$. The same holds for
		every convex body $C\subset\R^n$, $n\ge 2$, with $0\in\bd C$ such that $\ip{x}{y}>0$ for all
		nonzero $x,y\in\TC(0)$; in dimension one the origin is an isolated point of $\bd C$ and the
		continuity argument is not available, as the map $f(x)=1-x$ on $[0,1]$ shows.
	\end{example}
	
	For a convex body $C$ with $0\in\bd C$ let
	\[
	\mathcal Z(C)=\bigcap\bigl\{f^{-1}(0): f\colon C\to C \text{ continuous and satisfying \eqref{eq:S}}\bigr\}
	\]
	be the set of zeros common to all maps of Theorem~\ref{thm:A}; we call its points the
	\emph{forced zeros} of $C$. It is a closed set. By Theorem~\ref{thm:location}(a) it contains
	$Z_C$, and by Theorem~\ref{thm:C}(i) it contains the origin when the origin is a singular
	boundary point. The next proposition bounds $\mathcal Z(C)$ from above and determines it when
	the origin is a smooth boundary point. Its proof uses the extension theorem of Tietze
	\cite{Mun14}: a continuous real function on a closed subset of $\R^n$ has a continuous
	extension to $\R^n$.
	
	\begin{proposition}[Forced zeros]\label{prop:forced}
		Let $C\subset\R^n$ be a convex body with $0\in\bd C$.
		\begin{enumerate}[label=\textup{(\alph*)}]
			\item $Z_C\subset\mathcal Z(C)\subset\bd C\cap\bigl(-\NC(0)\bigr)$, and
			$\bd C\cap(-\NC(0))$ is the union of $Z_C$ and of $\bd C\cap\bd\TC(0)\cap(-\NC(0))$. Thus only
			the points of the latter set remain to be decided; the origin is one of them.
			\item A point $x\in\bd C$ belongs to $\mathcal Z(C)$ if $\ip{x}{z}>0$ for all
			$z\in C\setminus\{0\}$.
			\item If the origin is a smooth boundary point of $C$, then $\mathcal Z(C)=Z_C$, and this set
			consists of the single point at which the inner normal ray leaves $C$. In particular, there is
			a continuous map $f\colon C\to C$ satisfying \eqref{eq:S} with $f(0)\neq 0$.
		\end{enumerate}
	\end{proposition}
	
	\begin{proof}
		Write $T=\TC(0)$ and $N=\NC(0)$.
		
		(a) The first inclusion is Theorem~\ref{thm:location}(a). Next, $\mathcal Z(C)\subset\bd C$:
		if $q\in C\setminus\{0\}$ and $d=\max_{x\in C}\dist(x,\bd C)$, the map
		$x\mapsto d^{-1}\dist(x,\bd C)\,q$ maps $C$ into $C$, vanishes on $\bd C$, so that it satisfies
		\eqref{eq:S}, and has no zero in $\inte C$. Now let $x_0\in C$ with $x_0\notin-N$. By the
		definition of the normal cone there is $y_0\in C$ with $\ip{x_0}{y_0}<0$. Let
		$M=\max_{x\in C}\abs{\ip{x}{y_0}}$ and
		\[
		f(x)=\frac{1}{M}\,\max\bigl\{0,-\ip{x}{y_0}\bigr\}\,y_0,\qquad x\in C .
		\]
		This map is continuous, $f(x)\in C$ because $f(x)$ is a convex combination of $0$ and $y_0$,
		and $\ip{x}{f(x)}=-M^{-1}\max\{0,-\ip{x}{y_0}\}^2\le 0$ for all $x\in C$. Since $f(x_0)\neq 0$,
		the point $x_0$ is not a forced zero. This proves the second inclusion. Finally, a point
		$x\in\bd C\cap(-N)$ belongs to $C\subset T$; it lies either in $\inte T$, and then $x\in Z_C$,
		or on $\bd T$. The origin lies on $\bd T$, because $T\neq\R^n$: otherwise $N=T^\circ=\{0\}$,
		which contradicts Lemma~\ref{lem:cones}(c).
		
		(b) Let $f\colon C\to C$ satisfy \eqref{eq:S}. If $f(x)\neq 0$, then $\ip{x}{f(x)}>0$ by the
		assumption on $x$, applied to $z=f(x)$; this contradicts \eqref{eq:S}.
		
		(c) Let $N=\{s\nu:s\ge 0\}$ with $\abs{\nu}=1$. Then $T=N^\circ=\{u:\ip{u}{\nu}\le 0\}$,
		$\inte T\cap(-N)=\{-s\nu:s>0\}$ and $\bd T\cap(-N)=\{0\}$. Hence $Z_C$ consists of the single
		point $x^*$ at which the ray $\{-s\nu:s\ge 0\}$ leaves $C$ (Example~\ref{ex:location}(1)), and
		$\mathcal Z(C)\subset\{0,x^*\}$ by (a). It remains to construct a continuous map
		$f\colon C\to C$ which satisfies \eqref{eq:S} and does not vanish at the origin.
		
		\emph{Step 1: every limiting direction $u$ of $\bd C$ at the origin is orthogonal to $\nu$.}
		Since $u\in T$, we have $\ip{u}{\nu}\le 0$. Suppose that $\ip{u}{\nu}<0$. Then $u\in\inte T$, and
		by Lemma~\ref{lem:body}(b) there are $s>0$ and $\rho>0$ with $B(su,\rho)\subset\inte C$. By
		Lemma~\ref{lem:body}(a), $ty\in\inte C$ for all $y\in B(su,\rho)$ and $t\in(0,1]$. Let
		$x_k\in\bd C\setminus\{0\}$ with $x_k\to 0$ and $x_k/\abs{x_k}\to u$. For large $k$ we have
		$t_k=\abs{x_k}/s\le 1$ and $x_k/t_k=s\,x_k/\abs{x_k}\in B(su,\rho)$, so $x_k\in\inte C$, a
		contradiction.
		
		\emph{Step 2: a map on the boundary.} Since $-\nu\in\inte T$, Lemma~\ref{lem:body}(b) gives
		$s_0>0$ and $\rho>0$ with $\cl B(-s_0\nu,\rho)\subset C$. By Step~1 and the compactness of the
		unit sphere there is $r>0$ such that
		\[
		\abs{\ip{\nu}{x}}\le\frac{\rho}{s_0}\,\abs{x}\qquad\text{for all } x\in\bd C \text{ with } \abs{x}\le r .
		\]
		Let $\chi(x)=\max\{0,1-\abs{x}/r\}$ and define $f_0\colon\bd C\to\R^n$ by $f_0(0)=-s_0\nu$ and
		\[
		f_0(x)=s_0\,\chi(x)\bigl(-\nu+\ip{\nu}{\hat x}\,\hat x\bigr),\qquad\hat
		x=\frac{x}{\abs{x}},\qquad x\neq 0 .
		\]
		For $0<\abs{x}\le r$ the point $s_0(-\nu+\ip{\nu}{\hat x}\hat x)$ has distance
		$s_0\abs{\ip{\nu}{\hat x}}\le\rho$ from $-s_0\nu$, so it belongs to $C$, and $f_0(x)\in C$ as a
		convex combination of this point and the origin; for $\abs{x}\ge r$ we have $f_0(x)=0\in C$.
		The map $f_0$ is continuous on $\bd C\setminus\{0\}$, and it is continuous at the origin because
		\[
		\abs{f_0(x)-f_0(0)}=s_0\,\bigl\lvert(1-\chi(x))\,\nu+\chi(x)\ip{\nu}{\hat x}\hat x\bigr\rvert
		\le s_0\bigl(1-\chi(x)\bigr)+s_0\abs{\ip{\nu}{\hat x}}\longrightarrow 0
		\]
		as $x\to 0$ in $\bd C\setminus\{0\}$, by Step~1. Moreover
		\[
		\ip{x}{f_0(x)}=s_0\,\chi(x)\bigl(-\ip{x}{\nu}+\ip{\nu}{\hat x}\abs{x}\bigr)=0\qquad\text{for
		all } x\in\bd C .
		\]
		
		\emph{Step 3: extension.} By the theorem of Tietze, applied to the components of $f_0$, there is
		a continuous map $F\colon C\to\R^n$ with $F=f_0$ on $\bd C$. Let $f=P_C\circ F$, where $P_C$ is
		the metric projection onto $C$ (Lemma~\ref{lem:proj}). Then $f\colon C\to C$ is continuous and
		$f=f_0$ on $\bd C$, because $f_0(\bd C)\subset C$. Hence $f$ satisfies \eqref{eq:S}, and
		$f(0)=-s_0\nu\neq 0$.
	\end{proof}
	
	Part (b) is the variant of Theorem~\ref{thm:location}(b) for self-maps, with $C$ in place of
	$\TC(0)$; it can give forced zeros on $\bd\TC(0)$. Part (c) agrees with Theorem~\ref{thm:C}(ii):
	for a self-map, $f(0)=c\nu$ with $c\le 0$, and (c) shows that $c<0$ occurs for every convex body
	with a smooth boundary point at the origin, as in Example~\ref{ex:disc}. When the origin is a
	singular boundary point, the two bounds of part (a) are in general both strict.
	
	\begin{example}\label{ex:forced}
		(1) \emph{A set all of whose boundary points are forced zeros.} Let
		$C=\{x\in\R^2:x_2^2\le x_1\le 1,\ x_2\ge 0\}$. Then $\TC(0)$ is the closed first quadrant,
		$-\NC(0)=\TC(0)$, and $Z_C$ consists of the points of $\bd C$ with $x_1>0$ and $x_2>0$. The
		points $x=(s,0)$, $0<s<1$, lie on $\bd\TC(0)$ and are not in the closure of $Z_C$, and
		Theorem~\ref{thm:location}(b) does not apply to them, because $(0,1)\in\TC(0)$. But
		$\ip{x}{z}=sz_1>0$ for all $z\in C\setminus\{0\}$, since $z_1\ge z_2^2$. By
		Proposition~\ref{prop:forced}(b) these points are forced zeros, and since the origin is a
		singular boundary point, $\mathcal Z(C)=\bd C$: every continuous map of $C$ into itself which
		satisfies \eqref{eq:S} vanishes on the whole boundary. For the square $[0,1]^2$, which has the
		same cones at the origin, the points $(s,0)$, $0<s<1$, are not forced zeros
		(Example~\ref{ex:location}(2)).
		
		(2) \emph{The cube.} Let $C=[0,1]^n$ with $n\ge 2$, let $F_i=\{x\in C:x_i=0\}$ be the facets
		through the origin, and let $\operatorname{relint}F_i=\{x\in C:x_i=0,\ 0<x_j<1 \text{ for }
		j\neq i\}$ be their relative interiors. Then
		\[
		\mathcal Z(C)=\bd C\setminus\bigl(\operatorname{relint}F_1\cup\dots\cup\operatorname{relint}F_n\bigr) .
		\]
		Indeed, let $f\colon C\to C$ be continuous with \eqref{eq:S}. All components $f_i$ are
		nonnegative, so for $x\in\bd C$ the inequality $\sum_ix_if_i(x)\le 0$ forces $x_if_i(x)=0$ for
		every $i$; thus $f_i(x)=0$ whenever $x\in\bd C$ and $x_i>0$. Let $x\in\bd C$ with $x_i=0$ and
		$x\notin \operatorname{relint}F_i$. Then $x_j\in\{0,1\}$ for some $j\neq i$, the points
		$x+te_i$, $0<t\le 1$, belong to $\bd C$ and have a positive $i$th coordinate, so
		$f_i(x+te_i)=0$, and $f_i(x)=0$ by continuity. Hence $f(x)=0$ for every $x\in\bd C$ outside
		the sets $\operatorname{relint}F_i$. Conversely, the map
		\[
		g(y)=(1-y_i)\prod_{j\neq i}y_j(1-y_j)\;e_i
		\]
		maps $C$ into $C$, satisfies $\ip{y}{g(y)}=0$ on $\bd C$, where one of the factors of
		$y_i(1-y_i)\prod_{j\neq i}y_j(1-y_j)$ vanishes, and $g(x)\neq 0$ for $x\in
		\operatorname{relint}F_i$.
		
		For $n=2$ the set $\mathcal Z(C)$ consists of the two far sides and the origin, in accordance
		with Example~\ref{ex:square}. For $n\ge 3$ it contains the edges $\{se_i:0\le s\le 1\}$ through
		the origin. Their points with $0<s<1$ are not in the closure of $Z_C$, which is the union of the
		far facets $\{x_i=1\}$, and Proposition~\ref{prop:forced}(b) does not apply to them, because
		$\ip{se_i}{e_j}=0$. Here the zeros are forced by the constraints on two adjacent facets and by
		continuity. Thus $\mathcal Z(C)$ is in general neither the closure of the set of zeros given by
		Theorem~\ref{thm:location} and Proposition~\ref{prop:forced}(b), together with the origin, nor
		the whole set $\bd C\cap(-\NC(0))$, which for the cube is $\bd C$.
	\end{example}
	
	The cube shows that the points of $\bd C\cap\bd\TC(0)\cap(-\NC(0))$ have to be examined one by
	one. The next proposition does this with the help of the normal cone of $C$ at the point
	itself. As for the origin in Theorem~\ref{thm:C}, we call a boundary point $x$ of a convex body
	$C$ \emph{smooth} if $\NC(x)=\{s\nu(x):s\ge 0\}$ with a unit vector $\nu(x)$, the outward unit
	normal at $x$, and \emph{singular} if $\NC(x)$ contains two linearly independent vectors.
	Every boundary point is of one of the two kinds, because $\NC(x)\neq\{0\}$ by
	Lemma~\ref{lem:cones}(c) and $\NC(x)$ contains no line: if $v$ and $-v$ belong to $\NC(x)$,
	then $\ip{v}{y-x}=0$ for all $y\in C$, and $v=0$ because $C$ has interior points.
	
	\begin{proposition}[Forced zeros on the boundary of the tangent cone]\label{prop:forced2}
		Let $C\subset\R^n$ be a convex body with $0\in\bd C$, and write $N=\NC(0)$.
		\begin{enumerate}[label=\textup{(\alph*)}]
			\item Let $x\in\bd C\cap(-N)$ and let $f\colon C\to C$ be continuous with \eqref{eq:S}. Then
			$\ip{u}{f(x)}\le 0$ for every $u\in\bd\TC(x)$.
			\item Every singular boundary point of $C$ which lies in $-N$ is a forced zero.
			\item Let $x\in\bd C\cap(-N)$ be a smooth boundary point of $C$ and let $f\colon C\to C$ be
			continuous with \eqref{eq:S}. Then $f(x)=-s\nu(x)$ with $s\ge 0$, and $s>0$ is possible only
			if $\ip{x}{\nu(x)}=0$ and $-s\nu(x)\in C$. Thus $x$ is a forced zero unless the supporting
			hyperplane of $C$ at $x$ passes through the origin and the segment from the origin in the
			direction $-\nu(x)$ stays in $C$ for a positive length.
			\item Let $x\in\bd C$, and suppose that there are a relatively open neighbourhood $W$ of $x$
			in $\bd C$ and a number $\delta>0$ such that every $y\in W$ is a smooth boundary point of $C$
			with $-\delta\nu(y)\in C$. Then $x$ is not a forced zero. Conversely, if $x$ has a relatively
			open neighbourhood $W$ in $\bd C$ which consists of smooth boundary points of $C$ and is
			contained in $-N$, and if $x$ is not a forced zero, then there are $\delta>0$ and a relatively
			open neighbourhood $W'\subset W$ of $x$ with $-\delta\nu(y)\in C$ for all $y\in W'$.
		\end{enumerate}
	\end{proposition}
	
	\begin{proof}
		We use repeatedly that $x\in -N$ means $\ip{x}{w}\ge 0$ for all $w\in C$.
		
		(a) It suffices to consider a unit vector $u\in\bd\TC(x)$. The set $C-x$ is a convex body with
		the origin on its boundary, and its tangent cone at the origin is $\TC(x)$. By
		Lemma~\ref{lem:directions}, applied to $C-x$, there are $y_k\in\bd C\setminus\{x\}$ with
		$y_k\to x$ and $(y_k-x)/\abs{y_k-x}\to u$. Since $f(y_k)\in C$ and $x\in -N$, we have
		$\ip{x}{f(y_k)}\ge 0$, and $\ip{y_k}{f(y_k)}\le 0$ by \eqref{eq:S}. Hence
		$\ip{y_k-x}{f(y_k)}\le 0$. Dividing by $\abs{y_k-x}$ and letting $k\to\infty$ we obtain
		$\ip{u}{f(x)}\le 0$.
		
		(b) Let $x\in\bd C\cap(-N)$ be a singular boundary point and let $f\colon C\to C$ be
		continuous with \eqref{eq:S}. The cone $K=\TC(x)$ is closed and convex, it has nonempty
		interior because $C$ has, and $K^\circ=\NC(x)$ contains two linearly independent vectors. By
		Lemma~\ref{lem:segments} every point of $\inte K$ is a convex combination of two points of
		$\bd K$, so (a) gives $\ip{u}{f(x)}\le 0$ for all $u\in K$, that is, $f(x)\in K^\circ=\NC(x)$.
		By the definition of the normal cone, applied to the point $f(x)\in C$, and by \eqref{eq:S},
		\[
		\abs{f(x)}^2\le\ip{f(x)}{x}\le 0 .
		\]
		Hence $f(x)=0$.
		
		(c) Let $\nu=\nu(x)$. Now $\TC(x)=\NC(x)^\circ=\{u:\ip{u}{\nu}\le 0\}$, and $\bd\TC(x)$ is the
		hyperplane orthogonal to $\nu$. Applying (a) to $u$ and to $-u$ we get $\ip{u}{f(x)}=0$ for all
		$u$ orthogonal to $\nu$, so $f(x)=c\nu$ with $c\in\R$. Since $f(x)\in C\subset x+\TC(x)$, we
		have $c-\ip{x}{\nu}=\ip{f(x)-x}{\nu}\le 0$, and \eqref{eq:S} gives $c\ip{x}{\nu}\le 0$. Moreover
		$\ip{x}{\nu}\ge 0$ by Lemma~\ref{lem:cones}(e). If $\ip{x}{\nu}>0$, the second inequality gives
		$c\le 0$; if $\ip{x}{\nu}=0$, the first one does. Thus $f(x)=-s\nu$ with $s=-c\ge 0$. If $s>0$,
		then $-s\nu=f(x)\in C$, and $x\in -N$ gives $\ip{x}{-s\nu}\ge 0$, hence $\ip{x}{\nu}\le 0$ and
		therefore $\ip{x}{\nu}=0$.
		
		(d) The outward unit normal is continuous on the set of smooth boundary points: if $y_k\to y$
		are smooth boundary points and $\nu'$ is a limit point of $(\nu(y_k))$, then $\abs{\nu'}=1$ and
		$\ip{\nu'}{w-y}=\lim\ip{\nu(y_k)}{w-y_k}\le 0$ for all $w\in C$, so $\nu'\in\NC(y)$ and
		$\nu'=\nu(y)$. Choose $r>0$ such that $\bd C\cap\cl B(x,r)\subset W$, let
		$\theta(y)=\max\{0,1-\abs{y-x}/r\}$, and define $f_0\colon\bd C\to\R^n$ by
		\[
		f_0(y)=-\delta\,\theta(y)\,\nu(y)\quad\text{if } \abs{y-x}<r,\qquad f_0(y)=0\quad\text{otherwise.}
		\]
		The map $f_0$ is continuous, because $\nu$ is continuous on $W$ and $\theta(y)\to 0$ as
		$\abs{y-x}\to r$. Its values lie in $C$, since $f_0(y)$ is a convex combination of the origin
		and of $-\delta\nu(y)\in C$. Finally
		$\ip{y}{f_0(y)}=-\delta\,\theta(y)\ip{y}{\nu(y)}\le 0$ by Lemma~\ref{lem:cones}(e). As in
		Step~3 of the proof of Proposition~\ref{prop:forced}, $f_0$ extends to a continuous map
		$f\colon C\to C$. This map satisfies \eqref{eq:S}, and $f(x)=-\delta\nu(x)\neq 0$.
		
		For the converse, let $f\colon C\to C$ be continuous with \eqref{eq:S} and $f(x)\neq 0$. By
		(c), $f(y)=-t(y)\nu(y)$ with $t(y)=\abs{f(y)}$ for all $y\in W$. The function $t$ is
		continuous and $t(x)>0$. Let $\delta=t(x)/2$ and $W'=\{y\in W:t(y)>\delta\}$. For $y\in W'$ the
		point $-\delta\nu(y)$ lies on the segment from the origin to $f(y)\in C$, hence in $C$.
	\end{proof}
	
	For $x=0$, part (b) is the case of self-maps in Theorem~\ref{thm:C}(i). Part (d) contains the
	case of Proposition~\ref{prop:forced}(c) in which all boundary points near the origin are
	smooth: then $-\delta\nu(0)\in\inte C$ for small $\delta>0$, and $-\delta\nu(y)\in C$ for $y$
	near the origin by the continuity of $\nu$. For polytopes and for planar sets the proposition
	decides every point. We use the following standard facts on a convex polytope $C\subset\R^n$
	with nonempty interior \cite{Sch14}: its boundary is the union of its facets; the relative
	interior of a facet $F$ is relatively open in $\bd C$ and consists of smooth boundary points
	with outward unit normal $\nu_F$; and a boundary point which lies in the relative interior of
	no facet belongs to two facets, whose outward unit normals are linearly independent, so that
	it is a singular boundary point.
	
	\begin{corollary}[Polytopes]\label{cor:polytope}
		Let $C\subset\R^n$ be a convex polytope with nonempty interior and $0\in\bd C$. Then
		\[
		\mathcal Z(C)=\bigl(\bd C\cap(-\NC(0))\bigr)\setminus\bigcup_{F}\operatorname{relint}F ,
		\]
		where the union is taken over the facets $F$ of $C$ which contain the origin and for which
		$-s\nu_F\in C$ for some $s>0$.
	\end{corollary}
	
	\begin{proof}
		By Proposition~\ref{prop:forced}(a), $\mathcal Z(C)\subset\bd C\cap(-\NC(0))$. Let $F$ be a
		facet through the origin with $-s_0\nu_F\in C$, $s_0>0$. Then
		Proposition~\ref{prop:forced2}(d) applies to every point of $W=\operatorname{relint}F$ with
		$\delta=s_0$, so no point of $\operatorname{relint}F$ is a forced zero. Conversely, let
		$x\in\bd C\cap(-\NC(0))$ lie outside these sets. If $x$ is a singular boundary point, it is a
		forced zero by Proposition~\ref{prop:forced2}(b). Otherwise $x$ lies in the relative interior
		of a facet $F$ and $\nu(x)=\nu_F$. If $x$ were not a forced zero,
		Proposition~\ref{prop:forced2}(c) would give $\ip{x}{\nu_F}=0$ and $-s\nu_F\in C$ for some
		$s>0$. Since $C$ lies in the half-space $\{w:\ip{w}{\nu_F}\le\ip{x}{\nu_F}\}$ and $0\in C$,
		the equality $\ip{x}{\nu_F}=0$ means that the origin lies in the supporting hyperplane of $F$,
		that is, $0\in F$. Hence $F$ would be one of the facets of the union, contrary to the choice
		of $x$.
	\end{proof}
	
	For the cube $[0,1]^n$ we have $-\NC(0)=[0,\infty)^n$, the facets through the origin are the
	sets $F_i$ with $\nu_{F_i}=-e_i$, and $e_i\in C$: the corollary gives the formula of
	Example~\ref{ex:forced}(2).
	
	\begin{corollary}[Planar sets]\label{cor:planar}
		Let $C\subset\R^2$ be a convex body for which the origin is a singular boundary point, and let
		$\alpha\in(0,\pi)$ be the opening angle of the cone $\TC(0)$.
		\begin{enumerate}[label=\textup{(\roman*)}]
			\item If $\alpha<\pi/2$, then $\mathcal Z(C)=\bd C$.
			\item If $\alpha>\pi/2$, then $\mathcal Z(C)=\bd C\cap(-\NC(0))=Z_C\cup\{0\}$.
			\item Let $\alpha=\pi/2$, and choose coordinates in which $\TC(0)$ is the closed first quadrant.
			Then $C$ meets the two coordinate axes in segments $\{se_1:0\le s\le a\}$ and
			$\{se_2:0\le s\le b\}$ with $a,b\ge 0$. If $a>0$ and $b>0$, then
			\[
			\mathcal Z(C)=\bd C\setminus\bigl(\{se_1:0<s<a\}\cup\{se_2:0<s<b\}\bigr);
			\]
			if $a=0$ or $b=0$, then $\mathcal Z(C)=\bd C$.
		\end{enumerate}
		Together with Proposition~\ref{prop:forced}(c) this determines $\mathcal Z(C)$ for every planar
		convex body with the origin on its boundary.
	\end{corollary}
	
	\begin{proof}
		Choose coordinates such that $T=\TC(0)=\{\rho(\cos\phi,\sin\phi):\rho\ge 0,\
		0\le\phi\le\alpha\}$. Since $-\NC(0)=\{x:\ip{x}{w}\ge 0 \text{ for all } w\in T\}$, we have
		\[
		-\NC(0)=\{\rho(\cos\phi,\sin\phi):\rho\ge 0,\ \alpha-\tfrac{\pi}{2}\le\phi\le\tfrac{\pi}{2}\}.
		\]
		The origin is a forced zero in all cases, by Proposition~\ref{prop:forced2}(b).
		
		(i) Any two nonzero vectors of $T$ enclose an angle less than $\pi/2$, so $\ip{x}{z}>0$ for
		all $x,z\in C\setminus\{0\}$, and every point of $\bd C\setminus\{0\}$ is a forced zero by
		Proposition~\ref{prop:forced}(b).
		
		(ii) Now $\alpha-\pi/2>0$ and $\pi/2<\alpha$, so $-\NC(0)\setminus\{0\}\subset\inte T$. Hence
		$\bd C\cap(-\NC(0))=Z_C\cup\{0\}$, and the assertion follows from
		Proposition~\ref{prop:forced}(a).
		
		(iii) Here $-\NC(0)=T$ is the closed first quadrant, and $Z_C$ is the set of the points of
		$\bd C$ with two positive coordinates. The set $C\cap\R e_1$ is a compact segment which
		contains the origin and lies in $T$, so it is $\{se_1:0\le s\le a\}$ with $a\ge 0$; it is
		contained in $\bd C$ because $C\subset T$. The same holds for the second axis. Fix
		$q\in\inte C$; then $q_1>0$ and $q_2>0$.
		
		\emph{The end points.} Let $a>0$. The points $w_k=(a+1/k)e_1$ do not belong to $C$. Let $y_k$ be
		the last point of $C$ on the segment from $q$ to $w_k$. Then $y_k\in\bd C$, and
		$y_k=(1-\lambda_k)q+\lambda_kw_k$ with $0<\lambda_k<1$, so both coordinates of $y_k$ are
		positive and $y_k\in Z_C$. Every limit point of $(y_k)$ is a boundary point of $C$ on the
		segment from $q$ to $ae_1$, hence equal to $ae_1$, because the other points of this segment are
		interior points (Lemma~\ref{lem:body}(a), applied to $C-ae_1$). Thus $ae_1$ is a limit of
		forced zeros and therefore a forced zero. In the same way $be_2\in\mathcal Z(C)$ if $b>0$.
		
		\emph{The open segments.} Let $a>0$ and $x=se_1$ with $0<s<a$. If $b=0$, then every
		$z\in C\setminus\{0\}$ has $z_1>0$, so $\ip{x}{z}=sz_1>0$, and $x$ is a forced zero by
		Proposition~\ref{prop:forced}(b). Let $b>0$ and $W=\{se_1:0<s<a\}$. For $y\in W$ and
		$v\in\NC(y)$, the inequalities $\ip{v}{w-y}\le 0$ for $w=y\pm\eta e_1$ and for $w=q$ give
		$v_1=0$ and $v_2\le 0$; so $y$ is a smooth boundary point with $\nu(y)=-e_2$. The set $W$ is
		relatively open in $\bd C$: every point $y+h$ with $h_2>0$ and $\abs{h}$ small can be written as
		$(1-\lambda)p+\lambda q$ with $\lambda=h_2/q_2\in(0,1)$ and $p\in W$, so it is an interior point
		of $C$ by Lemma~\ref{lem:body}(a). Since $-b\,\nu(y)=be_2\in C$,
		Proposition~\ref{prop:forced2}(d) shows that no point of $W$ is a forced zero. The second axis
		is treated in the same way.
	\end{proof}
	
	\begin{example}[A truncated cone]\label{ex:lorentz}
		Let $C=\{x\in\R^3:(x_1^2+x_2^2)^{1/2}\le x_3\le 1\}$. Then $\TC(0)$ is the cone
		$L=\{x:x_3\ge(x_1^2+x_2^2)^{1/2}\}$, which satisfies $\ip{x}{w}\ge 0$ for all $x,w\in L$ and
		$L^\circ=-L$; hence $-\NC(0)=L$ and $\bd C\cap(-\NC(0))=\bd C$. The points of the top disc with
		$x_1^2+x_2^2<1$ belong to $Z_C$. The origin and the points of the rim $x_3=1$,
		$x_1^2+x_2^2=1$ are singular boundary points, hence forced zeros by
		Proposition~\ref{prop:forced2}(b). The lateral points $y=\rho(\cos\phi,\sin\phi,1)$,
		$0<\rho<1$, form a relatively open subset of $\bd C$, they are smooth with
		$\nu(y)=2^{-1/2}(\cos\phi,\sin\phi,-1)$, and $-\nu(y)=2^{-1/2}(-\cos\phi,-\sin\phi,1)\in C$. By
		Proposition~\ref{prop:forced2}(d) none of them is a forced zero. Thus
		\[
		\mathcal Z(C)=\{0\}\cup\{x\in C:x_3=1\},
		\]
		the analogue of Corollary~\ref{cor:planar}(iii). For the cones with a smaller or a larger
		opening angle one finds $\mathcal Z(C)=\bd C$ and $\mathcal Z(C)=\bd C\cap(-\NC(0))$,
		respectively, as in parts (i) and (ii) of that corollary.
	\end{example}
	
	\begin{resq}\label{q:forced}
		Let $C\subset\R^n$, $n\ge 3$, be a convex body which is not a polytope and for which the origin
		is a singular boundary point. Determine the set $\mathcal Z(C)$ of forced zeros.
	\end{resq}
	
	For polytopes and for planar sets the answer is given by Corollaries~\ref{cor:polytope}
	and~\ref{cor:planar}. In the remaining cases, by Propositions~\ref{prop:forced}
	and~\ref{prop:forced2} and since $\mathcal Z(C)$ is closed, the problem is to find a criterion
	for those smooth boundary points $x\in\bd C\cap\bd\TC(0)\cap(-\NC(0))$ with $\ip{x}{\nu(x)}=0$
	and $-s\nu(x)\in C$ for some $s>0$ to which neither assertion of
	Proposition~\ref{prop:forced2}(d) applies. These are the points $x$ for which every
	neighbourhood of $x$ in $\bd C$ contains singular boundary points of $C$ or points outside
	$-\NC(0)$, and for which no neighbourhood $W$ and number $\delta>0$ with the properties
	required in the first assertion exist. For such points the condition of
	Proposition~\ref{prop:forced2}(c) is necessary for $x$ not to be a forced zero, but it is not
	sufficient: in Corollary~\ref{cor:planar}(iii) the end point $ae_1$ is a forced zero, and it
	satisfies that condition whenever it is a smooth boundary point, for instance when $C$ is the
	convex hull of the square $[0,1]^2$ and of the disc with centre $(1,\frac12)$ and radius
	$\frac12$.
	
	The sufficient condition in the first assertion of Proposition~\ref{prop:forced2}(d) is not
	necessary either. Let $\gamma$ be the function on $[-1,1]$ which is equal to $t^2$ at the
	points $t=0$ and $t=\pm 1/k$, $k=1,2,\dots$, and linear between neighbouring points. It is
	convex and even, and $t^2\le\gamma(t)\le 4t^2$. Let
	\[
	C=\{x\in\R^3:\abs{x_1}\le 1,\ 0\le x_2\le 1,\ \gamma(x_1)\le x_3\le 1\} .
	\]
	This is a convex body which is not a polytope, the origin is a singular boundary point with
	$\TC(0)=\{u:u_2\ge 0,\ u_3\ge 0\}$, and $-\NC(0)=\{x:x_1=0,\ x_2\ge 0,\ x_3\ge 0\}$. Let
	$x=(0,\tau,0)$ with $0<\tau<1$. Since $\gamma$ is differentiable at $0$ with derivative $0$,
	this is a smooth boundary point with $\nu(x)=-e_3$; it lies in $-\NC(0)$, and
	$\ip{x}{\nu(x)}=0$ and $e_3\in C$. Every neighbourhood of $x$ contains singular boundary
	points, namely points $(\pm 1/k,x_2,1/k^2)$, so that neither assertion of part (d) applies.
	Nevertheless $x$ is not a forced zero. Put
	\[
	h(y)=\tfrac{1}{64}\bigl(-\gamma(y_1)/y_1,\,0,\,1\bigr)\quad\text{for } y\in C,\ y_1\neq 0,
	\qquad h(y)=\tfrac{1}{64}\,e_3\quad\text{for } y\in C,\ y_1=0 .
	\]
	The map $h$ is continuous, since $\abs{\gamma(t)/t}\le 4\abs{t}$. It maps $C$ into $C$, since
	$\abs{h_1(y)}\le\frac{1}{16}$ and $\gamma(h_1(y))\le 4h_1(y)^2\le\frac{1}{64}$. Moreover,
	$\ip{y}{h(y)}=\frac{1}{64}\bigl(y_3-\gamma(y_1)\bigr)$, which vanishes on the part
	$\{y_3=\gamma(y_1)\}$ of $\bd C$. Let $\chi\colon C\to[0,1]$ be a continuous function with
	$\chi(x)=1$ whose support lies in a ball around $x$ which meets $\bd C$ only in that part.
	Then $f=\chi h$ is a continuous map of $C$ into itself with $\ip{y}{f(y)}=0$ for all $y\in\bd
	C$, and $f(x)\neq 0$. Therefore a criterion has to take into account selections which are not
	multiples of the inner normal. By Step~3 of the proof of Proposition~\ref{prop:forced}, the
	question amounts to deciding at which points $x\in\bd C$ every continuous selection of the
	set-valued map $y\mapsto\{z\in C:\ip{y}{z}\le 0\}$ on $\bd C$ must vanish. This map has
	compact convex values and is upper semicontinuous, but it is not lower semicontinuous, and
	this is the source of the difficulty. The derived mappings of Brown \cite{Bro89}, which were
	introduced to decide whether a set-valued map without lower semicontinuity has a continuous
	selection, are a natural tool for this problem, but we do not pursue this here.
	
	For maps without zeros on the boundary the degree counts zeros, and
	Proposition~\ref{prop:degree-general} gives the following.
	
	\begin{remark}[Parity]\label{rem:parity}
		Let $\Omega$, $f$ and $T$ be as in Proposition~\ref{prop:degree-general}, and suppose in
		addition that $f\in\cA(\Omega)$ and that $0$ is a regular value of $f|_\Omega$. By the regular
		value formula (Theorem~\ref{thm:degcont}(vi)) the number of zeros of $f$ is finite and has the
		parity of $\deg(f,\Omega,0)$. Hence the number of zeros is odd if $f(0)\in T$ and even if
		$f(0)\in T^\circ$.
	\end{remark}
	
	For holomorphic maps the degree counts zeros exactly. We identify $\mathbb{C}^n$ with
	$\R^{2n}$; the Euclidean inner product of $\R^{2n}$ is then
	$\ip{z}{w}=\operatorname{Re}\sum_{j}z_j\cl{w_j}$. The proof of the next proposition uses three
	standard facts which are not proved in this paper:
	\begin{enumerate}[label=\textup{(H\arabic*)}]
		\item A compact analytic subset of an open subset of $\mathbb{C}^n$ is finite
		\cite[Section~14.3]{Rud80}, \cite{Chi89};
		\item If $z_0$ is an isolated zero of a holomorphic map $f$ from an open subset of $\mathbb{C}^n$ to
		$\mathbb{C}^n$, then $\deg(f,B(z_0,r),0)\ge 1$ for all small $r>0$, with equality if and only
		if the complex Jacobian matrix $f'(z_0)$ is invertible \cite[Appendix~B]{Mil68};
		\item The additivity of the degree: if $\Omega\subset\R^m$ is a bounded open set,
		$\phi\in C(\cl\Omega;\R^m)$, and $\Omega_1,\dots,\Omega_k$ are pairwise disjoint open subsets
		of $\Omega$ such that $\phi$ has no zero in $\cl\Omega\setminus(\Omega_1\cup\dots\cup\Omega_k)$,
		then $\deg(\phi,\Omega,0)=\sum_j\deg(\phi,\Omega_j,0)$ \cite{Dei85,Llo78,OR09}.
	\end{enumerate}
	
	\begin{proposition}[Holomorphic maps]\label{prop:holomorphic}
		Let $\Omega\subset\mathbb{C}^n$ be a bounded open set with $0\in\bd\Omega$, and let
		$f\colon\cl\Omega\to\mathbb{C}^n$ be continuous, holomorphic in $\Omega$, without zeros on
		$\bd\Omega$, and such that
		\[
		\operatorname{Re}\sum_{j=1}^n\cl{z_j}\,f_j(z)\le 0\qquad\text{for all } z\in\bd\Omega .
		\]
		Let $T=T_{\cl\Omega}(0)$. Then $f(0)\in T\cup T^\circ$. If $f(0)\in T$, then $f$ has exactly one
		zero in $\Omega$, and this zero is simple. If $f(0)\in T^\circ$, then $f$ has no zero in
		$\Omega$.
	\end{proposition}
	
	\begin{proof}
		By Proposition~\ref{prop:degree-general}, applied in $\R^{2n}$, we have $f(0)\in T\cup
		T^\circ$, and $\deg(f,\Omega,0)$ is $(-1)^{2n}=1$ if $f(0)\in T$ and $0$ if $f(0)\in T^\circ$.
		The zero set of $f$ in $\Omega$ is an analytic subset of $\Omega$, and it is compact because
		$f$ has no zero on $\bd\Omega$; by (H1) it is finite. By (H3), applied to small pairwise
		disjoint balls around the zeros, and by (H2), $\deg(f,\Omega,0)$ is a sum of positive
		integers, one for each zero, and the integer attached to a zero is $1$ exactly when the zero
		is simple. The assertions follow.
	\end{proof}
	
	For instance, let $\Omega\subset\mathbb{C}$ be the disc with centre $1$ and radius $1$ and
	$f(z)=c-z$ with $c$ real, $c<2$, $c\neq 0$. On $\bd\Omega$ we have
	$\abs{z}^2=2\operatorname{Re}z$ and $\operatorname{Re}(\cl z f(z))=(c-2)\operatorname{Re}z\le
	0$. Here $T$ is the half-plane $\{\operatorname{Re}u\ge 0\}$ and $T^\circ=\{u\in\R:u\le 0\}$.
	If $0<c<2$, then $f(0)\in T$ and $f$ has the single zero $c\in\Omega$; if $c<0$, then $f(0)\in
	T^\circ$ and $f$ has no zero in $\Omega$. When the origin is an interior point, a uniqueness
	theorem of this type for holomorphic maps under a strict sign condition on the boundary is due
	to Shih \cite{Shi80}; see also \cite{Maw17}. We have not found
	Proposition~\ref{prop:holomorphic} in the literature.
	
	\begin{remark}[An index for zeros on the boundary]\label{rem:bindex}
		Corollary~\ref{cor:degree-convex} excludes zeros on the boundary. A perturbation removes this
		restriction. Let $C$ be a convex body with $0\in\bd C$, and let $f\colon C\to\R^n$ be continuous,
		satisfy \eqref{eq:S}, have only finitely many zeros, and $f(0)\neq 0$. For $\eps>0$ let
		$f_\eps(x)=f(x)-\eps x$. As observed after Corollary~\ref{cor:degree-convex}, $f_\eps$ has no
		zero on $\bd C$ and satisfies \eqref{eq:S}, so that
		\[
		\deg(f_\eps,\inte C,0)=\begin{cases}(-1)^n&\text{if } f(0)\notin\NC(0),\\[2pt] 0&\text{if }
		f(0)\in\NC(0) .\end{cases}
		\]
		Let $b$ be a zero of $f$, in the interior or on the boundary, let $r>0$ be smaller than half
		the distance from $b$ to the nearest other zero of $f$, so that the balls $B(b,r)$ around
		different zeros are pairwise disjoint and $\cl B(b,r)$ contains no other zero of $f$, and put
		$\Omega_{b,r}=\inte C\cap B(b,r)$. The boundary of $\Omega_{b,r}$ is contained in the union of
		$\bd C$ and of $C\cap\bd B(b,r)$. The map $f_\eps$ has no zero on the first set, and none on
		the second when $\eps$ is small, because $\abs{f}$ has a positive minimum there. Hence the
		integer
		\[
		i(f,b)=\deg(f_\eps,\Omega_{b,r},0)\qquad(\eps>0 \text{ small})
		\]
		is defined. It does not depend on $\eps$, by homotopy invariance, and it does not depend on $r$,
		by (H3), because for $r'<r$ the map $f$, and hence $f_\eps$ for small $\eps$, has no zero in
		$C\cap(\cl B(b,r)\setminus B(b,r'))$. For the same reason all zeros of $f_\eps$ lie in the union
		of the sets $\Omega_{b,r}$ when $\eps$ is small, and (H3) gives
		\[
		\sum_{b\,:\,f(b)=0}i(f,b)=\begin{cases}(-1)^n&\text{if } f(0)\notin\NC(0),\\[2pt] 0&\text{if }
		f(0)\in\NC(0) .\end{cases}
		\]
		For a zero $b\in\inte C$ the number $i(f,b)$ is the usual index $\deg(f,B(b,r),0)$. For a zero
		on the boundary it counts, with multiplicities, the zeros of $f-\eps\,\id$ which emerge from $b$
		into the interior. The same number is obtained if $\eps x$ is replaced by $\eps g(x)$, for any
		continuous $g$ with $g(0)=0$ and $\ip{x}{g(x)}>0$ on $\bd C\setminus\{0\}$: the homotopy
		$f-\eps((1-t)\,\id+t\,g)$ has no zero on $\bd\Omega_{b,r}$ when $\eps$ is small. In
		Example~\ref{ex:disc} we have $f_\eps(x)=a-(\frac12+\eps)x$, with the single zero
		$2a/(1+2\eps)\in\inte C$ and Jacobian determinant $(\frac12+\eps)^2>0$; thus $i(f,2a)=1$, in
		accordance with $f(0)=a\notin\NC(0)$.
	\end{remark}
	
	Thus Corollary~\ref{cor:degree-convex} extends, in the form of an index formula, to maps with
	$f(0)\neq 0$ which have finitely many zeros, some of which may lie on the boundary. For a
	nondegenerate zero on the boundary the index can be computed explicitly.
	
	\begin{proposition}[The index of a nondegenerate boundary zero]\label{prop:bindex}
		In the situation of Remark~\ref{rem:bindex}, let $b\in\bd C$ be a zero of $f$, and suppose that
		$f$ is the restriction to $C$ of a continuously differentiable map defined in a neighbourhood
		of $b$, with $A=f'(b)$ invertible.
		\begin{enumerate}[label=\textup{(\alph*)}]
			\item If $A^{-1}b\in\inte\TC(b)$, then $i(f,b)=\sgn\det A$. If $A^{-1}b\notin\TC(b)$, then
			$i(f,b)=0$.
			\item Let $b$ be a smooth boundary point of $C$ with outward unit normal $\nu$. Then
			$A^{\mathsf T}b=\lambda\nu$ with $\lambda=\ip{b}{A\nu}\neq 0$, the number $\lambda$ is the
			derivative of the function $x\mapsto\ip{x}{f(x)}$ at $b$ in the direction $\nu$, and
			\[
			i(f,b)=\begin{cases}\sgn\det A&\text{if } \lambda<0,\\[2pt] 0&\text{if } \lambda>0 .\end{cases}
			\]
			\item Let $b$ be a singular boundary point of $C$. Then $A^{\mathsf T}b\in\NC(b)$,
			$A^{-1}b\notin\TC(b)$, and $i(f,b)=0$.
		\end{enumerate}
		In particular, the case $A^{-1}b\in\bd\TC(b)$, which part \textup{(a)} leaves aside, does not
		occur.
	\end{proposition}
	
	\begin{proof}
		Note that $b\neq 0$, because $f(0)\neq 0$. We denote the extension of $f$ again by $f$.
		
		(a) By the implicit function theorem, applied to $(x,\eps)\mapsto f(x)-\eps x$ at the point
		$(b,0)$, there are $r>0$ and $\eps_0>0$ such that for $\abs{\eps}<\eps_0$ the map
		$f_\eps=f-\eps\,\id$ has exactly one zero $x_\eps$ in $B(b,r)$; moreover
		\[
		x_\eps=b+\eps A^{-1}b+o(\eps)\qquad(\eps\to 0),
		\]
		and $\det f_\eps'(x_\eps)$ has the sign of $\det A$. We may take $r$ as small as in
		Remark~\ref{rem:bindex}. For small $\eps>0$ the point $x_\eps$ does not lie on $\bd C$, where
		$f_\eps$ has no zero. If $x_\eps\in\inte C$, then $x_\eps$ is the only zero of $f_\eps$ in
		$\Omega_{b,r}$, it is a regular zero, and $i(f,b)=\sgn\det A$ by the regular value formula
		(Theorem~\ref{thm:degcont}(vi)). If $x_\eps\notin C$, then $f_\eps$ has no zero in
		$\Omega_{b,r}$ and $i(f,b)=0$.
		
		Let $A^{-1}b\in\inte\TC(b)$. By Lemma~\ref{lem:body}(b), applied to $C-b$, we have
		$A^{-1}b=t(q-b)$ with $t>0$ and $q\in\inte C$. Then $x_\eps=(1-\eps t)\,b+\eps t\,(q+o(1))$,
		and for small $\eps>0$ this is a point of the segment from $b$ to an interior point of $C$,
		different from $b$; by Lemma~\ref{lem:body}(a) it is an interior point of $C$. Let
		$A^{-1}b\notin\TC(b)$. If we had $x_{\eps_k}\in C$ for a sequence $\eps_k\downarrow 0$, then
		$(x_{\eps_k}-b)/\eps_k\in\TC(b)$, and the limit $A^{-1}b$ would belong to the closed cone
		$\TC(b)$.
		
		(b) Let $h(x)=\ip{x}{f(x)}$. Then $h$ is continuously differentiable near $b$ with $\nabla
		h(b)=f(b)+A^{\mathsf T}b=A^{\mathsf T}b$, and $h\le 0=h(b)$ on $\bd C$ by \eqref{eq:S}. Let
		$u$ be a unit vector orthogonal to $\nu$, that is, $u\in\bd\TC(b)$. By
		Lemma~\ref{lem:directions}, applied to $C-b$, there are $y_k\in\bd C\setminus\{b\}$ with
		$y_k\to b$ and $(y_k-b)/\abs{y_k-b}\to u$. From $0\ge h(y_k)=\ip{\nabla
		h(b)}{y_k-b}+o(\abs{y_k-b})$ we get $\ip{A^{\mathsf T}b}{u}\le 0$, and the same for $-u$.
		Hence $A^{\mathsf T}b=\lambda\nu$ with $\lambda=\ip{A^{\mathsf
		T}b}{\nu}=\ip{b}{A\nu}=\ip{\nabla h(b)}{\nu}$, and $\lambda\neq 0$ because $A$ is invertible
		and $b\neq 0$. Since $(A^{\mathsf T})^{-1}\nu=b/\lambda$, we obtain
		\[
		\ip{\nu}{A^{-1}b}=\ip{(A^{\mathsf T})^{-1}\nu}{b}=\frac{\abs{b}^2}{\lambda} .
		\]
		Now $\TC(b)=\{u:\ip{u}{\nu}\le 0\}$. If $\lambda<0$, then $A^{-1}b\in\inte\TC(b)$, and if
		$\lambda>0$, then $A^{-1}b\notin\TC(b)$; the assertion follows from (a).
		
		(c) The argument at the beginning of the proof of (b) applies to every unit vector
		$u\in\bd\TC(b)$ and gives $\ip{A^{\mathsf T}b}{u}\le 0$; hence this inequality holds for all
		$u\in\bd\TC(b)$. The cone $\TC(b)$ is closed and convex, it has nonempty interior, and its
		polar $\NC(b)$ contains two linearly independent vectors, because $b$ is a singular boundary
		point. By Lemma~\ref{lem:segments}, every point of $\inte\TC(b)$ is a convex combination of
		two points of $\bd\TC(b)$. Therefore $\ip{A^{\mathsf T}b}{u}\le 0$ for all $u\in\TC(b)$, that
		is, $A^{\mathsf T}b\in\NC(b)$. Since $\ip{A^{\mathsf T}b}{A^{-1}b}=\abs{b}^2>0$, the vector
		$A^{-1}b$ does not belong to $\TC(b)$, and $i(f,b)=0$ by (a).
	\end{proof}
	
	Parts (b) and (c) cover all boundary points. Hence the index of a nondegenerate zero on the
	boundary is $\sgn\det f'(b)$ or $0$, and it is $0$ at every singular boundary point: a
	nondegenerate zero at a corner of $C$ does not contribute to the sum formula of
	Remark~\ref{rem:bindex}.
	
	In Example~\ref{ex:disc} we have $b=2a$, $\nu=a$, $A=-\frac12\,\id$ and $\lambda=-1$, so
	$i(f,2a)=\sgn\det A=1$, as found in Remark~\ref{rem:bindex}. The number $\lambda$ involves the
	derivative of $f$ in the normal direction, and this cannot be avoided.
	
	\begin{remark}[The index is not determined by the boundary values]\label{rem:bindex-values}
		Let $C=\cl B(a,1)\subset\R^2$ with $a=(1,0)$ and $f(x)=a-\frac12x$ as in
		Example~\ref{ex:disc}, let $c<-\frac14$, and let
		\[
		g(x)=f(x)+c\,\bigl(1-\abs{x-a}^2\bigr)\,a .
		\]
		Then $g=f$ on $\bd C$, so $g$ satisfies \eqref{eq:S}, and $g(0)=f(0)=a\notin\NC(0)$. A zero of
		$g$ has the form $x=2\mu a$ with $\mu=1+4c\mu(1-\mu)$, that is, $(\mu-1)(1+4c\mu)=0$. Thus $g$
		has the two zeros $b=2a\in\bd C$ and $x^\circ=-\frac{1}{2c}\,a\in\inte C$. At $b$ we find
		$g'(b)=-\frac12\,\id-2c\,a\,a^{\mathsf T}$, which is the diagonal matrix with entries
		$-\frac12-2c>0$ and $-\frac12$, and $\lambda=\ip{b}{g'(b)a}=-1-4c>0$. By
		Proposition~\ref{prop:bindex}(b), $i(g,b)=0$, whereas $i(f,b)=1$. \textup{(}The index of $g$
		at $x^\circ$ is $1$, since $g'(x^\circ)$ is the diagonal matrix with entries $\frac12+2c<0$
		and $-\frac12$; this agrees with the sum formula of Remark~\ref{rem:bindex}.\textup{)} Thus
		the index of a zero on the boundary is not determined by the restriction of $f$ to $\bd C$.
	\end{remark}
	
	\begin{resq}\label{q:index}
		In the situation of Remark~\ref{rem:bindex}, compute the index $i(f,b)$ of a zero $b\in\bd C$
		in the cases which Proposition~\ref{prop:bindex} does not cover.
		\begin{enumerate}[label=\textup{(\alph*)}]
			\item Suppose that the zero is degenerate, or that $f$ is only continuous. Is there, for
			smooth $\bd C$, a formula in terms of the index at $b$ of the tangential part of $f|_{\bd C}$
			and of the behaviour of $x\mapsto\ip{x}{f(x)}$ in the normal direction?
			\item Is there an index formula when $f(0)=0$? This case is excluded in
			Remark~\ref{rem:bindex}, because then every $f_\eps$ vanishes at the origin.
		\end{enumerate}
	\end{resq}
	
	For vector fields on compact manifolds with boundary, formulas of the type asked for in (a) are
	classical: Morse \cite{Mor29} and Pugh \cite{Pug68} express the Euler characteristic through
	the indices of the field and of its tangential part on the part of the boundary where the field
	points in a prescribed direction. An index theorem for arbitrary vector fields with isolated
	zeros on a compact oriented manifold with boundary is proved in \cite{Jub09}, and in
	\cite{KY08} local indices at isolated zeros on the boundary itself are defined and related to
	the Euler characteristic. We expect that these formulas can be adapted to the present
	situation, at least for smooth convex bodies and generic maps. By
	Remark~\ref{rem:bindex-values}, the restriction of $f$ to $\bd C$ alone does not determine the
	index.
	
	\subsection{Other boundary conditions}\label{subsec:otherbc}
	
	In the classical case the sign condition is one of a family of boundary conditions, the weakest
	of which is that of Poincar\'e--Bohl and Leray--Schauder (Remark~\ref{rem:classical}(2)). It is
	natural to ask what remains of each of them when the origin is a boundary point. For the
	Poincar\'e--Bohl condition the answer is as follows; the exceptional set becomes larger.
	
	\begin{proposition}[Poincar\'e--Bohl condition]\label{prop:PB}
		Let $C\subset\R^n$ be a convex body with $0\in C$, and let $f\colon C\to\R^n$ be continuous with
		\[
		f(x)\neq\mu x\qquad\text{for all } x\in\bd C\setminus\{0\} \text{ and all } \mu>0 .
		\]
		Then $f$ has a zero in $C$, or $f(0)\notin\inte\TC(0)$. The alternative is sharp: for every
		nonzero $v\notin\inte\TC(0)$ there is a continuous map $f\colon C\to\R^n$ without zeros which
		satisfies the condition and $f(0)=v$.
	\end{proposition}
	
	\begin{proof}
		Suppose that $f$ has no zero in $C$ and that $v=f(0)\in\inte\TC(0)$. By Lemma~\ref{lem:body}(b),
		$v=t_0q_0$ with $t_0>0$ and $q_0\in\inte C$; fix $\rho>0$ with $B(q_0,\rho)\subset C$. For
		$z\in B(v,t_0\rho)$ we have $z/t_0\in B(q_0,\rho)\subset\inte C$, and therefore, by
		Lemma~\ref{lem:body}(a),
		\begin{equation}\label{eq:conenbhd}
			sz\in\inte C\qquad\text{for all } z\in B(v,t_0\rho) \text{ and } 0<s\le 1/t_0 .
		\end{equation}
		Let $\eps_k\to 0$ with $0<\eps_k\le 1/t_0$ and $p_k=\eps_kv\in\inte C$. Since $f$ has no zero in
		$\Omega=\inte C$, Lemma~\ref{lem:Hp}(a) shows that $H_{p_k}$ has a zero on $[0,1]\times\bd C$:
		there are $t_k\in[0,1]$ and $x_k\in\bd C$ with $t_kf(x_k)=(1-t_k)(x_k-p_k)$. Here $t_k\neq 0$,
		since $p_k\notin\bd C$, and $t_k\neq 1$. With $\lambda_k=(1-t_k)/t_k>0$ we have
		\[
		f(x_k)=\lambda_k(x_k-p_k) .
		\]
		Passing to a subsequence, $x_k\to\bar x\in\bd C$.
		
		If $\bar x\neq 0$, then $\lambda_k=\abs{f(x_k)}/\abs{x_k-p_k}\to\bar\lambda=\abs{f(\bar
		x)}/\abs{\bar x}>0$, and $f(\bar x)=\bar\lambda\bar x$, which contradicts the hypothesis.
		
		If $\bar x=0$, write $f(x_k)=v+r_k$ with $r_k\to 0$. Since $x_k-p_k\to 0$ and
		$\abs{f(x_k)}\to\abs{v}>0$, we have $1/\lambda_k\to 0$. Now
		\[
		x_k=\eps_kv+\frac{1}{\lambda_k}(v+r_k)=a_k\bigl(v+\theta_kr_k\bigr),\qquad
		a_k=\eps_k+\frac1{\lambda_k}\to 0,\quad\theta_k=\frac{1}{\lambda_ka_k}\in(0,1) .
		\]
		For $k$ large, $v+\theta_kr_k\in B(v,t_0\rho)$ and $a_k\le 1/t_0$, so $x_k\in\inte C$ by
		\eqref{eq:conenbhd}. This contradicts $x_k\in\bd C$.
		
		\emph{Sharpness.} Let $v\notin\inte\TC(0)$, $v\neq 0$. There is a unit vector $u\in\NC(0)$ with
		$\ip{u}{v}\ge 0$: otherwise, by compactness, $\ip{\nu}{v}\le-c\abs{\nu}$ for some $c>0$ and all
		$\nu\in\NC(0)$, and then $B(v,c)\subset\NC(0)^\circ=\TC(0)$. Let $f(x)=v+\abs{x}u$. If
		$f(x)=\mu x$ with $x\in C$ and $\mu\ge 0$, then $\ip{u}{v}+\abs{x}=\mu\ip{u}{x}\le 0$, which
		forces $x=0$ and then $v=f(0)=0$. Hence $f$ has no zero and satisfies the condition.
	\end{proof}
	
	If $f$ satisfies \eqref{eq:S} and has no zero on $\bd C\setminus\{0\}$, it satisfies the
	condition of Proposition~\ref{prop:PB}, because $f(x)=\mu x$ implies
	$\ip{x}{f(x)}=\mu\abs{x}^2$. The conclusion of Proposition~\ref{prop:PB} is weaker than that of
	Theorem~\ref{thm:B}, since $\NC(0)\setminus\{0\}$ does not meet $\inte\TC(0)$
	(Lemma~\ref{lem:body}(c)); the difference is the price of the weaker boundary condition. Between
	the two conditions there is a one-parameter family, for which the exceptional set can also be
	determined exactly.
	
	\begin{proposition}[Angle condition]\label{prop:angle}
		Let $C\subset\R^n$ be a convex body with $0\in C$, let $\kappa\in[0,1)$, and let
		$f\colon C\to\R^n$ be continuous with
		\[
		\ip{x}{f(x)}\le\kappa\,\abs{x}\,\abs{f(x)}\qquad\text{for all } x\in\bd C .
		\]
		Then $f$ has a zero in $C$, or
		\[
		f(0)\neq 0\quad\text{and}\quad\dist\bigl(f(0),\NC(0)\bigr)\le\kappa\,\abs{f(0)} .
		\]
		The alternative is sharp: every constant map $f\equiv v$ with $v\neq 0$ and
		$\dist(v,\NC(0))\le\kappa\abs{v}$ satisfies the condition on all of $C$.
	\end{proposition}
	
	For $\kappa=0$ this is Theorem~\ref{thm:B} for convex bodies. In geometric terms: if $f(x)$
	makes an angle of at least $\alpha$ with $x$ at every boundary point, where
	$0<\alpha\le\pi/2$, then $f$ has a zero unless $f(0)$ lies within the angle $\pi/2-\alpha$ of
	the normal cone at the origin.
	
	\begin{proof}
		Write $T=\TC(0)$, $N=\NC(0)$. We first record the decomposition of Moreau. Let $v\in\R^n$ and
		let $w$ be the point of $T$ nearest to $v$. By \eqref{eq:proj}, $\ip{v-w}{y-w}\le 0$ for all
		$y\in T$; taking $y=0$ and $y=2w$ gives $\ip{v-w}{w}=0$, and then $\ip{v-w}{y}\le 0$ for all
		$y\in T$. Hence
		\[
		v=w+\nu,\qquad w\in T,\quad\nu\in T^\circ=N,\quad\ip{w}{\nu}=0 .
		\]
		Moreover $\nu$ is the point of $N$ nearest to $v$, since $\ip{v-\nu}{y-\nu}=\ip{w}{y}\le 0$ for
		$y\in N$; hence $\dist(v,N)=\abs{w}$.
		
		Suppose now that $f$ has no zero in $C$ and let $v=f(0)$, $v=w+\nu$ as above. We must show
		that $\abs{w}\le\kappa\abs{v}$; assume $w\neq 0$. The map $f$ satisfies the condition of
		Proposition~\ref{prop:PB}: if $f(x)=\mu x$ with $x\in\bd C\setminus\{0\}$ and $\mu>0$, then
		$\ip{x}{f(x)}=\abs{x}\abs{f(x)}$, and the angle condition gives
		$(1-\kappa)\abs{x}\abs{f(x)}\le 0$, which is impossible. Hence $v\notin\inte T$. It follows that
		$w\in\bd T$: if $w\in\inte T$, then $\nu\neq 0$, and Lemma~\ref{lem:body}(c) would give
		$\ip{\nu}{w}<0$. Let $u=w/\abs{w}$. By Lemma~\ref{lem:directions} (note that $0\in\bd C$, since
		$T\neq\R^n$) there are $x_k\in\bd C\setminus\{0\}$ with $x_k\to 0$ and $x_k/\abs{x_k}\to u$. The
		angle condition at $x_k$, divided by $\abs{x_k}$, gives in the limit
		$\ip{u}{v}\le\kappa\abs{v}$. Since $\ip{u}{v}=\ip{w}{w+\nu}/\abs{w}=\abs{w}$, this is the
		assertion.
		
		\emph{Sharpness.} Let $v=w+\nu\neq 0$ with $\abs{w}=\dist(v,N)\le\kappa\abs{v}$. For $x\in C$ we
		have $\ip{x}{\nu}\le 0$, hence $\ip{x}{v}\le\ip{x}{w}\le\abs{x}\abs{w}\le\kappa\abs{x}\abs{v}$.
	\end{proof}
	
	A second way to generalise the sign condition is to replace the radial field $x$ by another
	field, as in the method of guiding functions of Krasnosel'ski\u{\i} \cite{KZ84}.
	
	\begin{proposition}[Transformed sign conditions]\label{prop:guiding}
		Let $C\subset\R^n$ be a convex compact set with $0\in C$ and let $f\colon C\to\R^n$ be
		continuous.
		\begin{enumerate}[label=\textup{(\alph*)}]
			\item Let $A\colon C\to\R^{n\times n}$ be continuous with $A(x)$ invertible for every $x\in C$,
			and suppose that $\ip{A(x)x}{f(x)}\le 0$ for all $x\in\bd C$. Then $f$ has a zero in $C$, or
			$A(0)^{\mathsf T}f(0)\in\NC(0)\setminus\{0\}$.
			\item Let $V$ be a function of class $C^2$ on an open set containing $C$, with $\nabla V(0)=0$
			and with positive definite Hessian $V''(x)$ at every $x\in C$, and suppose that
			$\ip{\nabla V(x)}{f(x)}\le 0$ for all $x\in\bd C$. Then $f$ has a zero in $C$, or
			$V''(0)f(0)\in\NC(0)\setminus\{0\}$.
		\end{enumerate}
		Both alternatives are sharp.
	\end{proposition}
	
	\begin{proof}
		(a) The map $g(x)=A(x)^{\mathsf T}f(x)$ is continuous and
		$\ip{x}{g(x)}=\ip{A(x)x}{f(x)}\le 0$ on $\bd C$. By Theorem~\ref{thm:B}, $g$ has a zero, which is
		a zero of $f$, or $g(0)\in\NC(0)\setminus\{0\}$. For $v\in\NC(0)\setminus\{0\}$ the map
		$f(x)=(A(x)^{\mathsf T})^{-1}v$ has no zero and satisfies $\ip{A(x)x}{f(x)}=\ip{x}{v}\le 0$ on
		$C$.
		
		(b) For $x\in C$ the segment from $0$ to $x$ lies in $C$, and $\nabla
		V(x)=\int_0^1V''(sx)x\,ds=A(x)x$ with $A(x)=\int_0^1V''(sx)\,ds$. The matrix $A(x)$ is
		symmetric and positive definite, $A$ is continuous, and $A(0)=V''(0)$. Apply (a).
	\end{proof}
	
	For $V(x)=\frac12\ip{Mx}{x}$ with a symmetric positive definite matrix $M$, part (b) is
	Theorem~\ref{thm:B} for the inner product $\ip{M\,\cdot}{\cdot}$.
	
	The matrices $A(x)$ are not needed if the field which replaces $x$ is injective.
	Theorem~\ref{thm:nonconvex} then applies after a change of variables, and convexity plays no
	role. The proof uses Brouwer's theorem on the invariance of domain, which we quote: a continuous
	injective map of an open subset of $\R^n$ into $\R^n$ is open \cite{Dei85,OR09}.
	
	\begin{proposition}[Injective fields]\label{prop:injective}
		Let $C\subset\R^n$ be a compact set with $0\in C$, let $\psi\colon C\to\R^n$ be continuous and
		injective with $\psi(0)=0$, and let $f\colon C\to\R^n$ be continuous with
		\[
		\ip{\psi(x)}{f(x)}\le 0\qquad\text{for all } x\in\bd C .
		\]
		Then $f$ has a zero in $C$, or $f(0)\in\NN_{\psi(C)}(0)\setminus\{0\}$. The alternative is
		sharp: for every $v\in\NN_{\psi(C)}(0)\setminus\{0\}$ there is a continuous map
		$f\colon C\to\R^n$ without zeros such that $f(0)=v$ and $\ip{\psi(x)}{f(x)}\le 0$ for all
		$x\in C$.
	\end{proposition}
	
	\begin{proof}
		The set $C'=\psi(C)$ is compact, $0\in C'$, and $\psi$ is a homeomorphism of $C$ onto $C'$. By
		the invariance of domain, $\psi(\inte C)$ is an open subset of $\R^n$ contained in $C'$, hence
		$\psi(\inte C)\subset\inte C'$ and $\bd C'\subset\psi(\bd C)$. The map $g=f\circ\psi^{-1}$ is
		continuous on $C'$, and for $y=\psi(x)\in\bd C'$ we have $x\in\bd C$ and
		$\ip{y}{g(y)}=\ip{\psi(x)}{f(x)}\le 0$. By Theorem~\ref{thm:nonconvex}, $g$ has a zero, and then
		$f$ has a zero, or $g(0)\in\NN_{C'}(0)\setminus\{0\}$; and $g(0)=f(0)$ because
		$\psi^{-1}(0)=0$. For the sharpness let $g$ be the map which
		Proposition~\ref{prop:sharp-nonconvex} gives for the set $C'$ and the vector $v$, and put
		$f=g\circ\psi$.
	\end{proof}
	
	\begin{corollary}[Strictly convex guiding functions]\label{cor:strictlyconvex}
		Let $C\subset\R^n$ be a compact set with $0\in C$, and let $V$ be a strictly convex function of
		class $C^1$ on an open convex set containing $C$, with $\nabla V(0)=0$. If $f\colon C\to\R^n$ is
		continuous and $\ip{\nabla V(x)}{f(x)}\le 0$ for all $x\in\bd C$, then $f$ has a zero in $C$, or
		$f(0)\in\NN_{\nabla V(C)}(0)\setminus\{0\}$, and this alternative is sharp.
	\end{corollary}
	
	\begin{proof}
		The gradient of a strictly convex differentiable function is injective, because
		$\ip{\nabla V(x)-\nabla V(y)}{x-y}>0$ for $x\neq y$. Apply Proposition~\ref{prop:injective}
		with $\psi=\nabla V$.
	\end{proof}
	
	If $V$ is of class $C^2$ and $V''(0)$ is invertible, then $\nabla V(x)=V''(0)x+o(\abs{x})$, the
	limiting directions of $\nabla V(C)$ at the origin are the normalised vectors $V''(0)u$ with $u$
	a limiting direction of $C$, and the condition $f(0)\in\NN_{\nabla V(C)}(0)$ reads
	$V''(0)f(0)\in\NN_C(0)$, as in Proposition~\ref{prop:guiding}(b). The corollary also covers
	degenerate guiding functions, and there the exceptional set has a different form.
	
	\begin{example}\label{ex:quartic}
		Let $V(x)=x_1^4+x_2^2$ on $\R^2$, which is strictly convex with $\nabla V(x)=(4x_1^3,2x_2)$ and
		$V''(0)=\operatorname{diag}(0,2)$, and let $C$ be the closed disc with centre $(0,1)$ and
		radius $1$. For $x\in C$ we have $x_1^2\le 2x_2-x_2^2\le 2x_2$. Hence for
		$y=\nabla V(x)$, $x\in C\setminus\{0\}$, we have $y_2=2x_2>0$ and
		$\abs{y_1}/y_2=2\abs{x_1}^3/x_2\le 4\abs{x_1}$, so that $(0,1)$ is the only limiting direction of
		$\nabla V(C)$ at the origin, and
		\[
		\NN_{\nabla V(C)}(0)=\{v\in\R^2:v_2\le 0\} .
		\]
		By Corollary~\ref{cor:strictlyconvex}, a continuous $f\colon C\to\R^2$ with $\ip{\nabla
		V(x)}{f(x)}\le 0$ on $\bd C$ has a zero or satisfies $f(0)\neq 0$ and $f_2(0)\le 0$, and every
		such value occurs for a map without zeros. An explicit map without zeros is
		$f(x)=(1,-4\abs{x_1})$: on $C$, $\ip{\nabla V(x)}{f(x)}=4x_1^3-8\abs{x_1}x_2\le
		4\abs{x_1}\,(x_1^2-2x_2)\le 0$. Here $f(0)=(1,0)$ and $V''(0)f(0)=0$, so the alternative of
		Proposition~\ref{prop:guiding}(b) does not hold in its literal form: the exceptional set
		$\{v\neq 0:v_2\le 0\}$ is larger than $\{v:V''(0)v\in\NC(0)\setminus\{0\}\}=\{v:v_2<0\}$.
	\end{example}
	
	If $\psi$ is not injective, the degree of $\psi$ enters.
	
	\begin{proposition}[Fields which are not injective]\label{prop:noninjective}
		Let $C\subset\R^n$ be a compact set with $0\in C$, let $\psi\colon C\to\R^n$ be continuous with
		$\psi^{-1}(0)=\{0\}$, and let $D$ be the set of all points $p\in\R^n$ for which there is a
		connected component $U$ of $\inte C$ with
		\[
		p\notin\psi(\bd U)\qquad\text{and}\qquad\deg(\psi,U,p)\neq 0 ;
		\]
		thus $D=\varnothing$ if $C$ has empty interior. Let $f\colon C\to\R^n$ be continuous and without
		zeros, and suppose that $\ip{\psi(x)}{f(x)}\le 0$ for all $x\in\bd C$. Then
		\[
		\ip{f(0)}{u}\le 0
		\]
		for every unit vector $u$ which is a limit of vectors $p_k/\abs{p_k}$ with
		$p_k\in(\psi(\bd C)\cup D)\setminus\{0\}$ and $p_k\to 0$. In other words, $f$ has a zero in $C$,
		or $f(0)\in\NN_S(0)\setminus\{0\}$, where $S$ is the closure of $\psi(\bd C)\cup D\cup\{0\}$.
	\end{proposition}
	
	\begin{proof}
		A connected component $U$ of $\inte C$ is a bounded open set, and $\bd U\subset\bd C$: a point
		of $\cl U$ which is an interior point of $C$ lies in a component of $\inte C$ which meets $U$,
		hence in $U$. Thus the degrees in the definition of $D$ are defined. Let $u$ and $(p_k)$ be as
		in the statement. Passing to a subsequence we may assume that all $p_k$ belong to $\psi(\bd
		C)$, or that all $p_k$ belong to $D$. In both cases we find points $y_k\in\bd C$ with
		\begin{equation}\label{eq:noninj}
			\abs{\psi(y_k)}\le\abs{p_k}\qquad\text{and}\qquad\ip{f(y_k)}{p_k}\le 0 .
		\end{equation}
		In the first case, take $y_k\in\bd C$ with $\psi(y_k)=p_k$ and use the sign condition. In the
		second case, let $\Omega$ be a connected component of $\inte C$ with $p_k\notin\psi(\bd\Omega)$
		and $\deg(\psi,\Omega,p_k)\neq 0$, and consider the homotopy
		\[
		h(t,x)=(1-t)\bigl(\psi(x)-p_k\bigr)-t\,f(x),\qquad(t,x)\in[0,1]\times\cl\Omega .
		\]
		We have $\deg(h(0,\cdot),\Omega,0)=\deg(\psi,\Omega,p_k)\neq 0$ by
		Theorem~\ref{thm:degcont}(iv), and $\deg(h(1,\cdot),\Omega,0)=0$ by the solution property,
		because $f$ has no zero. By homotopy invariance there are $t\in[0,1]$ and
		$y_k\in\bd\Omega\subset\bd C$ with $h(t,y_k)=0$. Here $t\neq 0$, since
		$p_k\notin\psi(\bd\Omega)$, and $t\neq 1$. Hence $f(y_k)=\mu\,(\psi(y_k)-p_k)$ with
		$\mu=(1-t)/t>0$, and \eqref{eq:noninj} follows exactly as in the proof of
		Lemma~\ref{lem:Hp}(b), with $\psi(y_k)$ in place of $y$: the sign condition gives
		$\abs{\psi(y_k)}^2\le\ip{\psi(y_k)}{p_k}\le\abs{\psi(y_k)}\abs{p_k}$, and then
		$\ip{f(y_k)}{p_k}=\mu\bigl(\ip{\psi(y_k)}{p_k}-\abs{p_k}^2\bigr)\le\mu\abs{p_k}\bigl(\abs{\psi(y_k)}-\abs{p_k}\bigr)\le
		0$.
		
		By \eqref{eq:noninj}, $\psi(y_k)\to 0$. Every limit point $y$ of the sequence $(y_k)$ in the
		compact set $C$ satisfies $\psi(y)=0$, so $y=0$; hence $y_k\to 0$ and $f(y_k)\to f(0)$.
		Dividing the second inequality of \eqref{eq:noninj} by $\abs{p_k}$ and letting $k\to\infty$ we
		obtain $\ip{f(0)}{u}\le 0$.
	\end{proof}
	
	For $\psi=\id$ we have $D=\inte C$ by the normalisation of the degree, $S=C$, and the
	proposition is Theorem~\ref{thm:nonconvex}. For an injective $\psi$ the degree
	$\deg(\psi,U,p)$ is $\pm 1$ for every component $U$ of $\inte C$ and every $p\in\psi(U)$
	\cite{Dei85}, so that $S=\psi(C)$ and the proposition gives the first assertion of
	Proposition~\ref{prop:injective} again.
	
	The degree is taken on each connected component of $\inte C$ separately, because the degrees
	on different components can cancel. Let $C=\{x\in\R^2:\abs{x_2}\le\abs{x_1}\le 1\}$, the union
	of two triangles with the common vertex $0$, and let $\psi(x)=(3x_1^2,2x_2)$, the gradient of
	$x_1^3+x_2^2$. The interior of $C$ has the two components $U_\pm=\{x:0<\pm x_1<1,\
	\abs{x_2}<\abs{x_1}\}$. The map $\psi$ is injective on each of the triangles $\cl{U_\pm}$, its
	Jacobian determinant is $12x_1$, and $\psi(\cl{U_+})=\psi(\cl{U_-})=E$ with
	$E=\{p\in\R^2:\tfrac34p_2^2\le p_1\le 3\}$. Hence $\deg(\psi,U_\pm,p)=\pm 1$ for $p\in\inte
	E$, so that $D=\inte E$, $S=E$ and $\NN_S(0)=\{-se_1:s\ge 0\}$. This is sharp, because the
	constant maps $f\equiv-se_1$, $s>0$, satisfy $\ip{\psi(x)}{f(x)}=-3sx_1^2\le 0$. The degree of
	$\psi$ on the whole of $\inte C$ vanishes wherever it is defined; with it one would only
	obtain that $f(0)$ is orthogonal to the tangent of the curve $\psi(\bd C)$ at the origin, that
	is, $f(0)\in\R e_1$.
	
	For convex bodies, and for finite unions of convex bodies like the one just considered, the
	inclusion of Proposition~\ref{prop:noninjective} is an equality. The proof rests on the theorem
	of Hopf quoted in Remark~\ref{rem:hopf}.
	
	\begin{proposition}[The exact exceptional set]\label{prop:guiding-sharp}
		Let $C\subset\R^n$ be a compact set with $0\in C$ such that $\inte C$ has finitely many
		connected components and the closure of each of them is a convex body; for instance, let $C$
		be a convex body. If $n=1$, suppose that $0\in\bd C$. Let $\psi\colon C\to\R^n$ be continuous
		with $\psi^{-1}(0)=\{0\}$, and let $S$ be the set of Proposition~\ref{prop:noninjective}. Then
		for every $v\in\NN_S(0)\setminus\{0\}$ there is a continuous map $f\colon C\to\R^n$ without
		zeros such that $f(0)=v$ and $\ip{\psi(x)}{f(x)}\le 0$ for all $x\in\bd C$. Consequently, the
		values $f(0)$ of the continuous maps $f\colon C\to\R^n$ without zeros which satisfy
		$\ip{\psi(x)}{f(x)}\le 0$ on $\bd C$ are exactly the elements of $\NN_S(0)\setminus\{0\}$, and
		every continuous map with this sign condition has a zero in $C$ if and only if
		$\NN_S(0)=\{0\}$.
	\end{proposition}
	
	\begin{proof}
		The last two assertions follow from the first one and from
		Proposition~\ref{prop:noninjective}. Let $U_1,\dots,U_m$, $m\ge 0$, be the connected
		components of $\inte C$. The interior of the convex body $\cl{U_j}$ is a connected open subset
		of $\inte C$ which contains $U_j$, hence it is equal to $U_j$. In particular $\bd U_j$ is the
		boundary of the convex body $\cl{U_j}$, and $\bd U_j\subset\bd C$, as in the proof of
		Proposition~\ref{prop:noninjective}. Two different components satisfy
		$\cl{U_j}\cap\cl{U_k}\subset\bd U_j\cap\bd U_k$, because an open set which meets $\cl{U_k}$
		meets $U_k$.
		
		\emph{Step 1: an extension property.} Let $U$ be one of the sets $U_j$, let
		$\phi\colon\bd U\to\R^n\setminus\{0\}$ be continuous, and suppose that $\deg(\Phi,U,0)=0$ for
		some continuous extension $\Phi\colon\cl U\to\R^n$ of $\phi$. Then $\phi$ has a continuous
		extension $\cl U\to\R^n\setminus\{0\}$. To see this, choose $c\in U$ and $\rho>0$ with
		$\cl B(c,\rho)\subset U$, and let $\gamma(z)=\inf\{s>0:z\in s(\cl U-c)\}$ be the gauge of the
		convex body $\cl U-c$, which contains the origin in its interior. The function $\gamma$ is
		continuous, positively homogeneous and positive on $\R^n\setminus\{0\}$, and
		$\bd U=\{x:\gamma(x-c)=1\}$; these are standard facts. Hence $\pi(x)=c+(x-c)/\gamma(x-c)$ is a
		continuous map of $\cl U\setminus\{c\}$ onto $\bd U$ with $\pi(x)=x$ for $x\in\bd U$. The map
		$\phi\circ\pi$ is continuous and without zeros on $\cl U\setminus B(c,\rho)$; by the extension
		theorem of Tietze it has a continuous extension $\Phi_1\colon\cl U\to\R^n$. Since
		$\Phi_1=\phi$ on $\bd U$, we have $\deg(\Phi_1,U,0)=\deg(\Phi,U,0)=0$ by
		Theorem~\ref{thm:degcont}(v), and since $\Phi_1$ has no zero in $\cl U\setminus B(c,\rho)$,
		the additivity of the degree, fact (H3) of Subsection~\ref{subsec:location}, gives
		$\deg(\Phi_1,B(c,\rho),0)=0$. By Remark~\ref{rem:hopf}, applied to the ball $B(c,\rho)$ after
		a translation and a dilation, the restriction of $\Phi_1$ to the sphere $\bd B(c,\rho)$ has a
		continuous extension $F\colon\cl B(c,\rho)\to\R^n\setminus\{0\}$. The map which is equal to
		$\phi\circ\pi$ on $\cl U\setminus B(c,\rho)$ and to $F$ on $\cl B(c,\rho)$ is the required
		extension of $\phi$.
		
		\emph{Step 2: the origin is an interior point of $C$.} Then $n\ge 2$. Let $U$ be the component
		of $\inte C$ which contains the origin; $\psi$ has no zero on $C\setminus U$. If
		$\deg(\psi,U,0)\neq 0$, then by Theorem~\ref{thm:degcont}(iv) the set $D$ contains a
		neighbourhood of the origin, every unit vector is a limiting direction of $S$, and
		$\NN_S(0)=\{0\}$; there is nothing to prove. Let $\deg(\psi,U,0)=0$, and let $v\neq 0$ be
		arbitrary. By Step~1 there is a continuous map $g_0\colon\cl U\to\R^n\setminus\{0\}$ with
		$g_0=\psi$ on $\bd U$. Choose $r>0$ with $\cl B(0,r)\subset U$. Since $g_0$ is an extension
		without zeros of its restriction to the sphere $\bd B(0,r)$, Theorem~\ref{thm:extension},
		applied after a dilation, shows that $g_0/\abs{g_0}$ is null-homotopic on this sphere, as a
		map into $S^{n-1}$. The sphere $S^{n-1}$ is path-connected, because $n\ge 2$; so there is a
		continuous map $h\colon[0,1]\times\bd B(0,r)\to S^{n-1}$ with $h(0,\cdot)\equiv-v/\abs{v}$ and
		$h(1,\cdot)=g_0/\abs{g_0}$. As in the proof of Theorem~\ref{thm:extension}, the map
		\[
		g_1(x)=\Bigl(\tfrac{\abs{x}}{r}\,\Abs{g_0\bigl(\tfrac{rx}{\abs{x}}\bigr)}+\bigl(1-\tfrac{\abs{x}}{r}\bigr)\abs{v}\Bigr)\,
		h\bigl(\tfrac{\abs{x}}{r},\tfrac{rx}{\abs{x}}\bigr)\quad(0<\abs{x}\le r),\qquad g_1(0)=-v,
		\]
		is continuous and without zeros on $\cl B(0,r)$, and $g_1=g_0$ on $\bd B(0,r)$. Define
		$f=-g_1$ on $\cl B(0,r)$, $f=-g_0$ on $\cl U\setminus B(0,r)$ and $f=-\psi$ on
		$C\setminus U$. These three closed sets cover $C$, and the definitions agree where two of them
		meet. Hence $f$ is continuous; it has no zero, $f(0)=v$, and
		$\ip{\psi(x)}{f(x)}=-\abs{\psi(x)}^2\le 0$ on $\bd C\subset C\setminus U$.
		
		\emph{Step 3: the origin is a boundary point of $C$.} Let $v\in\NN_S(0)\setminus\{0\}$. For
		$y\in\bd C\setminus\{0\}$ put $\hat\psi(y)=\psi(y)/\abs{\psi(y)}$ and
		$a(y)=\max\{0,\ip{v}{\hat\psi(y)}\}$, and define
		\[
		g(y)=v-a(y)\,\hat\psi(y)-\psi(y)\quad\text{for } y\in\bd C\setminus\{0\},\qquad g(0)=v .
		\]
		We have $a(y)\to 0$ as $y\to 0$. Otherwise there are $\delta>0$ and points
		$y_k\in\bd C\setminus\{0\}$ with $y_k\to 0$ and $\ip{v}{\hat\psi(y_k)}\ge\delta$; the points
		$p_k=\psi(y_k)$ belong to $S\setminus\{0\}$ and tend to $0$, and a limit point $u$ of the
		sequence $p_k/\abs{p_k}$ is a limiting direction of $S$ with $\ip{v}{u}\ge\delta$, which
		contradicts $v\in\NN_S(0)$. Hence $g$ is continuous on $\bd C$. For
		$y\in\bd C\setminus\{0\}$,
		\[
		\ip{\psi(y)}{g(y)}=\abs{\psi(y)}\,\min\{0,\ip{v}{\hat\psi(y)}\}-\abs{\psi(y)}^2<0 .
		\]
		Thus $g$ satisfies the sign condition and has no zero on $\bd C$.
		
		Since $\ip{v}{v}>0$, the unit vector $v/\abs{v}$ is not a limiting direction of $S$. Hence
		there is $\eps>0$ such that $sv\notin S$ for $0<s\le\eps$. Consider
		\[
		G(t,y)=(1-t)\,g(y)+t\,\bigl(\eps v-\psi(y)\bigr),\qquad(t,y)\in[0,1]\times\bd C .
		\]
		We show that $G$ has no zero. First, $G(t,0)=(1-t+t\eps)\,v\neq 0$. Let $y\neq 0$ and
		$G(t,y)=0$. Then
		\[
		(1-t+t\eps)\,v=\bigl((1-t)\,a(y)+\abs{\psi(y)}\bigr)\,\hat\psi(y),
		\]
		and the two coefficients are positive. Hence $\hat\psi(y)=v/\abs{v}$, so that
		$a(y)=\abs{v}$, and comparing the norms we obtain $\abs{\psi(y)}=t\eps\abs{v}$. Thus $t>0$
		and $\psi(y)=t\eps v$, so that $t\eps v\in\psi(\bd C)\subset S$ with $0<t\eps\le\eps$, a
		contradiction.
		
		Now let $U$ be one of the components $U_j$. By the extension theorem of Tietze the map $-G$
		on $[0,1]\times\bd U$ has a continuous extension $\hat G\colon[0,1]\times\cl U\to\R^n$. By the
		homotopy invariance of the degree and by Theorem~\ref{thm:degcont}(v) and (iv),
		\[
		\deg(\hat G(0,\cdot),U,0)=\deg(\hat G(1,\cdot),U,0)=\deg(\psi-\eps v,U,0)=\deg(\psi,U,\eps v)=0 ;
		\]
		the last equality holds because $\eps v\notin S$, so that $\eps v\notin\psi(\bd U)$ and
		$\eps v\notin D$. The map $\hat G(0,\cdot)$ is an extension of $-g|_{\bd U}$. By Step~1 there
		is a continuous map $F_U\colon\cl U\to\R^n\setminus\{0\}$ with $F_U=-g$ on $\bd U$. Define
		$f=g$ on $\bd C$ and $f=-F_{U_j}$ on $\cl{U_j}$ for $j=1,\dots,m$. These finitely many closed
		sets cover $C$, and the definitions agree where two of them meet, by the remark at the
		beginning of the proof. Hence $f$ is continuous on $C$; it has no zero, $f(0)=g(0)=v$, and it
		satisfies the sign condition on $\bd C$, where $f=g$.
	\end{proof}
	
	For $n=1$ the assumption $0\in\bd C$ cannot be omitted: for $C=[-1,1]$ and $\psi(x)=x^2$ we
	have $D=\varnothing$, $S=\{0,1\}$ and $\NN_S(0)=\R$, but a continuous function $f$ without zeros
	with $f(\pm 1)\le 0$ is negative, so that only the negative numbers occur as values $f(0)$.
	The convexity of the sets $\cl{U_j}$ was used essentially only in Step~1. That step is a
	special case of the extension theorem of Hopf, which holds for compact connected oriented
	manifolds with boundary. We therefore expect that the proposition remains true when the
	closures of the components of $\inte C$ are compact domains with smooth boundary, but we do
	not pursue this here.
	
	\begin{example}[A guiding function with a saddle]\label{ex:saddle}
		Let $V(x)=x_1^3-3x_1x_2^2$ on $\R^2$. In the complex notation $z=x_1+ix_2$ we have
		$\nabla V(z)=3\,\cl{z}^{\,2}$; so the origin is the only critical point, $\nabla V(z)=\nabla V(w)$
		if and only if $w=\pm z$, and the Jacobian determinant of $\nabla V$ is $-36\abs{x}^2$. Let
		$C\subset\R^2$ be a convex body with $0\in\bd C$, and let $f\colon C\to\R^2$ be continuous with
		$\ip{\nabla V(x)}{f(x)}\le 0$ on $\bd C$.
		
		(1) \emph{The origin is an extreme point of $C$.} Then $C\cap(-C)=\{0\}$, so $\nabla V$ is
		injective on $C$, and Proposition~\ref{prop:injective} applies: $f$ has a zero, or
		$f(0)\in\NN_{\nabla V(C)}(0)\setminus\{0\}$, and this is sharp. The limiting directions of
		$\nabla V(C)$ at the origin are the vectors $\cl{u}^{\,2}$, where $u$ runs through the limiting
		directions of $C$. If $\alpha\in(0,\pi]$ denotes the opening angle of $\TC(0)$, they fill an arc
		of length $2\alpha$ of the unit circle. Hence $\NN_{\nabla V(C)}(0)$ is a cone of opening angle
		$\pi-2\alpha$ if $\alpha<\pi/2$, a ray if $\alpha=\pi/2$, and $\{0\}$ if $\alpha>\pi/2$. In the
		last case, for instance for a disc with the origin on its boundary, $f$ always has a zero.
		
		(2) \emph{The origin is not an extreme point of $C$.} Then the origin lies in the relative
		interior of a segment contained in $\bd C$; we choose coordinates such that this segment lies
		on the first axis and $C\subset\{x_2\ge 0\}$. This is no loss of generality: since $\nabla
		V(e^{i\beta}z)=e^{-2i\beta}\nabla V(z)$, the map $w\mapsto e^{2i\beta}f(e^{i\beta}w)$ on the
		rotated set $e^{-i\beta}C$ satisfies the same sign condition, and it has a zero if and only if
		$f$ has one. As in the proof of Corollary~\ref{cor:planar}(iii), there is $\eta>0$ such that
		the points of $B(0,\eta)$ with $x_2>0$ are interior points of $C$, so that $\bd C\cap
		B(0,\eta)$ lies on the first axis. The map $\nabla V$ sends the first axis into the half-line
		$\{(s,0):s\ge 0\}$, and $\abs{\nabla V}\ge 3\eta^2$ on the rest of $\bd C$. Let $p$ be a point
		outside this half-line with $0<\abs{p}<3\eta^2$. Then $p\notin\nabla V(\bd C)$. The equation
		$\nabla V(z)=p$ has two solutions $\pm z_p$; they are not real, they have modulus
		$(\abs{p}/3)^{1/2}<\eta$, and exactly one of them lies in the upper half-plane, hence in
		$\inte C$, while the other one is not in $C$. By the regular value formula, $\deg(\nabla
		V,\inte C,p)=-1$. Thus the set $D$ of Proposition~\ref{prop:noninjective} contains all these
		points $p$, every unit vector $u$ is a limit as in that proposition, and a map $f$ without
		zeros would satisfy $f(0)=0$. Therefore $f$ always has a zero in $C$.
	\end{example}
	
	\begin{resq}\label{q:guiding}
		Let $C\subset\R^n$ be a convex body with $0\in\bd C$, and let $V$ be a real analytic function
		on a neighbourhood of $C$ whose only critical point in $C$ is the origin. By
		Propositions~\ref{prop:noninjective} and~\ref{prop:guiding-sharp}, every continuous map
		$f\colon C\to\R^n$ with $\ip{\nabla V(x)}{f(x)}\le 0$ on $\bd C$ has a zero if and only if
		$\NN_S(0)=\{0\}$, and the exceptional values $f(0)$ are the nonzero elements of the cone
		$\NN_S(0)$. Here $S$ is determined near the origin by the image $\nabla V(\bd C)$ and by the
		degrees $\deg(\nabla V,\inte C,p)$ for small $p$. Describe the cone $\NN_S(0)$ in terms of the
		Taylor expansion of $V$ at the origin and of the shape of $C$ near the origin. In particular,
		if $C$ is a polytope, is $\NN_S(0)$ determined by the tangent cone $\TC(0)$ and by finitely
		many Taylor coefficients of $V$?
	\end{resq}
	
	Thus the exceptional set is known as soon as the cone $\NN_S(0)$ is known, and the computation
	of this cone is a local problem. When the origin is an interior point, the classical theory of
	guiding functions gives a zero of $f$ if the index of $\nabla V$ at the origin is not zero
	\cite{KZ84}; this is the case $0\in D$. When the origin is a boundary point, the limiting
	directions of $S$ take the place of the index. Suppose that $V=V_d+O(\abs{x}^{d+1})$ with a
	homogeneous polynomial $V_d$ of degree $d\ge 2$. If $V_d$ has no critical point in
	$\TC(0)\setminus\{0\}$, we expect that the limiting directions of $S$ are those of the
	corresponding set for $\nabla V_d$ and the cone $\TC(0)$, cut off by a ball, so that the
	answer depends only on $V_d$ and $\TC(0)$. Example~\ref{ex:quartic}, in which $V_2=x_2^2$ has
	critical points on $\bd\TC(0)$, shows that otherwise terms of higher order of $V$ and the
	curvature of $\bd C$ enter: for the disc of that example the only limiting direction of
	$\nabla V(C)$ is $(0,1)$, because of the inequality $x_1^2\le 2x_2$, whereas for the half-disc
	$\{x:\abs{x}\le 1,\ x_2\ge 0\}$, which has the same tangent cone at the origin, the vectors
	$(\pm 1,0)$ are limiting directions as well, and the exceptional values are only the vectors
	$(0,-s)$, $s>0$. The question belongs to the local theory of critical points on sets with
	boundary, where the answer may be known in another form.
	
	In infinite dimensions the natural form of the Poincar\'e--Bohl condition is the
	Leray--Schauder condition for compact maps. The proof of the next proposition uses the
	Leray--Schauder degree, for which we refer to \cite{LS34}, \cite[Chapter~2]{Dei85} and
	\cite{OR09}; we need its homotopy invariance for compact homotopies, the solution property,
	and the fact that the degree of $\id-p$ on $\Omega$ is $1$ for a constant $p\in\Omega$.
	
	\begin{proposition}[Leray--Schauder condition in Banach spaces]\label{prop:LS}
		Let $X$ be a real Banach space, let $C\subset X$ be a closed convex set with nonempty interior
		and $0\in C$, and let $K\colon C\to X$ be a continuous map with relatively compact image such
		that
		\[
		K(x)\neq\lambda x\qquad\text{for all } x\in\bd C\setminus\{0\} \text{ and all } \lambda>1 .
		\]
		Then $K$ has a fixed point in $C$, or $K(0)$ does not belong to the open convex cone
		\[
		I_C(0)=\{sq:s>0,\ q\in\inte C\} .
		\]
		The alternative is sharp: for every nonzero $v\notin I_C(0)$ there is a map $K$ with these
		properties, without fixed points, and with $K(0)=v$.
	\end{proposition}
	
	If $0\in\inte C$, then $I_C(0)=X$ and this is the Leray--Schauder alternative. In $X=\R^n$ we
	have $I_C(0)=\inte\TC(0)$ by Lemma~\ref{lem:body}(b), and with $K=\id+f$ the proposition
	becomes Proposition~\ref{prop:PB}.
	
	\begin{proof}
		Suppose that $K$ has no fixed point and that $v=K(0)\in I_C(0)$; then $v\neq 0$. Write
		$v=t_0q_0$ with $q_0\in\inte C$, $t_0>0$, and let $B(q_0,\rho)\subset C$. As in the proof of
		Proposition~\ref{prop:PB} (the argument of Lemma~\ref{lem:body}(a) is valid in every normed
		space), $sz\in\inte C$ for all $z\in B(v,t_0\rho)$ and $0<s\le 1/t_0$. Choose
		$R>\sup_{x\in C}\Abs{K(x)}+\Abs{v}$, where $\abs{\cdot}$ denotes the norm of $X$, and let
		\[
		\Omega=\inte C\cap B(0,R) .
		\]
		This is a bounded open set, and each point of $\bd\Omega$ belongs to $\bd C$ or has norm $R$.
		Let $0<\eps\le\min\{1,1/t_0\}$ and $p=\eps v$; then $p\in\Omega$. The map
		$h(t,x)=tK(x)+(1-t)p$ is a compact homotopy on $[0,1]\times\cl\Omega$. If $x\neq h(t,x)$ for all
		$(t,x)\in[0,1]\times\bd\Omega$, then the Leray--Schauder degree of $\id-K$ on $\Omega$ equals
		that of $\id-p$, which is $1$, and $K$ has a fixed point in $\Omega$. Hence there are
		$t\in[0,1]$ and $x\in\bd\Omega$ with $x=tK(x)+(1-t)p$. Then $\abs{x}<R$, so $x\in\bd C$;
		moreover $t\neq 0$, because $p\in\inte C$, and $t\neq 1$.
		
		Apply this with $\eps=\eps_k\to 0$: there are $x_k\in\bd C$ and $t_k\in(0,1)$ with
		\[
		x_k=t_kK(x_k)+(1-t_k)\eps_kv .
		\]
		Passing to a subsequence, $K(x_k)\to y$ and $t_k\to\bar t$; then $x_k\to\bar x=\bar ty$,
		$\bar x\in\bd C$, and $K(\bar x)=y$ by continuity, so $\bar x=\bar tK(\bar x)$.
		
		If $\bar x\neq 0$, then $\bar t\neq 0$, and $\bar t\neq 1$ because $K$ has no fixed point; thus
		$K(\bar x)=\bar t^{-1}\bar x$ with $\bar t^{-1}>1$, which contradicts the hypothesis.
		
		If $\bar x=0$, then $K(x_k)=v+r_k$ with $r_k\to 0$, and
		\[
		x_k=a_k\bigl(v+\theta_kr_k\bigr),\qquad a_k=t_k+(1-t_k)\eps_k>0,\quad\theta_k=\frac{t_k}{a_k}\in(0,1] .
		\]
		Since $x_k\to 0$ and $v+\theta_kr_k\to v\neq 0$, we have $a_k\to 0$. For large $k$ therefore
		$v+\theta_kr_k\in B(v,t_0\rho)$ and $a_k\le 1/t_0$, so $x_k\in\inte C$, a contradiction.
		
		\emph{Sharpness.} The set $I_C(0)$ is open, convex and invariant under multiplication by
		positive numbers, and $C\subset\cl{I_C(0)}$. Let $v\notin I_C(0)$, $v\neq 0$. By the Hahn--Banach
		separation theorem there is a continuous linear functional $u^*\neq 0$ on $X$ with
		$u^*(z)<u^*(v)$ for all $z\in I_C(0)$. Since $I_C(0)$ is a cone, $u^*\le 0$ on $I_C(0)$, hence on
		$C$, and $u^*(v)\ge 0$. Choose $e\in X$ with $u^*(e)=1$ and let
		\[
		K(x)=v+\min\{\abs{x},1\}\,e .
		\]
		The image of $K$ lies in a compact segment. If $K(x)=\lambda x$ with $x\in C$ and $\lambda>0$,
		then $u^*(v)+\min\{\abs{x},1\}=\lambda u^*(x)\le 0$, which forces $x=0$ and $v=K(0)=0$, a
		contradiction. Hence $K$ has no fixed point and satisfies the condition.
	\end{proof}
	
	\begin{remark}
		The existence part of Proposition~\ref{prop:LS} can also be deduced from the fixed point
		theorem of Furi and Pera \cite{FP87}, in the form given in \cite{AMO01}: one checks that,
		under the hypotheses of the proposition and if $K(0)\in I_C(0)$, the points $\lambda_jK(x_j)$
		belong to $C$ for all large $j$ whenever $x_j\in\bd C$, $\lambda_j\in[0,1]$ and
		$(x_j,\lambda_j)$ converges to a solution $(x,\lambda)$ of $x=\lambda K(x)$ with $\lambda<1$.
		Fixed point theorems in which the interior of the set plays a similar role are studied in
		\cite{JM06} under the name of interior condition; fixed point theorems for maps which are not
		self-maps, under the Leray--Schauder condition and under a boundary condition weaker than
		inwardness, are given in \cite{GF25}.
	\end{remark}
	
	The analogue of the sign condition of Theorem~\ref{thm:D} in a Banach space $X$ is formulated
	with the duality map. Recall that for $x\in X$
	\[
	J(x)=\bigl\{x^*\in X^*: x^*(x)=\abs{x}^2,\ \abs{x^*}=\abs{x}\bigr\} ;
	\]
	this set is nonempty by the Hahn--Banach theorem, convex and weak$^*$ compact, and
	$J(sx)=sJ(x)$ for $s>0$. In a Hilbert space, $J(x)=\{\ip{x}{\cdot}\}$. For a closed convex set
	$C\subset X$ with $0\in C$ and a map $K\colon C\to X$ we consider the condition
	\begin{equation}\label{eq:J}
		\text{for every } x\in\bd C \text{ there is } x^*\in J(x) \text{ with } x^*(K(x))\le\abs{x}^2 ,
	\end{equation}
	which in a Hilbert space is the hypothesis of Theorem~\ref{thm:D}, and the cone
	\[
	N^J_C(0)=\bigl\{v\in X:\text{for every } y\in C \text{ there is } y^*\in J(y) \text{ with }
	y^*(v)\le 0\bigr\},
	\]
	which in a Hilbert space is $\NC(0)$. The set $N^J_C(0)$ is closed under multiplication by
	positive numbers, but in general it is not convex: for $X=\R^2$ with the maximum norm and $C$
	the segment from the origin to $(1,1)$ one finds
	$J(t,t)=\{(\alpha,\beta):\alpha,\beta\ge 0,\ \alpha+\beta=t\}$ for $t>0$, so that
	$N^J_C(0)$ contains $(1,0)$ and $(0,1)$, but not $(1,1)$.
	
	\begin{proposition}[Duality maps]\label{prop:duality}
		Let $X$ be a real Banach space and $C\subset X$ a closed convex set with $0\in C$.
		\begin{enumerate}[label=\textup{(\alph*)}]
			\item For every $v\in N^J_C(0)\setminus\{0\}$ the constant map $K\equiv v$ satisfies
			\eqref{eq:J}, even at all points of $C$, and has no fixed point in $C$.
			\item If $C$ has empty interior and $K\colon C\to X$ is continuous and satisfies \eqref{eq:J},
			then $K(0)\in N^J_C(0)$. Thus the origin is a fixed point of $K$, or
			$K(0)\in N^J_C(0)\setminus\{0\}$. No compactness is needed.
		\end{enumerate}
	\end{proposition}
	
	\begin{proof}
		(a) For $x\in C$ there is $x^*\in J(x)$ with $x^*(v)\le 0\le\abs{x}^2$. If $v\in C$ were a fixed
		point, there would be $v^*\in J(v)$ with $v^*(v)\le 0$, but $v^*(v)=\abs{v}^2>0$.
		
		(b) Here $\bd C=C$. Let $y\in C$; we may assume $y\neq 0$, since $J(0)=\{0\}$. For
		$k=1,2,\dots$ the point $y/k$ belongs to $C$, and by \eqref{eq:J} and $J(y/k)=k^{-1}J(y)$ there
		is $y_k^*\in J(y)$ with $y_k^*(K(y/k))\le\abs{y}^2/k$. Hence
		\[
		y_k^*(K(0))\le\frac{\abs{y}^2}{k}+\abs{y}\,\bigl\lvert K(y/k)-K(0)\bigr\rvert\longrightarrow 0 .
		\]
		Let $y^*$ be a weak$^*$ cluster point of the sequence $(y_k^*)$ in the weak$^*$ compact set
		$J(y)$. Then $y^*(K(0))$ is a cluster point of the numbers $y_k^*(K(0))$, so $y^*(K(0))\le 0$.
	\end{proof}
	
	For sets with nonempty interior the Leray--Schauder degree gives the same alternative, in every
	Banach space.
	
	\begin{theorem}[Banach spaces]\label{thm:banach}
		Let $X$ be a real Banach space, let $C\subset X$ be a closed convex set with $0\in C$, and let
		$K\colon C\to X$ be a continuous map which satisfies \eqref{eq:J}. If $C$ has nonempty
		interior, suppose in addition that the image of $K$ is relatively compact. Then $K$ has a
		fixed point in $C$, or
		\[
		K(0)\in N^J_C(0)\setminus\{0\} .
		\]
		By Proposition~\ref{prop:duality}\textup{(a)} the alternative is sharp.
	\end{theorem}
	
	\begin{proof}
		If $C$ has empty interior, this is Proposition~\ref{prop:duality}(b). Let $C$ have nonempty
		interior and suppose that $K$ has no fixed point; then $K(0)\neq 0$. We have to find, for
		every $y\in C\setminus\{0\}$, a functional $y^*\in J(y)$ with $y^*(K(0))\le 0$. The points
		$y/k$, $k=1,2,\dots$, belong to $C$.
		
		\emph{Case 1: $y/k\in\bd C$ for infinitely many $k$.} For these $k$, \eqref{eq:J} gives
		$y_k^*\in J(y)$ with $y_k^*(K(y/k))\le\abs{y}^2/k$, and the argument in the proof of
		Proposition~\ref{prop:duality}(b) yields a weak$^*$ cluster point $y^*\in J(y)$ with
		$y^*(K(0))\le 0$.
		
		\emph{Case 2: $p_k=y/k\in\inte C$ for all large $k$.} Choose $R>\sup_{x\in
		C}\abs{K(x)}+\abs{y}$ and let $\Omega=\inte C\cap B(0,R)$; then $p_k\in\Omega$. As in the
		proof of Proposition~\ref{prop:LS}, the homotopy $h(t,x)=tK(x)+(1-t)p_k$ is compact on
		$[0,1]\times\cl\Omega$, and since $K$ has no fixed point, there are $t_k\in[0,1]$ and
		$x_k\in\bd\Omega$ with $x_k=t_kK(x_k)+(1-t_k)p_k$. Then $\abs{x_k}<R$, so $x_k\in\bd C$; and
		$t_k\neq 0$ because $p_k\in\inte C$, $t_k\neq 1$ because $K$ has no fixed point. Hence
		\begin{equation}\label{eq:banach1}
			K(x_k)-x_k=\lambda_k\,(x_k-p_k)\qquad\text{with } \lambda_k=\frac{1-t_k}{t_k}>0 .
		\end{equation}
		By \eqref{eq:J} there is $x_k^*\in J(x_k)$ with $x_k^*(K(x_k)-x_k)\le 0$. With
		\eqref{eq:banach1} this gives $x_k^*(x_k)\le x_k^*(p_k)$, that is,
		$\abs{x_k}^2\le\abs{x_k}\abs{p_k}$, and therefore
		\[
		\abs{x_k}\le\abs{p_k}=\frac{\abs{y}}{k} .
		\]
		Now let $y^*$ be any element of $J(y)$. Since $y^*(p_k)=\abs{y}^2/k$ and
		$y^*(x_k)\le\abs{y}\abs{x_k}$, \eqref{eq:banach1} gives
		\[
		y^*\bigl(K(x_k)-x_k\bigr)=\lambda_k\Bigl(y^*(x_k)-\frac{\abs{y}^2}{k}\Bigr)
		\le\lambda_k\,\abs{y}\Bigl(\abs{x_k}-\frac{\abs{y}}{k}\Bigr)\le 0 .
		\]
		Hence $y^*(K(x_k))\le y^*(x_k)\le\abs{y}\abs{x_k}\to 0$. Since $x_k\to 0$ and $K$ is continuous,
		$y^*(K(0))\le 0$.
	\end{proof}
	
	In a Hilbert space, Theorem~\ref{thm:banach} reduces to Theorem~\ref{thm:D}, without the
	assumption that $C$ is bounded, and we obtain another proof of that theorem, which does not use
	the metric projection. In $X=\R^n$ with an arbitrary norm the compactness assumption holds for
	every continuous map on a compact convex set, so that Theorem~\ref{thm:B} has an exact
	analogue for every norm: if $C\subset\R^n$ is convex and compact with $0\in C$, and for every
	$x\in\bd C$ there is $x^*\in J(x)$ with $x^*(f(x))\le 0$, then $f$ has a zero in $C$, or for
	every $y\in C$ there is $y^*\in J(y)$ with $y^*(f(0))\le 0$, and $f(0)\neq 0$. The proof of
	Case~2 shows slightly more: when the points $y/k$ are interior points of $C$, the inequality
	$y^*(K(0))\le 0$ holds for all $y^*\in J(y)$.
	
	The argument is again the degree argument of Subsection~\ref{subsec:proof3}: the base point of
	the homotopy is moved into the interior along the segment from the origin to $y$, and the
	duality map is used only to estimate the solutions on the boundary. The corresponding problem
	for maps which are not compact is the subject of Question~\ref{q:noncompact}.
	
	\subsection{Set-valued and discontinuous maps}\label{subsec:setvalued}
	
	Variational inequalities and fixed point theorems extend from continuous maps to upper
	semicontinuous set-valued maps with convex values (Kakutani, Fan, Browder; see \cite{GD03}).
	Theorem~\ref{thm:B} extends as well, and in a strong form: the sign condition is needed for
	only one element of each value.
	
	Recall that a set-valued map $F$ from $C$ into the nonempty subsets of $\R^n$ is \emph{upper
		semicontinuous} if for every $x\in C$ and every open set $W\supset F(x)$ there is a
	neighbourhood $U$ of $x$ in $C$ with $F(x')\subset W$ for all $x'\in U$.
	
	\begin{proposition}[Set-valued maps]\label{prop:setvalued}
		Let $C\subset\R^n$ be a convex compact set with $0\in C$, and let $F$ be an upper
		semicontinuous set-valued map on $C$ with nonempty compact convex values in $\R^n$. Suppose
		that for every $x\in\bd C$ there is $y\in F(x)$ with $\ip{x}{y}\le 0$. Then there is
		$\bar x\in C$ with $0\in F(\bar x)$, or $F(0)$ contains a nonzero element of $\NC(0)$.
	\end{proposition}
	
	For $F(x)=\{f(x)\}$ this is Theorem~\ref{thm:B}, and constant maps $F\equiv\{v\}$ with
	$v\in\NC(0)\setminus\{0\}$ show that the alternative is sharp.
	
	\begin{proof}
		Suppose that $0\notin F(x)$ for all $x\in C$ and that $F(0)\cap\NC(0)=\varnothing$. Write
		$T=\TC(0)$ and $N=\NC(0)$. The set $D=F(0)-N$ is closed and convex and does not contain the
		origin. Let $g$ be its point nearest to the origin; then $g\neq 0$ and, by \eqref{eq:proj},
		$\ip{g}{d}\ge\abs{g}^2$ for all $d\in D$. Taking $d=y-s\nu$ with $y\in F(0)$, $\nu\in N$ and
		$s\ge 0$ we obtain
		\begin{equation}\label{eq:gsep}
			\ip{g}{y}\ge\abs{g}^2>0\quad\text{for all } y\in F(0),\qquad\text{and}\qquad g\in N^\circ=T .
		\end{equation}
		
		\emph{Case 1: $C$ has empty interior.} Then $\bd C=C$. Let $z\in C$. For $s\in(0,1]$ there is
		$y_s\in F(sz)$ with $\ip{z}{y_s}\le 0$. By upper semicontinuity and the compactness of $F(0)$,
		the points $y_s$ have a limit point in $F(0)$ as $s\to 0$; so there is $y\in F(0)$ with
		$\ip{z}{y}\le 0$. Now write $g=\lim t_kz_k$ with $t_k\ge 0$ and $z_k\in C$, choose
		$y^k\in F(0)$ with $\ip{z_k}{y^k}\le 0$, and pass to a subsequence with $y^k\to y\in F(0)$.
		Then $\ip{g}{y}=\lim\ip{t_kz_k}{y^k}\le 0$, which contradicts \eqref{eq:gsep}.
		
		\emph{Case 2: $C$ has nonempty interior.} Fix $q\in\inte C$ and let $g_0=g+\delta q$, where
		$\delta>0$ is so small that $\ip{g_0}{y}>0$ for all $y$ in the compact set $F(0)$. Since
		$g\in T$ and $\delta q\in\inte T$, we have $g_0\in\inte T$. We construct a continuous map
		$\gamma\colon C\to\R^n$ with
		\begin{equation}\label{eq:gamma}
			\gamma(0)=g_0\qquad\text{and}\qquad\ip{\gamma(x)}{y}>0\quad\text{for all } x\in C,\ y\in F(x) .
		\end{equation}
		For $x\in C\setminus\{0\}$ let $g_x$ be the point of the compact convex set $F(x)$ nearest to
		the origin; then $\ip{g_x}{y}\ge\abs{g_x}^2>0$ for $y\in F(x)$. By upper semicontinuity, every
		$x\in C$ has an open neighbourhood $U_x$ in $C$ such that $\ip{g_x}{y}>0$ for all $y\in F(x')$,
		$x'\in U_x$ (for $x=0$ we use $g_0$). The sets $U_0$ and $U_x\setminus\{0\}$, $x\neq 0$, form an
		open cover of $C$. Choose a finite subcover and a partition of unity $(\psi_i)$ subordinate to
		it, and let $\gamma=\sum_i\psi_i\,g_{x_i}$. Since $U_0$ is the only set of the cover containing
		the origin, $\gamma(0)=g_0$; and $\ip{\gamma(x)}{y}$ is a convex combination of positive
		numbers for $y\in F(x)$. This proves \eqref{eq:gamma}; in particular $\gamma$ has no zero.
		
		The map $\gamma$ satisfies the condition of Proposition~\ref{prop:PB}: if $\gamma(x)=\mu x$ with
		$x\in\bd C\setminus\{0\}$ and $\mu>0$, then for the element $y\in F(x)$ with $\ip{x}{y}\le 0$ we
		get $\ip{\gamma(x)}{y}=\mu\ip{x}{y}\le 0$, which contradicts \eqref{eq:gamma}. By
		Proposition~\ref{prop:PB}, $\gamma(0)=g_0\notin\inte T$, a contradiction.
	\end{proof}
	
	\begin{corollary}[Discontinuous maps]\label{cor:discontinuous}
		Let $C\subset\R^n$ be a convex compact set with $0\in C$ and let $f\colon C\to\R^n$ be a bounded
		map, not necessarily continuous, with $\ip{x}{f(x)}\le 0$ for all $x\in\bd C$. Let
		\[
		F(x)=\bigcap_{\delta>0}\cl{\operatorname{conv}}\,f\bigl(C\cap B(x,\delta)\bigr)
		\]
		be its Krasovski\u{\i} regularisation. Then $0\in F(\bar x)$ for some $\bar x\in C$, or $F(0)$
		contains a nonzero element of $\NC(0)$.
	\end{corollary}
	
	\begin{proof}
		Each $F(x)$ is the intersection of a decreasing family of nonempty compact convex sets and
		contains $f(x)$. If $W\supset F(x)$ is open, then by compactness
		$\cl{\operatorname{conv}}\,f(C\cap B(x,\delta))\subset W$ for some $\delta>0$, and
		$F(x')\subset W$ for $\abs{x'-x}<\delta/2$. Hence $F$ is upper semicontinuous, and
		Proposition~\ref{prop:setvalued} applies with $y=f(x)$.
	\end{proof}
	
	A point $\bar x$ with $0\in F(\bar x)$ is an equilibrium of the differential inclusion
	$x'\in F(x)$, by which solutions of differential equations with a discontinuous right-hand side
	are defined \cite{Fil88}. The regularisation of Filippov, which in addition disregards sets of
	measure zero, can be smaller than $F$ and need not contain $f(x)$; the corollary does not apply
	to it directly. In Example~\ref{ex:hyp}(4) we have $F(0)=[-\frac12,\frac12]$, and the origin is
	such a generalised zero.
	
	Theorem~\ref{thm:location} also has a set-valued version.
	
	\begin{proposition}[Location of zeros of set-valued maps]\label{prop:setvalued-location}
		Let $C\subset\R^n$ be a convex body with $0\in\bd C$, and let $F$ be an upper semicontinuous
		set-valued map on $C$ with nonempty compact convex values such that, for every $x\in\bd C$,
		\[
		F(x)\subset\TC(0)\qquad\text{and}\qquad\ip{x}{y}\le 0 \text{ for some } y\in F(x) .
		\]
		Then $0\in F(x^*)$ for every $x^*\in Z_C$.
	\end{proposition}
	
	\begin{proof}
		Let $x^*\in Z_C$, and let $\rho$, $\sigma(w)$ and $x_w=\sigma(w)x^*+w\in\bd C$, for $w\perp x^*$
		with $\abs{w}<\rho$, be as in Step~1 of the proof of Theorem~\ref{thm:location}; they depend
		only on $C$, and $\sigma(w)\to 1$, $x_w\to x^*$ as $w\to 0$. Choose $y_w\in F(x_w)$ with
		$\ip{x_w}{y_w}\le 0$. Since $y_w\in\TC(0)$ and $-x^*\in\NC(0)$, we have $\ip{x^*}{y_w}\ge 0$, and
		the inequality $\sigma(w)\ip{x^*}{y_w}+\ip{w}{y_w}\le 0$ gives
		\[
		\ip{w}{y_w}\le 0\qquad\text{and}\qquad 0\le\sigma(w)\ip{x^*}{y_w}\le\abs{w}\,\abs{y_w} .
		\]
		We use the following consequence of upper semicontinuity: if $x_k\to x$ and
		$y_k\in F(x_k)$, then $\dist(y_k,F(x))\to 0$, so the sequence $(y_k)$ is bounded and all its
		limit points belong to the compact set $F(x)$.
		
		For $w=0$ we obtain a point $y_0\in F(x^*)$ with $\ip{x^*}{y_0}=0$. Hence the compact convex set
		\[
		K=\{y\in F(x^*):\ip{x^*}{y}=0\}
		\]
		is not empty. Let $u$ be a unit vector orthogonal to $x^*$, and let $y_u$ be a limit point of
		$y_{\eps u}$ as $\eps\to 0$. Then $y_u\in F(x^*)$, the first inequality, divided by $\eps$, gives
		$\ip{u}{y_u}\le 0$, and the second gives $\ip{x^*}{y_u}=0$. Thus
		\[
		\text{for every unit vector } u\perp x^* \text{ there is } y_u\in K \text{ with } \ip{u}{y_u}\le 0 .
		\]
		Suppose that $0\notin K$, and let $g$ be the point of $K$ nearest to the origin. Then $g\neq 0$,
		$g\perp x^*$, and $\ip{g}{y}\ge\abs{g}^2>0$ for all $y\in K$ by \eqref{eq:proj}. This contradicts
		the last statement for $u=g/\abs{g}$. Hence $0\in K\subset F(x^*)$.
	\end{proof}
	
	For maps whose values are not convex, the sign condition of Proposition~\ref{prop:setvalued},
	which concerns one element of each value, is too weak. Let $C$ be the closed unit disc in
	$\R^2$ and let $F\equiv A$ be constant, where $A=\{(\cos\theta,\sin\theta):0\le\theta\le 3\pi/2\}$
	is an arc of the unit circle. For every $x\neq 0$ the closed half-plane
	$\{y:\ip{x}{y}\le 0\}$ contains a closed half of the unit circle and therefore meets $A$; but
	$0\notin A$, and $\NC(0)=\{0\}$. The arc $A$ is contractible. A similar example with the origin
	on the boundary is $C=[0,1]^2$ and $F\equiv A'$, where $A'$ is the union of the segments from
	$(-1,1)$ to $(1,1)$ and from $(1,1)$ to $(1,-1)$: for $x\in C$ one of the points $(-1,1)$,
	$(1,-1)$ satisfies $\ip{x}{y}\le 0$, while $A'$ does not meet $\NC(0)$.
	
	If the sign condition is required for all elements of $F(x)$, convexity of the values can be
	replaced by acyclicity. We quote the fixed point theorem of Eilenberg and Montgomery
	\cite{EM46}, see also \cite{Gor06}: an upper semicontinuous map of a compact convex subset of
	$\R^n$ into itself whose values are nonempty, compact and acyclic has a fixed point. Here a
	compact set is called \emph{acyclic} if it has the homology of a point, for the \v{C}ech (or
	Vietoris) homology with coefficients in a field. Compact convex sets and, more generally,
	compact contractible sets are acyclic.
	
	\begin{proposition}[Acyclic values]\label{prop:acyclic}
		Let $C\subset\R^n$ be a convex compact set with $0\in C$, and let $F$ be an upper semicontinuous
		set-valued map on $C$ with nonempty compact acyclic values in $\R^n$ such that
		\[
		\ip{x}{y}\le 0\qquad\text{for all } x\in\bd C \text{ and all } y\in F(x) .
		\]
		Then there is $\bar x\in C$ with $0\in F(\bar x)$, or $F(0)$ contains a nonzero element of
		$\NC(0)$.
	\end{proposition}
	
	\begin{proof}
		\emph{Step 1.} Let $G$ be an upper semicontinuous map on $C$ with nonempty compact acyclic
		values. We claim that there are $x\in C$ and $w\in G(x)\cap\NC(x)$. The union of the values of
		$G$ is bounded, because $C$ is compact and every point of $C$ has a neighbourhood on which the
		values of $G$ lie in a bounded set. Let $M$ be a bound for the norms of its elements,
		$D=C+\cl B(0,M)$, and let $P$ be the metric projection onto $C$. The map
		\[
		\Psi(z)=P(z)+G(P(z)),\qquad z\in D,
		\]
		is upper semicontinuous, its values are translates of values of $G$, hence compact and acyclic,
		and they are contained in the compact convex set $D$. By the theorem of Eilenberg and
		Montgomery there is $z\in D$ with $z\in\Psi(z)$. Put $x=P(z)$ and $w=z-x$. Then $w\in G(x)$, and
		$w\in\NC(x)$ by Lemma~\ref{lem:cones}(a).
		
		\emph{Step 2.} Let $\eps>0$ and apply Step~1 to $G_\eps(x)=F(x)-\eps x$: there are
		$x_\eps\in C$ and $y_\eps\in F(x_\eps)$ with $w_\eps=y_\eps-\eps x_\eps\in\NC(x_\eps)$. If
		$x_\eps\in\inte C$, then $w_\eps=0$, that is, $y_\eps=\eps x_\eps$. If $x_\eps\in\bd C$, then
		$\ip{w_\eps}{x_\eps}\ge 0$ by Lemma~\ref{lem:cones}(e), while the sign condition gives
		$\ip{w_\eps}{x_\eps}=\ip{y_\eps}{x_\eps}-\eps\abs{x_\eps}^2\le-\eps\abs{x_\eps}^2$; hence
		$x_\eps=0$ and $y_\eps=w_\eps\in F(0)\cap\NC(0)$. In this case the assertion holds: either
		$y_\eps=0\in F(0)$, or $y_\eps$ is a nonzero element of $\NC(0)$ in $F(0)$.
		
		\emph{Step 3.} If the second case of Step~2 does not occur for any $\eps=1/k$, we obtain
		$x_k\in\inte C$ with $x_k/k\in F(x_k)$. Passing to a subsequence, $x_k\to\bar x\in C$, and
		$x_k/k\to 0$. Since an upper semicontinuous map with closed values has a closed graph,
		$0\in F(\bar x)$.
	\end{proof}
	
	The proof uses only two properties of the class of maps: it is preserved by the operations
	$G\mapsto P+G\circ P$ and $F\mapsto F-\eps\,\id$, and its members have fixed points on compact
	convex sets. According to \cite{Gor06}, the admissible maps of G\'orniewicz have these
	properties as well, and we expect that the proposition extends to them. Together with the
	examples above, Proposition~\ref{prop:acyclic} clarifies the role of the values of $F$: if the
	sign condition is required for only one element of each value, the convexity of the values
	cannot be weakened to contractibility, since the sets $A$ and $A'$ above are contractible; if
	it is required for all elements, acyclic values suffice. Step~1 of the proof is an existence
	theorem for a variational inequality with a set-valued map; variational inequalities on compact
	convex sets, for classes of set-valued maps which contain the acyclic maps, are studied by Park
	and Chen \cite{PC98}.
	
	\subsection{Infinite dimensions}\label{subsec:infinite}
	
	Theorem~\ref{thm:D} treats compact maps on convex sets of a Hilbert space. We now describe
	several complements in which compactness or convexity is removed or replaced by another
	hypothesis, together with the questions which they leave open. Throughout, $H$ is a real
	Hilbert space; for a closed convex set $C\subset H$ with $0\in C$ the cones $\NC(0)$ and
	$\TC(0)$ are defined as in Definition~\ref{def:cones}. They satisfy $\NC(0)=\TC(0)^\circ$ by
	definition, and also $\TC(0)=\NC(0)^\circ$: if $z\notin\TC(0)$ and $w$ is the point of
	$\TC(0)$ nearest to $z$, then $\nu=z-w$ belongs to $\TC(0)^\circ$ and
	$\ip{\nu}{z}=\abs{\nu}^2>0$, as in the proof of Proposition~\ref{prop:angle}.
	
	\subsubsection*{Self-maps without compactness}
	
	In infinite dimensions the analogue of Theorem~\ref{thm:A} for continuous maps fails when the
	origin is an interior point. Let $C$ be the closed unit ball of $\ell^2$ and
	$h(x)=\bigl(\sqrt{1-\abs{x}^2},x_1,x_2,\dots\bigr)$. This is the classical example, going back
	to Kakutani \cite{Kak43}, of a continuous map of the ball into the unit sphere without fixed
	points (a fixed point would be a unit vector with $x_1=0$ and $x_{j+1}=x_j$ for all $j$). The
	map $f=\frac12(h-\id)$ is continuous, maps $C$ into $C$, has no zero, and satisfies
	$\ip{x}{f(x)}=\frac12(\ip{x}{h(x)}-1)\le 0$ on $\bd C$. It is therefore remarkable that the
	analogue of Theorem~\ref{thm:A} holds, without any compactness, when the origin is a boundary
	point.
	
	\begin{proposition}[Self-maps of closed convex sets in Hilbert space]\label{prop:hilbert-location}
		Let $C\subset H$ be a closed convex set with $0\in\bd C$, and let $f\colon C\to H$ be continuous
		with $\ip{x}{f(x)}\le 0$ and $f(x)\in\TC(0)$ for all $x\in\bd C$; for instance, let $f$ be a
		continuous map of $C$ into $C$ satisfying \eqref{eq:S}.
		\begin{enumerate}[label=\textup{(\alph*)}]
			\item If $C$ has empty interior, then $f(0)=0$.
			\item If $C$ has nonempty interior, then $f(x)=0$ for every
			$x\in Z_C=\bd C\cap\inte\TC(0)\cap(-\NC(0))$. If, in addition, $C$ is bounded, then
			$Z_C\neq\varnothing$.
		\end{enumerate}
		In particular, every continuous map $f\colon C\to C$ of a closed bounded convex set
		$C\subset H$ with $0\in\bd C$ which satisfies \eqref{eq:S} has a zero.
	\end{proposition}
	
	For example, if $C$ is the closed ball with centre $a$ and radius $\abs{a}>0$, every such map
	vanishes at the point $2a$.
	
	\begin{proof}
		(a) Here $\bd C=C$, and the argument in the proof of Corollary~\ref{cor:elementary} gives
		$f(0)\in\NC(0)$. Since also $f(0)\in\TC(0)$ and $\NC(0)\cap\TC(0)=\{0\}$ by
		Lemma~\ref{lem:hilbert}(b), we get $f(0)=0$.
		
		(b) Lemma~\ref{lem:body}(a),(b) and their proofs are valid in $H$ for closed convex sets with
		nonempty interior. The proof of Step~1 of Theorem~\ref{thm:location} then applies with two
		changes, which are needed because $C$ need not be compact. First, for $w\perp x^*$,
		$\abs{w}<\rho$, the closed set $\{s\ge 0:sx^*+w\in C\}$ is bounded: if it contained numbers
		$s_j\to\infty$, the points $(2/s_j)(s_jx^*+w)=2x^*+(2/s_j)w$ would belong to $C$, and so would
		their limit $2x^*$, which is not the case. Secondly, the same argument shows that
		$(\sigma(w_k))$ is bounded when $w_k\to 0$. The rest of Step~1 uses only the continuity of $f$
		at $x^*$.
		
		Let now $C$ be bounded. By the Hahn--Banach theorem there is a supporting hyperplane to $C$ at
		the boundary point $0$, so $S=\{\nu\in\NC(0):\abs{\nu}=1\}$ is nonempty. Step~2 of the proof of
		Theorem~\ref{thm:location} applies with $K$ the closed convex hull of $S$ and with
		Lemma~\ref{lem:hilbert}(a) in place of Lemma~\ref{lem:proj}; the number $\bar s$ exists because
		$C$ is bounded.
	\end{proof}
	
	Boundedness cannot be dropped in the last assertion: see Example~\ref{ex:hyp}(1).
	
	\subsubsection*{Compact maps on sets that are not convex}
	
	For a closed set $C\subset H$ with $0\in C$ let $T^w_C(0)$ be the set of all weak limits of
	sequences $(x_k/t_k)$ with $x_k\in C$, $t_k>0$ and $t_k\to 0$ (the \emph{weak contingent
		cone}). The elements $x_k$ of such a sequence converge to $0$ in norm, because a weakly
	convergent sequence is bounded. If $C$ is convex, then $T^w_C(0)=\TC(0)$: the
	inclusion $\subset$ holds because the closed convex cone $\TC(0)$ is weakly closed, and if
	$u=\lim s_jy_j$ with $y_j\in C$ and $s_j>0$, then $x_j=y_j/k_j$ and $t_j=1/(k_js_j)$ with
	integers $k_j\ge j(1+1/s_j)$ show that $u\in T^w_C(0)$.
	
	\begin{theorem}[Closed bounded sets in Hilbert space]\label{thm:hilbert-nonconvex}
		Let $C\subset H$ be a closed bounded set with $0\in C$, and let $K\colon C\to H$ be a continuous
		map with relatively compact image such that $\ip{x}{K(x)}\le\abs{x}^2$ for all $x\in\bd C$. Then
		$K$ has a fixed point in $C$, or
		\[
		K(0)\neq 0\qquad\text{and}\qquad\ip{K(0)}{u}\le 0\quad\text{for all } u\in T^w_C(0) .
		\]
	\end{theorem}
	
	For convex $C$ this is Theorem~\ref{thm:D}, with a proof by the Leray--Schauder degree in place
	of Schauder's theorem and the metric projection; for $H=\R^n$ and $K=\id+f$ it is
	Theorem~\ref{thm:nonconvex}.
	
	\begin{proof}
		Suppose that $K$ has no fixed point; let $v=K(0)\neq 0$ and $f=K-\id$, so that
		$\ip{x}{f(x)}\le 0$ on $\bd C$. Let $u\in T^w_C(0)$, with $x_k\in C$, $t_k\to 0$ and
		$x_k/t_k\rightharpoonup u$. We may assume that all $x_k$ belong to $\bd C$ or all to
		$\inte C$.
		
		If $x_k\in\bd C$, then $\ip{x_k/t_k}{K(x_k)}\le\abs{x_k}\,\abs{x_k/t_k}\to 0$. Since
		$K(x_k)\to v$ in norm and $x_k/t_k\rightharpoonup u$, the left-hand side converges to
		$\ip{u}{v}$. Hence $\ip{u}{v}\le 0$.
		
		If $x_k\in\inte C$, let $\Omega=\inte C$, a nonempty bounded open set with
		$\bd\Omega\subset\bd C$, and $p_k=x_k$. The compact homotopy
		$h(\tau,x)=\tau K(x)+(1-\tau)p_k$ must have a fixed point on $[0,1]\times\bd\Omega$, since
		otherwise the Leray--Schauder degree of $\id-K$ on $\Omega$ would be $1$ and $K$ would have a
		fixed point. Hence there are $\tau\in[0,1]$ and $y_k\in\bd\Omega$ with
		$y_k=\tau K(y_k)+(1-\tau)p_k$, that is, $\tau\,f(y_k)=(1-\tau)(y_k-p_k)$. The
		computation in the proof of Lemma~\ref{lem:Hp}(b) is valid in $H$ and gives
		$\abs{y_k}\le\abs{p_k}$ and $\ip{f(y_k)}{p_k}\le 0$. Hence $y_k\to 0$, $f(y_k)\to v$ in norm,
		and $\ip{f(y_k)}{p_k/t_k}\le 0$ gives $\ip{v}{u}\le 0$ in the limit.
	\end{proof}
	
	In $\R^n$ the alternative of Theorem~\ref{thm:nonconvex} is sharp for every compact set
	(Proposition~\ref{prop:sharp-nonconvex}). In infinite dimensions the corresponding statement is
	false, because the compactness of $K$ transmits the sign condition to weak limits of boundary
	points which stay away from the origin.
	
	\begin{example}\label{ex:weak}
		Let $H$ be infinite-dimensional, let $e$ be a unit vector and
		\[
		C=\bigl\{x\in H:\abs{x}\le 1,\ \ip{x}{e}\le\abs{x}^{3/2}\bigr\} .
		\]
		Then $C$ is closed and bounded, $0\in\bd C$, and $T^w_C(0)=\{u:\ip{u}{e}\le 0\}$: if
		$x_k/t_k\rightharpoonup u$ as above, then $\ip{x_k/t_k}{e}\le\abs{x_k}^{1/2}\abs{x_k/t_k}\to
		0$; and $su\in C$ for $0\le s\le 1/\abs{u}$ whenever $\ip{u}{e}\le 0$. Thus the exceptional
		set of Theorem~\ref{thm:hilbert-nonconvex} is contained in the ray $\{se:s>0\}$. However, this
		ray contains no exceptional value. Indeed, let $K$ be as in the theorem, let $(\theta_k)$ be
		an orthonormal sequence orthogonal to $e$, let $0<r<\frac12$ and
		\[
		x_k=r\bigl(\sqrt r\,e+\sqrt{1-r}\,\theta_k\bigr) .
		\]
		Then $\abs{x_k}=r$ and $\ip{x_k}{e}=\abs{x_k}^{3/2}$; moreover $x_k\in\bd C$, because
		$x_k+\eta e\notin C$ for small $\eta>0$ (the derivative of
		$\eta\mapsto\ip{x_k+\eta e}{e}-\abs{x_k+\eta e}^{3/2}$ at $\eta=0$ is $1-\frac32r>0$). A
		subsequence of $(K(x_k))$ converges in norm to some $y_r$, and since $\theta_k\rightharpoonup 0$
		the sign condition $\ip{x_k}{K(x_k)}\le r^2$ gives in the limit $r^{3/2}\ip{e}{y_r}\le r^2$, that
		is, $\ip{e}{y_r}\le\sqrt r$. As $r\to 0$ we have $y_r\to K(0)$ by the continuity of $K$ at the
		origin, hence $\ip{e}{K(0)}\le 0$. Consequently \emph{every} map $K$ satisfying the hypotheses
		of Theorem~\ref{thm:hilbert-nonconvex} on this set has a fixed point, although
		$T^w_C(0)^\circ\neq\{0\}$.
	\end{example}
	
	\begin{resq}\label{q:weak}
		For a closed bounded set $C$ in an infinite-dimensional Hilbert space, determine the exact set
		of values $K(0)$ of compact maps $K\colon C\to H$ without fixed points which satisfy
		$\ip{x}{K(x)}\le\abs{x}^2$ on $\bd C$.
	\end{resq}
	
	By Theorem~\ref{thm:hilbert-nonconvex} this set is contained in
	$T^w_C(0)^\circ\setminus\{0\}$. For convex sets it is equal to $\NC(0)\setminus\{0\}$, by
	Theorem~\ref{thm:D} and the constant maps $K\equiv v$ with $v\in\NC(0)\setminus\{0\}$; by
	Example~\ref{ex:weak} it can be strictly smaller than $T^w_C(0)^\circ\setminus\{0\}$. We do
	not know a description of this set in general.
	
	\subsubsection*{Monotone, nonexpansive and condensing maps}
	
	For maps which are not self-maps, and for self-maps when the origin is an interior point,
	existence results without compactness require a structural hypothesis such as
	monotonicity. A map $A\colon C\to H$ is \emph{monotone} if $\ip{A(x)-A(y)}{x-y}\ge 0$ for all
	$x,y\in C$, and \emph{demicontinuous} if $x_k\to x$ in norm implies
	$A(x_k)\rightharpoonup A(x)$. We use the following classical extension of
	Theorem~\ref{thm:HS}, due to Browder and to Hartman and Stampacchia
	\cite{Bro65b,HS66}; see \cite[Chapter~III]{KS80}: \emph{if $C\subset H$ is nonempty, closed,
		bounded and convex and $A\colon C\to H$ is monotone and demicontinuous, there is $x^*\in C$ with
		$\ip{A(x^*)}{y-x^*}\ge 0$ for all $y\in C$.}
	
	\begin{proposition}[Monotone maps]\label{prop:monotone}
		Let $C\subset H$ be a closed bounded convex set with $0\in C$, and let $A\colon C\to H$ be
		monotone and demicontinuous with
		\[
		\ip{A(x)}{x}\ge 0\qquad\text{for all } x\in\bd C .
		\]
		Then $A$ has a zero in $C$, or $-A(0)\in\NC(0)\setminus\{0\}$. The alternative is sharp: for
		$v\in\NC(0)\setminus\{0\}$ the constant map $A\equiv-v$ is monotone, satisfies the sign condition
		and has no zero.
	\end{proposition}
	
	With $f=-A$ the hypothesis is \eqref{eq:S}, and the conclusion is that of
	Theorem~\ref{thm:B}.
	
	\begin{proof}
		For $\eps>0$ the map $A+\eps\,\id$ is monotone and demicontinuous, so there is $x_\eps\in C$
		with $w_\eps=-A(x_\eps)-\eps x_\eps\in\NC(x_\eps)$. If $x_\eps\in\inte C$, then $w_\eps=0$. If
		$x_\eps\in\bd C$, then $\ip{w_\eps}{x_\eps}\ge 0$ by Lemma~\ref{lem:hilbert}(b), so
		$\eps\abs{x_\eps}^2\le-\ip{A(x_\eps)}{x_\eps}\le 0$; hence $x_\eps=0$ and $-A(0)\in\NC(0)$. Thus,
		for every $\eps>0$,
		\[
		\text{either}\quad A(x_\eps)=-\eps x_\eps,\qquad\text{or}\quad x_\eps=0\ \text{ and }\ -A(0)\in\NC(0) .
		\]
		Suppose that $-A(0)\notin\NC(0)\setminus\{0\}$ and $A(0)\neq 0$. Then $A(x_\eps)=-\eps x_\eps$
		for all $\eps>0$. Let $0<\eps<\delta$. By monotonicity,
		\[
		0\le\ip{A(x_\eps)-A(x_\delta)}{x_\eps-x_\delta}
		=-\eps\abs{x_\eps-x_\delta}^2+(\delta-\eps)\ip{x_\delta}{x_\eps-x_\delta} .
		\]
		Hence $\ip{x_\delta}{x_\eps-x_\delta}\ge 0$, which gives first $\abs{x_\delta}\le\abs{x_\eps}$
		and then
		\[
		\abs{x_\eps-x_\delta}^2=\abs{x_\eps}^2-\abs{x_\delta}^2-2\ip{x_\delta}{x_\eps-x_\delta}
		\le\abs{x_\eps}^2-\abs{x_\delta}^2 .
		\]
		The function $\eps\mapsto\abs{x_\eps}$ is therefore nonincreasing and bounded, so it has a
		limit as $\eps\to 0$, and $(x_\eps)$ is a Cauchy family. Its limit $\bar x\in C$ satisfies
		$A(\bar x)=0$, because $A(x_\eps)=-\eps x_\eps\to 0$ and $A(x_\eps)\rightharpoonup A(\bar x)$.
	\end{proof}
	
	\begin{corollary}[Nonexpansive maps]\label{cor:nonexpansive}
		Let $C\subset H$ be a closed bounded convex set with $0\in C$, and let $G\colon C\to H$ be
		nonexpansive, that is, $\abs{G(x)-G(y)}\le\abs{x-y}$ for all $x,y\in C$, with
		$\ip{x}{G(x)}\le\abs{x}^2$ for all $x\in\bd C$. Then $G$ has a fixed point in $C$, or
		$G(0)\in\NC(0)\setminus\{0\}$.
	\end{corollary}
	
	\begin{proof}
		The map $A=\id-G$ is continuous and monotone, since
		$\ip{A(x)-A(y)}{x-y}\ge\abs{x-y}^2-\abs{G(x)-G(y)}\abs{x-y}\ge 0$, and
		$\ip{A(x)}{x}=\abs{x}^2-\ip{G(x)}{x}\ge 0$ on $\bd C$. Hence Proposition~\ref{prop:monotone}
		applies. In this case the existence theorem for variational inequalities quoted above is not
		needed. For $\eps>0$ the map $x\mapsto P\bigl(G(x)/(1+\eps)\bigr)$ maps $C$ into $C$ and is a
		contraction with constant $1/(1+\eps)$, by Lemma~\ref{lem:hilbert}(a); by Banach's contraction
		principle it has a fixed point $x_\eps$. By Lemma~\ref{lem:hilbert}(b),
		$G(x_\eps)/(1+\eps)-x_\eps\in\NC(x_\eps)$, and multiplication by $1+\eps$ gives
		$-A(x_\eps)-\eps x_\eps\in\NC(x_\eps)$. This is the property of the point $x_\eps$ with which
		the proof of Proposition~\ref{prop:monotone} begins, and the rest of that proof applies
		without change.
	\end{proof}
	
	This is the exact analogue of Theorem~\ref{thm:D} with nonexpansiveness in place of
	compactness. When $0\in\inte C$ the second alternative disappears and the corollary is a
	classical fixed point theorem for nonexpansive maps under a Leray--Schauder type boundary
	condition; see \cite{Kir75,GK90}, and \cite{Bro65a} for the fixed point theory of nonexpansive
	maps in Hilbert space. Related fixed point theorems for nonexpansive and condensing maps which
	are not self-maps are given in \cite{GF25}.
	
	Compactness can also be weakened to a condition on a measure of noncompactness. For a bounded
	set $B\subset H$ let $\alpha(B)$ be its Kuratowski measure of noncompactness, the infimum of
	the numbers $d>0$ such that $B$ is covered by finitely many sets of diameter at most $d$. We
	quote from \cite{Dei85} that $\alpha(B)=0$ if and only if $B$ is relatively compact; that
	$\alpha$ is monotone with respect to inclusion, $\alpha(sB)=s\,\alpha(B)$ for $s\ge 0$, and
	$\alpha(B\cup\{0\})=\alpha(B)$; that $\alpha$ does not increase under nonexpansive maps; that
	$\alpha(\operatorname{conv}B)=\alpha(B)$; and the fixed point theorem of Sadovski\u{\i}: a
	continuous map $T$ of a nonempty closed bounded convex subset of a Banach space into itself
	which is \emph{condensing}, that is, $\alpha(T(B))<\alpha(B)$ whenever $\alpha(B)>0$, has a
	fixed point.
	
	\begin{proposition}[Condensing maps]\label{prop:condensing}
		Theorem~\ref{thm:D} remains true if the assumption that $K$ has a relatively compact image is
		replaced by the assumption that $K$ has a bounded image and is condensing.
	\end{proposition}
	
	\begin{proof}
		We follow the proof of Theorem~\ref{thm:D}. For $\eps\in(0,1)$ the map
		$T_\eps=P\circ((1-\eps)K)$ is a continuous map of $C$ into itself, and for $B\subset C$ with
		$\alpha(B)>0$ we have $\alpha(T_\eps(B))\le(1-\eps)\,\alpha(K(B))<\alpha(B)$. By the theorem
		of Sadovski\u{\i}, $T_\eps$ has a fixed point $x_\eps$. The dichotomy in the proof of
		Theorem~\ref{thm:D} does not use compactness: either $x_\eps=(1-\eps)K(x_\eps)$, or $x_\eps=0$
		and $K(0)\in\NC(0)$. Suppose that $K(0)\notin\NC(0)\setminus\{0\}$ and $K(0)\neq 0$. Then
		$x_\eps=(1-\eps)K(x_\eps)$ for all $\eps$. Let $\eps_k\to 0$ and $B=\{x_{\eps_k}:k\ge 1\}$.
		Every point of $B$ lies on a segment from the origin to a point of $K(B)$, so
		\[
		\alpha(B)\le\alpha\bigl(\operatorname{conv}(K(B)\cup\{0\})\bigr)=\alpha(K(B)) .
		\]
		Since $K$ is condensing, $\alpha(B)=0$. Hence a subsequence of $(x_{\eps_k})$ converges to some
		$\bar x\in C$, and $\bar x=K(\bar x)$ by continuity.
	\end{proof}
	
	In Banach spaces the argument of Theorem~\ref{thm:banach} applies to contractions without any
	degree theory, because for contractions the continuation of fixed points along a homotopy is
	elementary. Nonexpansive maps are then reached by approximation. We use the notation of
	Subsection~\ref{subsec:otherbc}: the duality map $J$, the condition \eqref{eq:J} and the cone
	$N^J_C(0)$.
	
	\begin{proposition}[Contractions and nonexpansive maps in Banach spaces]\label{prop:contraction}
		Let $X$ be a real Banach space, let $C\subset X$ be a closed convex set with $0\in C$, and let
		$G\colon C\to X$ be a map which satisfies \eqref{eq:J}.
		\begin{enumerate}[label=\textup{(\alph*)}]
			\item If $G$ is a contraction, that is, $\abs{G(x)-G(y)}\le\kappa\abs{x-y}$ for all $x,y\in C$
			with a constant $\kappa<1$, then $G$ has a fixed point in $C$, or $G(0)\in
			N^J_C(0)\setminus\{0\}$.
			\item If $C$ is bounded and $G$ is nonexpansive, then $G(0)\in N^J_C(0)\setminus\{0\}$, or
			$\inf_{x\in C}\abs{x-G(x)}=0$.
			\item If $C$ is bounded, $G$ is nonexpansive and $X$ is uniformly convex, then $G$ has a fixed
			point in $C$, or $G(0)\in N^J_C(0)\setminus\{0\}$.
		\end{enumerate}
	\end{proposition}
	
	\begin{proof}
		(a) If $C$ has empty interior, this is Proposition~\ref{prop:duality}(b). Let $C$ have
		nonempty interior and suppose that $G$ has no fixed point. As in the proof of
		Theorem~\ref{thm:banach} we fix $y\in C\setminus\{0\}$ and look for $y^*\in J(y)$ with
		$y^*(G(0))\le 0$. Case~1 of that proof uses only \eqref{eq:J} and the continuity of the map at
		the origin, and applies without change. In Case~2 we have $p=y/k\in\inte C$ for a given large
		$k$, and the only place where the compactness of the map was used is the existence of
		\begin{equation}\label{eq:contr1}
			t\in(0,1)\ \text{ and }\ x\in\bd C\qquad\text{with}\qquad x=tG(x)+(1-t)p .
		\end{equation}
		Once \eqref{eq:contr1} is known for every large $k$, the remainder of Case~2, from
		\eqref{eq:banach1} on, applies without change, since it uses only \eqref{eq:J}, the equation in
		\eqref{eq:contr1} and the continuity of the map at the origin.
		
		To prove \eqref{eq:contr1}, let $h_t(x)=tG(x)+(1-t)p$ for $t\in[0,1]$ and $x\in C$; this is a
		contraction with constant $t\kappa\le\kappa$. Let $S$ be the set of all $t\in[0,1]$ such that
		$h_t$ has a fixed point in $\inte C$. Then $0\in S$, since $h_0\equiv p$. Suppose that no
		$h_t$ with $t\in[0,1]$ has a fixed point on $\bd C$. We show that $S$ is then open and closed
		in $[0,1]$. Since $[0,1]$ is connected, it follows that $1\in S$, that is, $G=h_1$ has a fixed
		point, which is not the case. Hence some $h_t$ has a fixed point $x\in\bd C$; here $t\neq 0$
		because $p\in\inte C$, and $t\neq 1$ because $G$ has no fixed point. This is
		\eqref{eq:contr1}.
		
		\emph{$S$ is open.} Let $t\in S$, let $x_t\in\inte C$ be a fixed point of $h_t$ and choose
		$r>0$ with $\cl{B}(x_t,r)\subset\inte C$. For $s\in[0,1]$ and $x\in\cl{B}(x_t,r)$,
		\[
		\abs{h_s(x)-x_t}\le\abs{h_s(x)-h_s(x_t)}+\abs{h_s(x_t)-h_t(x_t)} \le\kappa
		r+\abs{s-t}\,\abs{G(x_t)-p} .
		\]
		If $\abs{s-t}\,\abs{G(x_t)-p}\le(1-\kappa)r$, then $h_s$ maps the complete metric space
		$\cl{B}(x_t,r)$ into itself, and by Banach's contraction principle it has a fixed point there.
		Hence $s\in S$ for all $s\in[0,1]$ near $t$.
		
		\emph{$S$ is closed.} Let $t_j\in S$ with $t_j\to t$, and let $x_j\in\inte C$ be a fixed point
		of $h_{t_j}$. From $\abs{x_j}\le\abs{G(x_j)}+\abs{p}\le\abs{G(0)}+\kappa\abs{x_j}+\abs{p}$ we
		get $\abs{x_j}\le M=(\abs{G(0)}+\abs{p})/(1-\kappa)$, and therefore
		$\abs{G(x_j)-p}\le M'=\abs{G(0)}+\kappa M+\abs{p}$. Since
		\[
		x_j-x_i=t_j\bigl(G(x_j)-G(x_i)\bigr)+(t_j-t_i)\bigl(G(x_i)-p\bigr),
		\]
		we have $(1-\kappa)\abs{x_j-x_i}\le\abs{t_j-t_i}\,M'$. Thus $(x_j)$ is a Cauchy sequence; its
		limit $x$ belongs to the closed set $C$ and satisfies $x=h_t(x)$. By our assumption
		$x\notin\bd C$, so $x\in\inte C$ and $t\in S$.
		
		(b) Let $\eps\in(0,1)$. The map $G_\eps=(1-\eps)G$ is a contraction, and it satisfies
		\eqref{eq:J}: if $x\in\bd C$ and $x^*\in J(x)$ with $x^*(G(x))\le\abs{x}^2$, then
		$x^*(G_\eps(x))=(1-\eps)x^*(G(x))\le\max\{x^*(G(x)),0\}\le\abs{x}^2$. By (a), $G_\eps$ has a
		fixed point $x_\eps\in C$, or $(1-\eps)G(0)\in N^J_C(0)\setminus\{0\}$. The set $N^J_C(0)$ is
		a cone, so the second case means that $G(0)\in N^J_C(0)\setminus\{0\}$. If this is not the
		case, then $x_\eps=(1-\eps)G(x_\eps)$ for every $\eps$, and
		\[
		\abs{x_\eps-G(x_\eps)}=\eps\,\abs{G(x_\eps)}\le\eps\sup_{x\in C}\abs{G(x)}\longrightarrow 0
		\qquad(\eps\to 0);
		\]
		the supremum is finite, because $C$ is bounded and $G$ is Lipschitz continuous.
		
		(c) Suppose that $G(0)\notin N^J_C(0)\setminus\{0\}$, and let $x_\eps$ be as in (b). A
		uniformly convex Banach space is reflexive, so there are $\eps_j\to 0$ such that
		$x_j=x_{\eps_j}$ converges weakly to some $\bar x$, and $\bar x\in C$ because $C$ is closed
		and convex. We now quote the demiclosedness principle of Browder from \cite{GK90}: \emph{if
			$C$ is a closed bounded convex subset of a uniformly convex Banach space, $G\colon C\to X$ is
			nonexpansive, $x_j\rightharpoonup\bar x$ and $x_j-G(x_j)\to 0$ in norm, then
			$G(\bar x)=\bar x$.} Hence $\bar x$ is a fixed point of $G$.
	\end{proof}
	
	In a Hilbert space part~(c) is Corollary~\ref{cor:nonexpansive}. Part~(a) needs neither the
	boundedness of $C$ nor any geometric property of the norm. Some hypothesis on the space is
	needed in part~(c), even when the origin is an interior point: in the space $c_0$ of real null
	sequences with the supremum norm, the map $G(x_1,x_2,\dots)=(1,x_1,x_2,\dots)$ of the closed
	unit ball $C$ into its boundary is an isometry without fixed point, since a fixed point would
	be the constant sequence $1$; it satisfies \eqref{eq:J}, because
	$x^*(G(x))\le\abs{x^*}\abs{G(x)}=1$ for $\abs{x}=1$ and $x^*\in J(x)$; and
	$G(0)=(1,0,0,\dots)$ does not belong to $N^J_C(0)$, because $N^J_C(0)=\{0\}$ when the origin
	is an interior point of $C$ (take $y=sv\in C$ with small $s>0$ in the definition).
	
	\subsubsection*{Pseudomonotone maps}
	
	The existence theorem for variational inequalities holds for a larger class of maps, the
	pseudomonotone maps of Br\'ezis \cite{Bre68}, and one may ask for the corresponding
	alternative. The answer depends on a detail of the definition. Let $H$ be separable, let
	$C\subset H$ be a closed bounded convex set and $C\subset Y\subset H$. We say that a map
	$A\colon C\to H$ is \emph{pseudomonotone relative to $Y$} if for every sequence $(x_j)$ in $C$
	with $x_j\rightharpoonup x$ and $\limsup_j\ip{A(x_j)}{x_j-x}\le 0$ we have
	\[
	\liminf_{j\to\infty}\ip{A(x_j)}{x_j-y}\ge\ip{A(x)}{x-y}\qquad\text{for all } y\in Y .
	\]
	For $Y=C$ this is the notion used for variational inequalities on $C$, and we quote the
	theorem of Br\'ezis in the following form: \emph{if $T\colon C\to H$ is bounded and
		pseudomonotone relative to $C$, there is $x^*\in C$ with $\ip{T(x^*)}{y-x^*}\ge 0$ for all
		$y\in C$.} Maps for which $x_j\rightharpoonup x$ implies $A(x_j)\to A(x)$ in norm are
	pseudomonotone relative to $H$; for $H=\R^n$ these are all continuous maps.
	
	\begin{proposition}[Pseudomonotone maps]\label{prop:pseudo}
		Let $H$ be separable, let $C\subset H$ be a closed bounded convex set with $0\in C$, and let
		$A\colon C\to H$ be a bounded map with $\ip{A(x)}{x}\ge 0$ for all $x\in\bd C$.
		\begin{enumerate}[label=\textup{(\alph*)}]
			\item If $A$ is pseudomonotone relative to $C$, then $A$ has a zero in $C$, or there is a
			point $\bar x\in\bd C$ such that $-A(\bar x)$ is a nonzero element of $\NC(\bar x)\cap\NC(0)$.
			\item If $A$ is pseudomonotone relative to $H$, then $A$ has a zero in $C$, or
			$-A(0)\in\NC(0)\setminus\{0\}$.
			\item In \textup{(a)} the point $\bar x$ cannot be replaced by the origin: there are a rectangle
			$C\subset\R^2$ with $0\in\bd C$ and a bounded map $A\colon C\to\R^2$ without zeros which is
			pseudomonotone relative to $C$ and satisfies $\ip{A(x)}{x}\ge 0$ on $\bd C$, but
			$-A(0)\notin\NC(0)$.
		\end{enumerate}
	\end{proposition}
	
	\begin{proof}
		(a) By the theorem of Br\'ezis there is $\bar x\in C$ with $\xi=-A(\bar x)\in\NC(\bar x)$.
		Suppose that $\xi\neq 0$. Then $\bar x\in\bd C$, since the normal cone at an interior point is
		$\{0\}$. Testing with $y=0$ gives $\ip{\xi}{\bar x}\ge 0$, and the sign condition gives
		$\ip{\xi}{\bar x}=-\ip{A(\bar x)}{\bar x}\le 0$. Hence $\ip{\xi}{\bar x}=0$, and
		$\ip{\xi}{y}=\ip{\xi}{y-\bar x}\le 0$ for all $y\in C$, that is, $\xi\in\NC(0)$.
		
		(b) Let $\eps>0$. We first show that $A_\eps=A+\eps\,\id$ is pseudomonotone relative to $C$.
		Let $x_j\rightharpoonup x$ in $C$ with $\limsup_j\ip{A_\eps(x_j)}{x_j-x}\le 0$. Since
		$\ip{x_j}{x_j-x}=\abs{x_j-x}^2+\ip{x}{x_j-x}$ and $\ip{x}{x_j-x}\to 0$, this means that
		$\limsup_j\bigl(\ip{A(x_j)}{x_j-x}+\eps\abs{x_j-x}^2\bigr)\le 0$. In particular
		$\limsup_j\ip{A(x_j)}{x_j-x}\le 0$, and the pseudomonotonicity of $A$ with $y=x$ gives
		$\liminf_j\ip{A(x_j)}{x_j-x}\ge 0$. Hence $\ip{A(x_j)}{x_j-x}\to 0$ and then $\abs{x_j-x}\to
		0$. Therefore $\ip{x_j}{x_j-y}\to\ip{x}{x-y}$ for every $y$, and the required
		inequality for $A_\eps$ follows from the one for $A$.
		
		By the theorem of Br\'ezis there is $x_\eps\in C$ with
		$w_\eps=-A(x_\eps)-\eps x_\eps\in\NC(x_\eps)$. As in the proof of
		Proposition~\ref{prop:monotone}, either $A(x_\eps)=-\eps x_\eps$, or $x_\eps=0$ and
		$-A(0)\in\NC(0)$. Suppose that $-A(0)\notin\NC(0)\setminus\{0\}$ and $A(0)\neq 0$. Then
		$A(x_\eps)=-\eps x_\eps$ for all $\eps>0$, and $A(x_\eps)\to 0$ in norm as $\eps\to 0$, because
		$C$ is bounded. Choose $\eps_j\to 0$ such that $x_j=x_{\eps_j}$ converges weakly to some
		$\bar x\in C$. Then $\ip{A(x_j)}{x_j-y}\to 0$ for every $y\in H$. With $y=\bar x$ this shows
		that the hypothesis of pseudomonotonicity is satisfied, and its conclusion reads
		$0\ge\ip{A(\bar x)}{\bar x-y}$ for all $y\in H$. Hence $A(\bar x)=0$.
		
		(c) Let $C=[0,1]\times[-1,1]$ and, for $x=(s,y)\in C$,
		\[
		f(s,y)=\bigl(1-s^2-2y,\ s(2-y)\bigr) .
		\]
		Then $\ip{x}{f(x)}=s(1-s^2-2y)+ys(2-y)=s\,(1-\abs{x}^2)$. On the edge $s=0$ this is $0$; on
		the edge $s=1$ it is $-y^2$; on the edges $y=\pm1$ it is $-s^3$. Thus $f$ satisfies
		\eqref{eq:S}. The second component of $f$ vanishes only for $s=0$, and then the first
		component vanishes only for $y=\frac12$; so $\bar x=(0,\frac12)$ is the only zero of $f$. Let
		$e_1=(1,0)$. We have $f(0)=e_1$ and $\NC(0)=\NC(\bar x)=\{-te_1:t\ge 0\}$. Define
		\[
		A(x)=-f(x)\quad\text{for } x\in C\setminus\{\bar x\},\qquad A(\bar x)=e_1 .
		\]
		Then $A$ is bounded and has no zero, $\ip{A(x)}{x}\ge 0$ on $\bd C$ (at $\bar x$ this inner
		product is $0$), and $-A(0)=e_1\notin\NC(0)$. It remains to show that $A$ is pseudomonotone
		relative to $C$. Let $x_j\to x$ in $C$ and let $z=(z_1,z_2)\in C$ be a test point. If
		$x\neq\bar x$, then $A$ is continuous at $x$ and $\ip{A(x_j)}{x_j-z}\to\ip{A(x)}{x-z}$. If
		$x=\bar x$, then for the indices $j$ with $x_j\neq\bar x$ we have $A(x_j)=-f(x_j)\to 0$, so
		these terms of the sequence $\ip{A(x_j)}{x_j-z}$ tend to $0$, and for the indices with
		$x_j=\bar x$ the term equals $\ip{e_1}{\bar x-z}=-z_1$. Since $z_1\ge 0$, the lower limit is
		at least $-z_1=\ip{A(\bar x)}{\bar x-z}$.
	\end{proof}
	
	Part~(b) contains Theorem~\ref{thm:B}, with a proof by variational inequalities and a
	vanishing perturbation. In part~(c) the conclusion of part~(a) holds with $\bar x=(0,\frac12)$
	and $-A(\bar x)=-e_1$. The map $A$ is not pseudomonotone relative to $\R^2$, as one sees by
	testing with the point $-e_1$ along a sequence $x_j\to\bar x$, $x_j\neq\bar x$; thus the
	validity of the alternative of part~(b) depends on the set of test elements. We expect that
	part~(b) extends to maps $A\colon C\to X^*$ on subsets $C$ of a reflexive Banach space $X$ when
	$\eps\,\id$ is replaced by $\eps J$ for a norm with a single-valued duality map $J$. The step
	of the proof in which the convergence $x_j\to x$ in norm is deduced has no direct analogue in
	that setting; it would have to be replaced by the fact that the sum of two pseudomonotone maps
	is pseudomonotone, or by the choice of a norm with the Kadec--Klee property. We do not pursue
	this extension here.
	
	\begin{resq}\label{q:noncompact}
		\textup{(a)} Do Theorem~\ref{thm:banach} and
		Theorem~\ref{thm:hilbert-nonconvex} remain true if the map $K$ is only assumed to be
		condensing with bounded image? \textup{(b)} In which Banach spaces does
		Proposition~\ref{prop:contraction}\textup{(c)} hold?
	\end{resq}
	
	For (a) we expect a positive answer. In the proofs of both theorems the compactness of $K$ is
	used only for the existence and the homotopy invariance of the Leray--Schauder degree; the
	passages to the limit use only that the points $x_k$ and $y_k$ converge to the origin and that
	$K$ is continuous there. A degree theory with the same properties exists for condensing
	perturbations of the identity \cite{Dei85}. The homotopies $\tau K+(1-\tau)p$ are condensing
	in the sense required there, because they map a set $B$ into the convex hull of
	$K(B)\cup\{p\}$, which has the same measure of noncompactness as $K(B)$; it remains to verify
	the other hypotheses of that theory. Note that Example~\ref{ex:weak} uses compactness in an
	essential way, so that for condensing maps the exceptional set may be larger than for compact
	maps.
	
	As for (b), by Proposition~\ref{prop:contraction}(b) the question is when a nonexpansive map
	$G\colon C\to X$ with $\inf_C\abs{x-G(x)}=0$ which satisfies \eqref{eq:J} has a fixed point.
	The proof of part (c) of that proposition uses only that $C$ is weakly compact and that
	$x_j\rightharpoonup x$ and $x_j-G(x_j)\to 0$ imply $G(x)=x$. Hence part (c) holds, with the
	same proof, in every reflexive space with the property of Opial, that is, in which
	$x_j\rightharpoonup x$ and $y\neq x$ imply $\liminf_j\abs{x_j-x}<\liminf_j\abs{x_j-y}$: under
	the two assumptions,
	$\liminf_j\abs{x_j-G(x)}\le\liminf_j\abs{G(x_j)-G(x)}\le\liminf_j\abs{x_j-x}$, and therefore
	$G(x)=x$. In particular it holds in every finite-dimensional normed space.
	
	Another sufficient condition involves the fixed point property for nonexpansive self-maps: a
	set has this property if every nonexpansive map of the set into itself has a fixed point. By a
	theorem of Kirk, all bounded closed convex subsets of a reflexive Banach space with normal
	structure have it; the closed unit ball of $c_0$ does not, as the example above shows; see
	\cite{GK90}. Suppose that a bounded closed convex set $C\subset X$ with nonempty interior has
	this property, and let $G\colon C\to X$ be nonexpansive and satisfy the Leray--Schauder
	condition relative to a point $p\in\inte C$, that is, $G(x)-p\neq\lambda(x-p)$ for all $x\in\bd
	C$ and all $\lambda>1$. Kirk \cite{Kir75} proved that $G$ has a fixed point if, in addition,
	$\inf_{x\in\bd C}\abs{x-G(x)}>0$, and Morales \cite{Mor09} showed that this additional
	assumption can be omitted. It follows that part (c) holds in every Banach space in which all
	bounded closed convex sets have the fixed point property for nonexpansive self-maps, in
	particular in every reflexive Banach space with normal structure. Indeed, if $C$ has empty
	interior, Proposition~\ref{prop:duality}(b) applies. If $C$ has nonempty interior and $G$ has
	no fixed point, then for every $p\in\inte C$ there are $x\in\bd C$ and $\lambda>1$ with
	$G(x)-p=\lambda(x-p)$; this is \eqref{eq:contr1} with $t=1/\lambda$, and the rest of the proof
	of part (a) applies without change. For further results on nonexpansive maps which are not
	self-maps we refer to \cite{GK90,GF25}.
	
	\subsection{Unbounded sets and complementarity problems}\label{subsec:unbounded}
	
	Example~\ref{ex:hyp}(1) shows that Theorems~\ref{thm:A} and~\ref{thm:B} fail for unbounded
	closed convex sets. What remains is an alternative with a third case, of the kind familiar from
	the theory of complementarity problems.
	
	\begin{proposition}[Unbounded sets]\label{prop:unbounded}
		Let $C\subset\R^n$ be a closed convex set with $0\in C$, and let $f\colon C\to\R^n$ be continuous
		with $\ip{x}{f(x)}\le 0$ for all $x\in\bd C$. Then for every $R>0$ at least one of the following
		holds:
		\begin{enumerate}[label=\textup{(\alph*)}]
			\item $f$ has a zero in $C$ with $\abs{x}\le R$;
			\item $f(0)\in\NC(0)\setminus\{0\}$;
			\item There are $x\in\inte C$ with $\abs{x}=R$ and $\mu>0$ such that $f(x)=\mu x$.
		\end{enumerate}
	\end{proposition}
	
	\begin{proof}
		Let $C_R=C\cap\cl B(0,R)$ and $\eps>0$. By Theorem~\ref{thm:HS} there is $x_\eps\in C_R$ with
		$w_\eps=f(x_\eps)-\eps x_\eps\in N_{C_R}(x_\eps)$, and $\ip{w_\eps}{x_\eps}\ge 0$ by
		Lemma~\ref{lem:cones}(e).
		
		If $\abs{x_\eps}=R$, then $\ip{f(x_\eps)}{x_\eps}\ge\eps R^2>0$, so $x_\eps\notin\bd C$ by the
		sign condition. Thus $x_\eps\in\inte C$; near $x_\eps$ the set $C_R$ coincides with the ball,
		so $N_{C_R}(x_\eps)=\{sx_\eps:s\ge 0\}$ and $f(x_\eps)=(\eps+s)x_\eps$ for some $s\ge 0$. This is
		case (c).
		
		If $\abs{x_\eps}<R$, then $N_{C_R}(x_\eps)=\NC(x_\eps)$, and we argue as in
		Subsection~\ref{subsec:alternative}: if $x_\eps\in\inte C$, then $f(x_\eps)=\eps x_\eps$; if
		$x_\eps\in\bd C$, then $\eps\abs{x_\eps}^2\le\ip{f(x_\eps)}{x_\eps}\le 0$, so $x_\eps=0$ and
		$f(0)\in\NC(0)$.
		
		Suppose that neither (b) nor (c) holds and that $f(0)\neq 0$. Then $f(x_\eps)=\eps x_\eps$ and
		$\abs{x_\eps}<R$ for every $\eps>0$, and a limit point of $(x_\eps)$ as $\eps\to 0$ is a zero of
		$f$ in $C_R$.
	\end{proof}
	
	Hence, if $f(0)\notin\NC(0)\setminus\{0\}$ and $f$ has no zero, there are points
	$x_R\in\inte C$ with $\abs{x_R}=R$ and $f(x_R)=\mu_Rx_R$, $\mu_R>0$, for every $R>0$. In
	Example~\ref{ex:hyp}(1) these are all points $x_R=R$. For $C=\R^n_+$ and $F=-f$, the points
	$x^*$ with $f(x^*)\in\NC(x^*)$ are the solutions of the nonlinear complementarity problem
	$x\ge 0$, $F(x)\ge 0$, $\ip{x}{F(x)}=0$, and families $(x_R)$ of this kind are closely related to
	the exceptional sequences and exceptional families of elements used in existence theorems for
	complementarity problems and variational inequalities on unbounded sets
	\cite{Smi84,IBK97,ZHQ99}. In particular, $f$ has a zero or (b) holds as soon as (c) is excluded
	for one $R$, for instance if $\ip{x}{f(x)}\le 0$ for all $x\in C$ with $\abs{x}=R$.
	
	For self-maps the situation is clear when the origin is a smooth boundary point. For a closed
	convex set $C$ with $0\in C$ let
	\[
	R_C=\{d\in\R^n: sd\in C \text{ for all } s\ge 0\}
	\]
	be its recession cone. If $d\in R_C$, $y\in C$ and $s\ge 0$, then $y+sd\in C$, because
	$y+sd$ is the limit of the points $(1-\frac1k)y+\frac1k(ksd)\in C$. In the next proposition we
	use that Lemma~\ref{lem:body} and Step~1 of the proof of Proposition~\ref{prop:forced}(c) hold,
	with the same proofs, for closed convex sets with nonempty interior which need not be bounded.
	
	\begin{proposition}[Self-maps of unbounded sets]\label{prop:unbounded-self}
		Let $C\subset\R^n$ be a closed convex set with nonempty interior and $0\in\bd C$, and let
		$f\colon C\to\R^n$ be continuous with $\ip{x}{f(x)}\le 0$ and $f(x)\in\TC(0)$ for all
		$x\in\bd C$; for instance, let $f$ be a continuous map of $C$ into $C$ satisfying
		\eqref{eq:S}.
		\begin{enumerate}[label=\textup{(\alph*)}]
			\item $f$ vanishes on $Z_C=\bd C\cap\inte\TC(0)\cap(-\NC(0))$, and $Z_C$ is nonempty if and only
			if $\inte\TC(0)\cap(-\NC(0))$ is not contained in $R_C$.
			\item If the origin is a singular boundary point of $C$, then $f(0)=0$.
			\item Let the origin be a smooth boundary point, $\NC(0)=\{s\nu:s\ge 0\}$ with $\abs{\nu}=1$.
			If $-\nu\notin R_C$, then $f$ vanishes at the point at which the ray $\{-s\nu:s\ge 0\}$ leaves
			$C$. If $-\nu\in R_C$, this conclusion has no counterpart: there is a continuous map
			$f\colon C\to C$ without zeros such that $\ip{x}{f(x)}=0$ for all $x\in\bd C$.
		\end{enumerate}
	\end{proposition}
	
	Thus, for a smooth origin, every continuous self-map of $C$ with \eqref{eq:S} has a zero if
	and only if the inner normal ray leaves $C$.
	
	\begin{proof}
		Write $T=\TC(0)$ and $N=\NC(0)$.
		
		(a) The first assertion is Proposition~\ref{prop:hilbert-location}(b) for $H=\R^n$. Let
		$d\in\inte T\cap(-N)$. By Lemma~\ref{lem:body}(b), $d=tq$ with $t>0$ and $q\in\inte C$, so the
		closed interval $\{s\ge 0:sd\in C\}$ contains $[0,1/t]$. If $d\notin R_C$, this interval is
		bounded; let $\bar s$ be its largest element. Then $\bar sd\in\bd C$, and
		$\bar sd\in\inte T\cap(-N)$ because these sets are invariant under multiplication by positive
		numbers; hence $\bar sd\in Z_C$. Conversely, if $x\in Z_C$, then $sx\notin C$ for $s>1$, as in
		Step~1 of the proof of Theorem~\ref{thm:location}, so $x$ is an element of
		$\inte T\cap(-N)$ which does not belong to $R_C$.
		
		(b) The proof of Theorem~\ref{thm:C}(i) uses the sign condition only at boundary points near
		the origin, where $C$ coincides with the convex body $C\cap\cl B(0,1)$, and this convex body has
		the same cones $T$ and $N$ at the origin. Hence $f(0)\in N$. Since also $f(0)\in T$ and
		$N\cap T=\{0\}$, we get $f(0)=0$.
		
		(c) Here $T=\{u:\ip{u}{\nu}\le 0\}$ and $\inte T\cap(-N)=\{-s\nu:s>0\}$, so the first assertion
		follows from (a). Let now $d=-\nu\in R_C$. For $x\in\R^n$ put $a(x)=\ip{x}{d}$ and
		$\pi(x)=x-a(x)\,d$, the component of $x$ orthogonal to $d$.
		
		\emph{Step 1: $sd\in\inte C$ for all $s>0$, and $\pi(x)\neq 0$ for all $x\in\bd C\setminus\{0\}$.}
		By Lemma~\ref{lem:body}(b), $d=tq$ with $t>0$ and $B(q,\rho)\subset C$ for some $\rho>0$. For
		$0<s\le 1/t$ the point $sd=(st)q$ is interior by Lemma~\ref{lem:body}(a). For $s>1/t$ we have
		$B(sd,\rho)=B(q,\rho)+(s-\frac1t)d\subset C$ because $d\in R_C$. If
		$x\in\bd C\setminus\{0\}$ and $\pi(x)=0$, then $x=a(x)d$ with $a(x)\neq 0$; but $a(x)>0$ is
		excluded by what we have just shown, and $a(x)<0$ is excluded because
		$a(x)=-\ip{x}{\nu}\ge 0$ for $x\in C\subset T$.
		
		\emph{Step 2: a map on the boundary.} Define $m_0\colon\bd C\to\R^n$ by $m_0(0)=0$ and
		\[
		m_0(x)=\frac{a(x)}{\abs{\pi(x)}^2}\,\pi(x),\qquad x\in\bd C\setminus\{0\} .
		\]
		Then $m_0(x)\perp d$ and $\ip{\pi(x)}{m_0(x)}=a(x)$ for all $x\in\bd C$. The map $m_0$ is
		continuous on $\bd C\setminus\{0\}$ by Step~1. With $\hat x=x/\abs{x}$ we have
		\[
		\abs{m_0(x)}=\frac{a(x)}{\abs{\pi(x)}} =\frac{\abs{\ip{\hat x}{\nu}}}{\sqrt{1-\ip{\hat
		x}{\nu}^2}}\longrightarrow 0 \qquad\text{as } x\to 0 \text{ in } \bd C\setminus\{0\},
		\]
		because every limiting direction of $\bd C$ at the origin is orthogonal to $\nu$ (Step~1 of
		the proof of Proposition~\ref{prop:forced}(c)). Thus $m_0$ is continuous on $\bd C$.
		
		\emph{Step 3: extension.} By the theorem of Tietze, applied to the coordinates of $m_0$ in an
		orthonormal basis of the hyperplane $d^\perp$, there is a continuous map $m\colon C\to d^\perp$
		with $m=m_0$ on $\bd C$. Let $g(x)=d-m(x)$. Then $\ip{g(x)}{\nu}=-1$ for all $x\in C$, so $g$
		has no zero and takes its values in $\inte T$, and for $x\in\bd C$
		\[
		\ip{x}{g(x)}=a(x)-\ip{\pi(x)+a(x)d}{m_0(x)}=a(x)-\ip{\pi(x)}{m_0(x)}=0 .
		\]
		
		\emph{Step 4: scaling into $C$.} For $w\in\inte T$ let $\lambda(w)$ be the largest number
		$c\in[0,1]$ with $cw\in C$; then $cw\in C$ for all $c\in[0,\lambda(w)]$. Write $w=tq$ with
		$t>0$ and $q\in\inte C$. Then $\lambda(w)\ge\min\{1,1/t\}>0$, and $cw\in\inte C$ for
		$0<c<\lambda(w)$: for $c\le 1/t$ this is Lemma~\ref{lem:body}(a) applied to the segment from $0$
		to $q$, and for $c>1/t$ the point $cw$ lies on the segment from $\lambda(w)w\in C$ to $q$ and
		is different from $\lambda(w)w$. Consequently, if $0<c<\lambda(w)$, then $cw'\in C$ and
		$\lambda(w')\ge c$ for all $w'$ near $w$: the function $\lambda$ is lower semicontinuous on
		$\inte T$. Hence $\ell=\lambda\circ g\colon C\to(0,1]$ is lower semicontinuous, and
		\[
		c(x)=\inf_{y\in C}\bigl(\ell(y)+\abs{x-y}\bigr),\qquad x\in C,
		\]
		is a Lipschitz function with $0\le c\le\ell$. It is positive: if $c(x)=0$, there are
		$y_k\to x$ with $\ell(y_k)\to 0$, which contradicts $\ell(x)\le\liminf\ell(y_k)$.
		
		The map $f(x)=c(x)\,g(x)$ is continuous and has no zero, $f(x)\in C$ because
		$0<c(x)\le\lambda(g(x))$, and $\ip{x}{f(x)}=c(x)\ip{x}{g(x)}=0$ for $x\in\bd C$.
	\end{proof}
	
	For $n=1$ and $C=[0,\infty)$ part (c) contains Example~\ref{ex:hyp}(1). For the parabolic
	region $C=\{x\in\R^2:x_2\ge x_1^2\}$ we have $\nu=(0,-1)$ and $-\nu\in R_C$, and
	\[
	f(x)=\frac{1}{1+\abs{x}^2}\,(-x_1,1)
	\]
	is a map as in (c): $f(x)\in C$ because $(1+\abs{x}^2)^{-1}\ge x_1^2(1+\abs{x}^2)^{-2}$, and
	$\ip{x}{f(x)}=(x_2-x_1^2)/(1+\abs{x}^2)$ vanishes on $\bd C$. For a singular origin the
	proposition gives the zero $x=0$ and the zeros in $Z_C$; further zeros forced on self-maps are
	discussed, for convex bodies, in Proposition~\ref{prop:forced2} and Question~\ref{q:forced}.
	
	\begin{resq}\label{q:unbounded}
		Let $C\subset\R^n$ be an unbounded closed convex set with $0\in C$, and let $f\colon C\to\R^n$
		be a continuous map with \eqref{eq:S} which is not assumed to map $C$ into itself. Find
		conditions at infinity, for instance in terms of the recession cone of $C$ and of the
		asymptotic behaviour of $f$, which exclude case \textup{(c)} of
		Proposition~\ref{prop:unbounded} for large $R$.
	\end{resq}
	
	The theory of exceptional families contains many conditions of this type for variational
	inequalities, and it is natural to ask which of them can be adapted to the present setting.
	
	\subsection{Riemannian manifolds}\label{subsec:riemannian}
	
	The sign condition has an intrinsic meaning: at the boundary point $x$ the vector $f(x)$ does
	not point away from the base point. On a Riemannian manifold this can be expressed in terms of
	geodesics, and within a normal ball around the base point the results of
	Subsection~\ref{subsec:nonconvex} carry over without change. We use two standard facts of
	Riemannian geometry, for which we refer to \cite[Chapters~3 and~7]{dC92}: the Gauss lemma,
	which is quoted in the proof below, and the theorem of Cartan and Hadamard.
	
	Let $M$ be a Riemannian manifold of dimension $n$ with inner products
	$\ip{\cdot}{\cdot}_x$ on the tangent spaces $T_xM$, let $o\in M$, and let $0<r\le\infty$ be
	such that the exponential map $\exp_o$ is defined on the open ball $B(0,r)\subset T_oM$ and
	is a diffeomorphism of this ball onto an open set $U_r\subset M$. For $x\in U_r$ let
	\[
	\gamma_x(t)=\exp_o\bigl(t\exp_o^{-1}(x)\bigr),\quad 0\le t\le 1,\qquad\text{and}\qquad
	\eta(x)=-\dot\gamma_x(1)\in T_xM .
	\]
	Thus $\gamma_x$ is the radial geodesic from $o$ to $x$, and $\eta(x)$ is the initial velocity
	of the same geodesic run backwards from $x$ to $o$; in particular $\exp_x(\eta(x))=o$. In
	$\R^n$ with $o=0$ we have $\eta(x)=-x$.
	
	\begin{proposition}[Normal balls in Riemannian manifolds]\label{prop:riemannian}
		Let $M$, $o$, $r$ and $U_r$ be as above, let $C\subset U_r$ be a compact set with $o\in C$, and
		let $V$ be a continuous tangent vector field on $C$ such that
		\[
		\ip{V(x)}{\eta(x)}_x\ge 0\qquad\text{for all } x\in\bd C .
		\]
		Then $V$ has a zero in $C$, or $V(o)\neq 0$ and $\ip{V(o)}{u}_o\le 0$ for every limiting
		direction $u$ at the origin of the set $\exp_o^{-1}(C)\subset T_oM$. If $C$ contains the
		geodesic $\gamma_x$ for each of its points $x$, the second alternative implies that
		$\ip{V(o)}{\exp_o^{-1}(y)}_o\le 0$ for all $y\in C$.
	\end{proposition}
	
	\begin{proof}
		We identify $T_oM$ with $\R^n$ by means of an orthonormal basis. Let
		$\varphi\colon U_r\to B(0,r)$ be the inverse of $\exp_o$ on $B(0,r)$ and $C'=\varphi(C)$. This
		is a compact subset of $\R^n$ which contains the origin, and $\bd C'=\varphi(\bd C)$, because
		$U_r$ is open in $M$ and $\varphi$ is a homeomorphism of $U_r$ onto the open set $B(0,r)$.
		Define
		\[
		f(u)=D\varphi(x)\,V(x),\qquad u\in C',\quad x=\exp_o(u) .
		\]
		The map $f\colon C'\to\R^n$ is continuous, since it is the expression of $V$ in the chart
		$\varphi$. It satisfies $f(u)=0$ if and only if $V(x)=0$, and $f(0)=V(o)$, because the
		differential of $\exp_o$ at the origin is the identity.
		
		By the Gauss lemma,
		\[
		\bigl\langle D\exp_o(u)\,u,\;D\exp_o(u)\,w\bigr\rangle_x=\ip{u}{w}_o
		\qquad\text{for all } u\in B(0,r),\ w\in T_oM,\ x=\exp_o(u) .
		\]
		Here $D\exp_o(u)\,u=\dot\gamma_x(1)=-\eta(x)$, and for $w=f(u)$ we have $D\exp_o(u)\,w=V(x)$.
		Hence
		\[
		\ip{u}{f(u)}_o=-\ip{\eta(x)}{V(x)}_x\le 0\qquad\text{for all } u\in\bd C' .
		\]
		Theorem~\ref{thm:nonconvex}, applied to $C'$ and $f$, gives the alternative. If $C$ contains
		the geodesics $\gamma_x$, $x\in C$, then $tu\in C'$ for all $u\in C'$ and $t\in[0,1]$, so every
		$u\in C'\setminus\{0\}$ is a positive multiple of a limiting direction of $C'$ at the origin
		(consider the points $u/k$), and the last assertion follows.
	\end{proof}
	
	The proposition applies with $r=\infty$ to every compact subset of a Hadamard manifold, that
	is, of a complete simply connected Riemannian manifold of nonpositive sectional curvature: by
	the theorem of Cartan and Hadamard, $\exp_o$ is then a diffeomorphism of $T_oM$ onto $M$, and
	$\eta(x)$ is the vector usually written $\exp_x^{-1}(o)$. If $C$ is geodesically convex, it
	contains the geodesics $\gamma_x$, and the alternative reads: $V$ has a zero in $C$, or
	$V(o)\neq 0$ and $\ip{V(o)}{\exp_o^{-1}(y)}_o\le 0$ for all $y\in C$. On the round sphere the
	proposition applies to every compact set which does not contain the antipode of $o$. No
	convexity of $C$ and no assumption on the sign of the curvature is needed. The other results of
	Subsection~\ref{subsec:nonconvex}, in particular Propositions~\ref{prop:sharp-nonconvex}
	and~\ref{prop:degree-general}, can be transported to this setting in the same way, but we do
	not pursue this here. Variational inequalities on Hadamard manifolds and on general Riemannian
	manifolds, which are formulated by means of $\exp_x^{-1}$, are studied in \cite{Nem03,LLLY09};
	existence theorems for zeros of monotone vector fields on Hadamard manifolds under a boundary
	condition are given in \cite{LLMW11}.
	
	Beyond the normal ball the alternative fails. Let $M=C$ be the circle $\R/\Z$ or a flat torus
	$\R^n/\Z^n$, and let $V$ be a constant nonzero field. Then $\bd C$ is empty, so every boundary
	condition holds, $V$ has no zero, and every unit vector of $T_oM$ is a limiting direction of
	$C$ at $o$.
	
	The obstruction is not the topology of $C$ but the cut locus of $o$. On the circle
	$M=\R/\Z$ with $o=0$ let $C$ be the arc $[0,\frac35]$, which contains the cut point
	$\frac12$, and let $V\equiv 1$. The boundary of $C$ consists of $o$ and of the point
	$\frac35$, from which the minimising geodesic to $o$ runs in the direction of increasing
	parameter. Thus $V$ has a positive inner product with the initial velocity of this geodesic,
	$V$ has no zero, and $V(o)$ points into $C$. A two-dimensional example is the rectangle
	$C=[0,\frac35]\times[-1,1]$ in the flat cylinder $M=(\R/\Z)\times\R$, with $o=(0,0)$ and
	$V(s,y)=(1,-y)$. The minimising geodesics from a point $(s,y)\neq o$ of $C$ to $o$ have
	initial velocities which are positive multiples of $(-s,-y)$ if $s\le\frac12$ and of
	$(1-s,-y)$ if $s\ge\frac12$, and the inner products of $V(s,y)$ with these two vectors are
	$y^2-s$ and $y^2+1-s$. The second number is positive on $C$, and the first is nonnegative at
	the boundary points with $s\le\frac12$, since there $s=0$ or $\abs{y}=1$. Thus the boundary
	condition of Question~\ref{q:hadamard} below holds; but $V$ has no zero, and $V(o)=(1,0)$ has
	a positive inner product with the limiting direction $(1,0)$ of $C$ at $o$. Both sets are
	contractible, and convex in the coordinates used.
	
	\begin{resq}\label{q:hadamard}
		Let $M$ be a complete Riemannian manifold, let $C\subset M$ be a compact set which contains
		$o$ and points of the cut locus of $o$, and let $V$ be a continuous tangent vector field on
		$C$ such that $\ip{V(x)}{\dot\sigma(0)}_x\ge 0$ for every $x\in\bd C$ and every minimising
		geodesic $\sigma$ from $x$ to $o$. What is the correct form of the alternative of
		Proposition~\ref{prop:riemannian} in this situation? In particular, for which sets $C$ does
		it hold unchanged?
	\end{resq}
	
	The examples above show that the answer must involve the position of $C$ relative to the
	cut locus of $o$, and not only the topology of $C$. The following question is related.
	
	\begin{resq}\label{q:manifold}
		Let $M$ be a compact smooth manifold with boundary, let $\Phi\colon M\to\R$ be a smooth function
		whose only critical point is a point $o\in\bd M$, and let $X$ be a continuous tangent vector
		field on $M$ with $d\Phi(X)\le 0$ on $\bd M$. Is there an alternative of the type of
		Theorem~\ref{thm:B}, and what replaces the number $(-1)^n$ of
		Corollary~\ref{cor:degree-convex}?
	\end{resq}
	
	For $M=C$ a smooth convex body and $\Phi(x)=\frac12\abs{x}^2$ this is the situation of this
	paper. The question combines Proposition~\ref{prop:guiding-sharp} and Question~\ref{q:guiding}
	with the index theory of vector fields on manifolds with boundary
	\cite{Mor29,Pug68,Jub09,KY08}; the degree for maps between manifolds is recalled in
	Subsection~\ref{subsec:manifolds}.

    \section*{Acknowledgements}
	\addcontentsline{toc}{section}{Acknowledgements}
	
	The authors wish to thank Associate Professor Trinh Viet Duoc for proposing the problem and for valuable discussions in late 2025. The first author gratefully acknowledges the University of Science, Vietnam National University, Ho Chi Minh City, for the supportive research environment that fostered the ideas presented in the final part of this paper. The second author acknowledges the University of Science, Vietnam National University, Hanoi, for its academic support, and the Vietnam Institute for Advanced Study in Mathematics (VIASM) for providing access to its research resources.
	
	\section*{AI disclosure}
	\addcontentsline{toc}{section}{AI disclosure}
	
	During the preparation of this manuscript, the authors used Google's Gemini and DeepSeek solely as auxiliary tools to assist with literature exploration, to cross-check computations in illustrative examples, to suggest potential open research questions, and to provide preliminary ideas for possible proof strategies. All mathematical arguments, proofs, and final results were independently developed, rigorously examined, and verified by the authors, who take full responsibility for the accuracy and integrity of the content of this paper.
    
	\phantomsection
	\addcontentsline{toc}{section}{References}
\newcommand{\doi}[1]{\href{https://doi.org/#1}{\nolinkurl{DOI:#1}}}
\newcommand{\arxiv}[1]{\href{https://arxiv.org/abs/#1}{\nolinkurl{arXiv:#1}}}
	
\end{document}